\documentclass[a4paper,11pt]{amsart}

\usepackage{iftex}
\RequireTUTeX
\usepackage[no-math]{fontspec}
\ifLuaTeX
  \IfFileExists{luatexja-preset.sty}
    {\usepackage[haranoaji]{luatexja-preset}}
    {\PackageError{Japanese typesetting}{LuaTeX-ja is not installed}
       {In TeX Live, install collection-langjapanese (including haranoaji), then rerun LuaLaTeX.}}
\fi
\makeatletter
\newif\ifhasxeCJK
\ifXeTeX
  \IfFileExists{xeCJK.sty}{\hasxeCJKtrue}{\hasxeCJKfalse}
  \ifhasxeCJK
    \usepackage{xeCJK}
    \IfFontExistsTF{Noto Serif CJK JP}
      {\setCJKmainfont{Noto Serif CJK JP}}
      {\setCJKmainfont[BoldFont=HaranoAjiMincho-Bold.otf]{HaranoAjiMincho-Regular.otf}}
  \else
    \usepackage[CJK]{ucharclasses}
    \IfFontExistsTF{Noto Serif CJK JP}
      {\newfontfamily\JPtextfont[SmallCapsFont={Noto Serif CJK JP}]{Noto Serif CJK JP}}
      {\newfontfamily\JPtextfont[BoldFont=HaranoAjiMincho-Bold.otf,
         SmallCapsFont=HaranoAjiMincho-Regular.otf]{HaranoAjiMincho-Regular.otf}}
    \begingroup
    \def\do#1{\ifcsname #1Class\endcsname
      \global\XeTeXinterchartoks 0 \csname #1Class\endcsname={\begingroup\JPtextfont}%
      \global\XeTeXinterchartoks \csname #1Class\endcsname 0={\endgroup}%
      \global\XeTeXinterchartoks \@ucharclass@boundary \csname #1Class\endcsname={\begingroup\JPtextfont}%
      \global\XeTeXinterchartoks \csname #1Class\endcsname \@ucharclass@boundary={\endgroup}%
    \fi}%
    \CJKClasses
    \endgroup
    \XeTeXlinebreaklocale "ja"\relax
  \fi
\fi
\makeatother

\usepackage[hang,small,bf]{caption}
\usepackage{mathtools}
\usepackage{color}
\usepackage{amsmath,amsthm,amsxtra}
\usepackage{amssymb}
\usepackage[mathscr]{eucal}

\usepackage{tikz}
\usetikzlibrary{arrows.meta,calc}
\definecolor{polytopeFill}{RGB}{224,240,244}
\definecolor{polytopeInner}{RGB}{190,217,227}
\definecolor{sliceColor}{RGB}{150,52,18}
\tikzset{
  projection slice/.style={draw=sliceColor,dash pattern=on 3pt off 1.6pt,line width=.95pt},
  slice endpoint/.style={circle,draw=sliceColor,fill=white,line width=.8pt,inner sep=0pt,minimum size=3.5pt}}

\usepackage{aliascnt}
\theoremstyle{plain}
\newtheorem{thm}{Theorem}[section]
\newaliascnt{prop}{thm}
\newaliascnt{cor}{thm}
\newaliascnt{lem}{thm}
\newaliascnt{defn}{thm}
\newaliascnt{rem}{thm}
\newaliascnt{ex}{thm}
\newtheorem{prop}[prop]{Proposition}
\newtheorem{cor}[cor]{Corollary}
\newtheorem{lem}[lem]{Lemma}
\theoremstyle{definition}

\newtheorem{rem}[rem]{Remark}
\newtheorem{ex}[ex]{Example}
\aliascntresetthe{prop}
\aliascntresetthe{cor}
\aliascntresetthe{lem}
\aliascntresetthe{defn}
\aliascntresetthe{rem}
\aliascntresetthe{ex}

\usepackage[pointedenum]{paralist}
\usepackage{varioref}
\labelformat{equation}{\textnormal{(#1)}}
\labelformat{enumi}{\textnormal{(#1)}}

\usepackage{etoolbox}
\patchcmd{\subsubsection}{\itshape}{\bfseries}{}{}
\usepackage[hidelinks]{hyperref}
\def\textsectionN~{\textsection{}}

\renewcommand\phi{\varphi}
\renewcommand\epsilon{\varepsilon}
\renewcommand\leq{\leqslant}
\renewcommand\geq{\geqslant}
\newcommand{\C}{\mathbb C}
\newcommand{\Z}{\mathbb Z}
\newcommand{\R}{\mathbb R}
\newcommand{\Q}{\mathbb Q}
\newcommand{\N}{\mathbb N}
\newcommand{\PP}{\mathbb P}
\newcommand{\T}{\mathbb T}
\newcommand{\ep}{\varepsilon}
\newcommand{\calm}{\mathcal M}
\newcommand{\calo}{\mathcal O}
\DeclareMathOperator{\vol}{vol}
\DeclareMathOperator{\conv}{conv}
\DeclareMathOperator{\Cone}{Cone}
\DeclareMathOperator{\ord}{ord}
\DeclareMathOperator{\Spec}{Spec}
\DeclareMathOperator{\Proj}{Proj}
\DeclareMathOperator{\Bl}{Bl}
\DeclareMathOperator{\Span}{span}

\makeatletter

\@addtoreset{equation}{section}
\makeatother

\hypersetup{
  pdftitle={Nagata's conjecture and multipoint Seshadri constants via Newton--Okounkov bodies},
  pdfauthor={Atsushi Ito}
}
\title[Nagata's conjecture and multipoint Seshadri constants]
{Nagata's conjecture and multipoint Seshadri constants\\
via Newton--Okounkov bodies}
\author[A.~Ito]{Atsushi~Ito}
\address{Department of Mathematics, Institute of Pure and Applied Sciences, University of Tsukuba, Tsukuba, Ibaraki 305-8571, Japan}
\email{ito-atsushi@math.tsukuba.ac.jp}
\date{}

\begin{document}

\begin{abstract}
We give an exposition of OpenAI's papers on multipoint Seshadri constants from the viewpoint of Newton--Okounkov bodies.
In arbitrary dimension and characteristic, we give an explicit bound $r_0$ such that the $r$-point Seshadri constant attains the volume bound for every $r\geq r_0$.
In particular, we deduce Nagata's conjecture in every characteristic.
\end{abstract}

\maketitle

\section{Introduction}
\label{sec:introduction}

By a variety over a field, we mean an integral separated scheme of finite type over that field.
Let $X$ be a projective variety of dimension $n\geq2$ over an algebraically closed field $K$, and let $L$ be an ample line bundle on $X$.
For an ordered tuple $\mathbf p=(p_1,\ldots,p_r)$ of distinct smooth $K$-points of $X$, the \emph{multipoint Seshadri constant} is
\begin{align*}
\ep(X,L;\mathbf p)
=\sup\left\{a\geq0:\pi^*L-a\sum_{i=1}^rE_i\text{ is nef}\right\},
\end{align*}
where $\pi\colon\Bl_{\{p_1,\ldots,p_r\}}X\to X$ is the blow-up and $E_i$ is the exceptional divisor over $p_i$.
Equivalently,
\begin{align*}
\ep(X,L;\mathbf p)
=\inf_C\frac{L\cdot C}{\sum_{i=1}^r\operatorname{mult}_{p_i}C},
\end{align*}
where $C$ runs over the integral curves meeting at least one of the points.
Let $\operatorname{Conf}_r(X)\subset X^r$ denote the open subset of ordered $r$-tuples of pairwise distinct smooth points of $X$.
We set
\begin{align*}
\ep(X,L;r):=\sup_{\mathbf p\in\operatorname{Conf}_r(X)(K)}\ep(X,L;\mathbf p).
\end{align*}
As we explain in \S\ref{subsec:jet-separation}, this supremum equals the value at the geometric generic tuple.
When $K$ is uncountable, the supremum is attained at a very general tuple of $K$-points.

If $\pi^*L-a\sum_iE_i$ is nef, its top self-intersection $L^n-ra^n$ is nonnegative.
This gives the \emph{volume bound}
\begin{align}\label{eq:volume-upper}
\ep(X,L;r)\leq\left(\frac{L^n}{r}\right)^{1/n}.
\end{align}
For $r\geq10$, Nagata's conjecture predicts a strict inequality between the degree of a plane curve and its multiplicities at $r$ very general points.
Its non-strict form is equivalent to $\ep(\PP^2,\calo(1);r)=1/\sqrt r$.
OpenAI \cite{Plane} proved Nagata's conjecture in characteristic zero.
As we shall see in Theorem~\ref{thm:nagata} below,
the arguments in OpenAI's other three papers \cite{Higher,Positive,Surface}
can be used to prove the conjecture in arbitrary characteristic.

The \emph{qualitative Nagata--Biran--Szemberg conjecture}, formulated by Szemberg \cite{Szemberg}, predicts that for every smooth polarized projective variety $(X,L)$ of dimension $n$, there is an integer $r_0(X,L)$ such that
\begin{align*}
\ep(X,L;r)=\left(\frac{L^n}{r}\right)^{1/n}
\qquad\text{for every }r\geq r_0(X,L).
\end{align*}
Over $\C$, K\"uchle proved that the ratio of the two sides tends to $1$ as $r\to\infty$ \cite[Theorem~1.1]{Kuchle}.

For smooth complex projective surfaces, Strycharz-Szemberg and Szemberg proposed an explicit threshold motivated by Biran's theorem on symplectic packings \cite[Theorem~1]{Biran}.
They conjectured that one may take $r_0=d^2L^2$ whenever $|dL|$ contains a smooth connected curve of positive genus \cite[Conjecture~2.1]{StrycharzSzemberg}.

We state OpenAI's theorem on the qualitative conjecture in a form that allows singular varieties and makes the threshold explicit.

\begin{samepage}
\begin{thm}[OpenAI]\label{thm:main}
Let $X$ be a projective variety of dimension $n\geq2$ over an algebraically closed field, and let $L$ be an ample line bundle on $X$.
Choose an integer $m_0\geq1$ such that $m_0L$ is very ample.
Then $\ep(X,L;r)=(L^n/r)^{1/n}$ for every integer
\begin{align}\label{eq:main-threshold}
r\geq r_0:=
\begin{cases}
3^n,&X\simeq\PP^n,\\
2^nm_0^nL^n,&X\not\simeq\PP^n.
\end{cases}
\end{align}
In characteristic zero, it suffices to assume that $m_0L$ is basepoint free.
\end{thm}
\end{samepage}
\par\vspace{.4\baselineskip}

Over $\C$, OpenAI proved that equality holds for all sufficiently large $r$ on smooth surfaces in \cite[Theorem~1.1]{Surface} and on smooth varieties of higher dimension in \cite[Theorem~1.1]{Higher}.
At the geometric generic tuple, the same conclusion holds over any algebraically closed field $K$.
In characteristic zero, this follows from the complex case by the Lefschetz principle.
In positive characteristic, it follows from \cite[Theorem~1.1 and Remark~6.3]{Positive}.
OpenAI's proof already gives an explicit threshold (see \cite[(6.1)]{Higher}).
The bound in \ref{eq:main-threshold} follows by keeping track of the numerical conditions in the proof.

For the projective plane, combining Theorem~\ref{thm:main} with Nagata's result for a square number of points gives the strict inequality in every characteristic.

\begin{thm}[Nagata's conjecture]\label{thm:nagata}
Let $K$ be an algebraically closed field, let $r\geq10$, and let $(p_1,\ldots,p_r)$ be the geometric generic tuple of $\operatorname{Conf}_r(\PP^2_K)$.
Every nonzero effective plane curve $D$ over the field of this tuple satisfies
\begin{align*}
\sum_{i=1}^r\operatorname{mult}_{p_i}D<\sqrt r\,\deg D.
\end{align*}
If $K$ is uncountable, the same inequality holds for every such curve at a very general tuple of $K$-points.
\end{thm}

After the first version of this note appeared on arXiv,
Jihao Liu informed the author that he had independently
obtained the result stated in Theorem~\ref{thm:nagata}
and had already posted a preprint containing it
on his personal website on December~1, 2026
(see \cite[Theorem~1.2]{LiuNagata}).

\par\vspace{.4\baselineskip}

In \cite{Higher,Positive,Surface,Plane}, OpenAI uses successive degenerations to reduce interpolation problems to calculations with monomials.
In the plane case, OpenAI \cite[\S4.4]{Plane} expresses the entries of the limiting jet matrix as values of polynomials at the exponent vectors of the monomials, as in the proof of \cite[Proposition~13]{Dumnicki}.
Tevelev \cite{Tevelev} gives an elegant exposition of the proof of Nagata's conjecture over $\C$ in \cite{Plane}, discussing deformation to the normal cone of a smooth cubic, fat points as flat limits of distinct points, and the behavior of theta functions as the cubic becomes nodal.
Eckl \cite{Eckl} gives a self-contained account of OpenAI's proof of Nagata's conjecture and compares it with the accompanying Lean formalization.
Bruce \cite[\S1.2]{Bruce} extends this interpolation argument to polarized surfaces admitting a suitable nodal curve.
She replaces the theta-function calculation with tropical bounds on the exponents of Laurent polynomials obtained from a semistable model of the curve whose dual graph is a cycle.
For smooth surfaces in characteristic zero with $m_0L$ very ample, her results give the bound in \ref{eq:main-threshold} \cite[Theorem~B and Corollary~C(1)]{Bruce}.

\vspace{2mm}
We now turn to OpenAI's other three papers on multipoint Seshadri constants \cite{Higher,Positive,Surface}.
Newton--Okounkov bodies already underlie much of the argument in these papers.
For example, OpenAI relates its use of complete-intersection flags to Newton--Okounkov bodies \cite[\S3]{Higher}.
In the surface case, it credits the work of Ciliberto et al.\ \cite{CFKLRS} on Newton--Okounkov polygons with the idea of varying the relative weight of the two branches at a node \cite[\S3]{Surface}.
The purpose of this note is to make explicit how Newton--Okounkov bodies unify the various steps in these proofs.
We note that Laface and Ugaglia \cite[\S1]{LafaceUgaglia} give a closely related account of OpenAI's proof for smooth complex projective varieties and obtain essentially the same bound on $r$ as in \ref{eq:main-threshold}.
They also use this result to show that the blow-up at sufficiently many very general points has a non-polyhedral nef cone.

\subsubsection*{Jet separation and Newton--Okounkov bodies}

When Demailly introduced Seshadri constants in \cite{Demailly}, he also characterized the one-point Seshadri constant of an ample line bundle in terms of asymptotic jet separation.
OpenAI \cite{Higher,Positive} studies jet separation one degree at a time by degenerating a space of sections to the span of its initial monomials.
Comparing the ranks of the jet evaluation maps shows that if the monomial space separates $m$-jets at $r$ general points, then so does the original space of sections.

As OpenAI notes in \cite[\S1.1]{Higher}, this use of initial monomials belongs to the valuation approach to linear series initiated by Okounkov \cite{Okounkov} and developed by Lazarsfeld--Musta\c{t}\u{a} \cite{LM} and Kaveh--Khovanskii \cite{KK}.
This approach underlies the theory of Newton--Okounkov bodies.
A degeneration of this kind was used in \cite{Ito} to relate Seshadri constants to Newton--Okounkov bodies via jet separation.

To express the jet comparison as an inequality between Seshadri constants, we associate such constants to graded linear series and to convex bodies.
Let $L$ be a line bundle on a variety $X$, which need not be projective.
A \emph{graded linear series} $W_\bullet=\bigoplus_{k\geq0}W_k$ of $L$ is a graded subalgebra of the section ring $\bigoplus_{k\geq0}H^0(X,kL)$.
Throughout this note, we assume that $W_0=K$ and that each $W_k$ is finite-dimensional.
We call $W_\bullet$ \emph{birational} if $W_k$ defines a birational map onto its image for all sufficiently large $k$.

For such a birational series, we define $\ep(W_\bullet;r)$ by asymptotic jet separation at $r$ general points.
For the complete series of an ample line bundle $L$ on a projective variety $X$, this recovers $\ep(X,L;r)$ by \ref{eq:complete-series-equality}.
For a convex body $P\subset\R^n$, we define $\ep(P;r)$ by applying the same definition to the graded series spanned in degree $k$ by the monomials with exponents in $kP\cap\Z^n$ (see \ref{eq:eps-body-definition}).

Fix formal local coordinates and a local trivialization of $L$ at a smooth point, and choose a monomial order.
For $0\ne s\in W_k$, let $\nu(s)$ be the exponent of its initial monomial, that is, the least monomial in its expansion with respect to this order.
The closed convex hull of the normalized values $\nu(s)/k$ over all $k\geq1$ and all $0\ne s\in W_k$ is the \emph{Newton--Okounkov body} $\Delta_\nu(W_\bullet) \subset \R^n$.
Theorem~\ref{thm:ito-comparison} shows that, under suitable hypotheses, the jet comparison in each degree yields
\begin{align}\label{eq:intro-ito}
\ep(W_\bullet;r)\geq\ep(\Delta_\nu(W_\bullet);r).
\end{align}

\subsubsection*{Idea of the proof of Theorem~\ref{thm:main}}
Put $w=(L^n/r)^{1/n}$.
For $a_1,\ldots,a_n>0$, write
\begin{align}\label{eq:axis-simplex}
\Delta(a_1,\ldots,a_n)=\conv\{0,a_1e_1,\ldots,a_ne_n\},
\end{align}
where $e_1,\ldots,e_n$ form the standard basis of $\R^n$.
A complete-intersection flag on $X$ gives an initial simplex $\Delta^{(0)}$ of volume $L^n/n!$ as the Newton--Okounkov body of $L$ (Example~\ref{ex:flag-simplex}).
Starting from this simplex, we successively construct simplices $\Delta^{(1)},\ldots,\Delta^{(n-1)}$ of the form \ref{eq:axis-simplex} such that
\begin{align}\label{eq:intro-chain}
\ep(X,L;r)\geq\ep(\Delta^{(0)};r)\geq\cdots\geq\ep(\Delta^{(n-1)};r)=w.
\end{align}
The first inequality follows from \ref{eq:intro-ito}.

To construct $\Delta^{(i+1)}$ from $\Delta^{(i)}$ in \ref{eq:intro-chain}, we choose two axis lengths $A\geq2w$ and $B\geq3w$ and replace them by $w$ and $AB/w$, respectively.
Let $b_1,\ldots,b_{n-2}$ be the remaining axis lengths.
Proposition~\ref{prop:reshape} states that
\begin{align*}
\ep\bigl(\Delta(b_1,\ldots,b_{n-2},A,B);r\bigr)
\geq \ep\bigl(\Delta(b_1,\ldots,b_{n-2},w,AB/w);r\bigr).
\end{align*}
To prove this comparison, we work on each planar slice with a valuation that assigns weights $(1,t)$ to local equations of the two branches of a nodal cubic, as in the work of Liu--Xu--Zhuang \cite[\S6]{LXZ}.
As $t$ varies in a suitable range, the Newton--Okounkov bodies of the monomial series associated to $\Delta(A,B)$ form a family of quadrilaterals $Q_t$.
OpenAI \cite[\S3]{Surface} traces the idea of varying the weight to Ciliberto et al.\ \cite[\S5.1 and Corollary~5.8]{CFKLRS}.
We choose $t$ so that successive compressions turn $Q_t$ into the triangle $\Delta(w,AB/w)$.
Here, a compression translates each slice parallel to a coordinate axis until its lower endpoint lies on the corresponding coordinate hyperplane (see \S\ref{sec:coordinate-compression}).
More generally, a suitable choice of lattice coordinates allows us to compress along any primitive lattice vector.
This operation is known as Blaschke shaking \cite{Blaschke,FreyerLucas}.
Since each compressed body can be realized, up to lattice translation, as a Newton--Okounkov body, we can apply \ref{eq:intro-ito} at each step.

The bound \ref{eq:main-threshold} allows us to repeat the construction until $\Delta^{(n-1)}=w\Delta(1,\ldots,1,r)$.
The toric variety associated to $\Delta(1,\ldots,1,r)$ is the weighted projective space $X_r=\PP(1,1,r,\ldots,r)$ with the very ample line bundle $A=\calo_{X_r}(r)$.
Since $A^n=r$, $n$ general members of $|A|$ meet in $r$ distinct smooth points.
On the blow-up at these points, the strict transforms of the $n$ members span a basepoint-free linear system, giving $\ep(X_r,A;r)\geq1$.
The volume bound gives equality, and scaling by $w$ gives the last equality in \ref{eq:intro-chain}.
Together with the upper bound \ref{eq:volume-upper}, this proves Theorem~\ref{thm:main}.

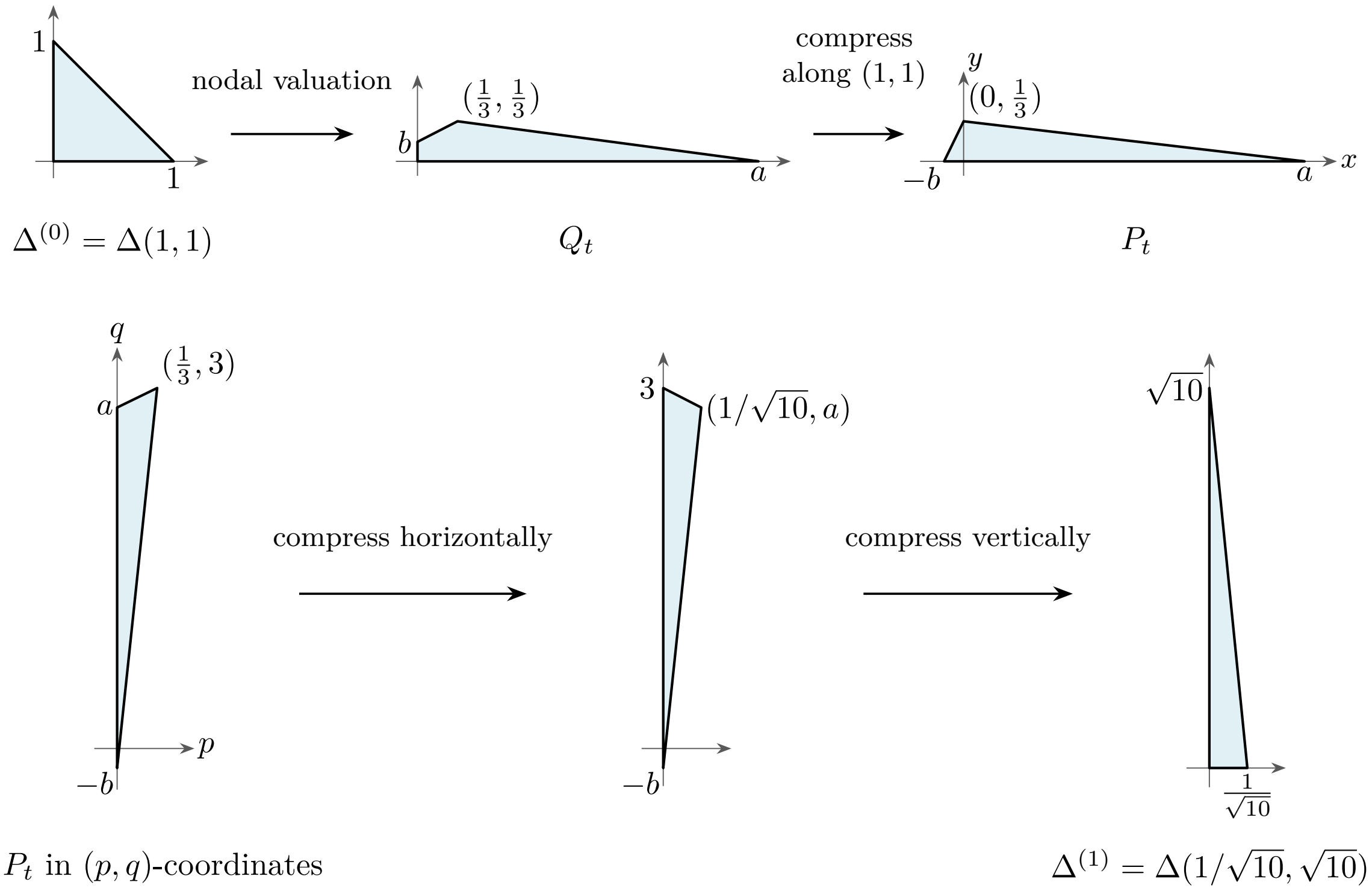
\begin{figure}[htbp]
\centering
\begin{tikzpicture}[
  x=1mm,y=1mm,font=\small,>=Stealth,
  ten axis/.style={->,line width=.35pt,draw=black!65},
  ten edge/.style={line width=.8pt,draw=black,line join=round},
  ten arrow/.style={->,line width=.7pt},
  every node/.style={inner sep=1pt}]
\definecolor{tenFill}{RGB}{224,240,244}
\pgfmathsetmacro{\tenW}{1/sqrt(10)}
\pgfmathsetmacro{\tenB}{sqrt(10)-3}
\pgfmathsetmacro{\tenA}{3-\tenB}
\pgfmathsetmacro{\tenC}{1/3}
\begin{scope}[shift={(5,0)},x=13.2mm,y=13.2mm]
  \fill[tenFill] (0,0)--(1,0)--(0,1)--cycle;
  \draw[ten axis] (-.15,0)--(1.29,0);
  \draw[ten axis] (0,-.14)--(0,1.30);
  \draw[ten edge] (0,0)--(1,0)--(0,1)--cycle;
  \node[below] at (1,-.02) {$1$};
  \node[left] at (-.02,1) {$1$};
\end{scope}
\begin{scope}[shift={(45,0)},x=13.2mm,y=13.2mm]
  \fill[tenFill] (0,0)--(\tenA,0)--(\tenC,\tenC)--(0,\tenB)--cycle;
  \draw[ten axis] (-.18,0)--({\tenA+.27},0);
  \draw[ten axis] (0,-.12)--(0,.72);
  \draw[ten edge] (0,0)--(\tenA,0)--(\tenC,\tenC)--(0,\tenB)--cycle;
  \node[above right] at (\tenC,\tenC) {$(\tfrac13,\tfrac13)$};
  \node[left] at (-.02,\tenB) {$b$};
  \node[below] at (\tenA,-.015) {$a$};
\end{scope}
\begin{scope}[shift={(105,0)},x=13.2mm,y=13.2mm]
  \fill[tenFill] (-\tenB,0)--(\tenA,0)--(0,\tenC)--cycle;
  \draw[ten axis] ({-\tenB-.2},0)--({\tenA+.27},0);
  \draw[ten axis] (0,-.12)--(0,.75);
  \draw[ten edge] (-\tenB,0)--(\tenA,0)--(0,\tenC)--cycle;
  \node[above right] at (0,\tenC) {$(0,\tfrac13)$};
  \node[anchor=south west,font=\footnotesize] at (0,.72) {$y$};
  \node[anchor=west,font=\footnotesize] at ({\tenA+.27},0) {$x$};
  \node[below left] at (-\tenB,-.015) {$-b$};
  \node[below] at (\tenA,-.015) {$a$};
\end{scope}
\draw[ten arrow] (24.5,3)--(38,3);
\node[align=center,font=\footnotesize] at (31.2,9) {nodal valuation};
\draw[ten arrow] (88.5,3)--(98.5,3);
\node[align=center,font=\footnotesize] at (93,11) {compress\\along $(1,1)$};
\node at (11.5,-8.7) {$\Delta^{(0)}=\Delta(1,1)$};
\node at (62.5,-8.7) {$Q_t$};
\node at (124,-8.7) {$P_t$};

\begin{scope}[yshift=-3mm]
\begin{scope}[shift={(12,-61.5)},x=13.2mm,y=13.2mm]
  \fill[tenFill] (0,-\tenB)--(0,\tenA)--(\tenC,3)--cycle;
  \draw[ten axis] (-.19,0)--({\tenC+.31},0);
  \draw[ten axis] (0,{-\tenB-.18})--(0,3.34);
  \draw[ten edge] (0,-\tenB)--(0,\tenA)--(\tenC,3)--cycle;
  \node[left] at (0,\tenA) {$a$};
  \node[above right] at (\tenC,3) {$(\tfrac13,3)$};
  \node[below left] at (0,-\tenB) {$-b$};
  \node[above] at (0,3.34) {$q$};
  \node[right] at ({\tenC+.31},0) {$p$};
\end{scope}
\begin{scope}[shift={(72,-61.5)},x=13.2mm,y=13.2mm]
  \fill[tenFill] (0,-\tenB)--(0,3)--(\tenW,\tenA)--cycle;
  \draw[ten axis] (-.18,0)--({\tenW+.25},0);
  \draw[ten axis] (0,{-\tenB-.15})--(0,3.30);
  \draw[ten edge] (0,-\tenB)--(0,3)--(\tenW,\tenA)--cycle;
  \node[right] at (\tenW,\tenA) {$(1/\sqrt{10},a)$};
  \node[left] at (-.035,3) {$3$};
  \node[below left] at (0,-\tenB) {$-b$};
\end{scope}
\begin{scope}[shift={(132,-63.64)},x=13.2mm,y=13.2mm]
  \fill[tenFill] (0,0)--(\tenW,0)--(0,{sqrt(10)})--cycle;
  \draw[ten axis] (-.19,0)--({\tenW+.32},0);
  \draw[ten axis] (0,-.16)--(0,{sqrt(10)+.29});
  \draw[ten edge] (0,0)--(\tenW,0)--(0,{sqrt(10)})--cycle;
  \node[left] at (-.02,{sqrt(10)}) {$\sqrt{10}$};
  \node[below] at (\tenW,-.02) {$\frac{1}{\sqrt{10}}$};
\end{scope}
\draw[ten arrow] (32,-44.5)--(57,-44.5);
\node[align=center,font=\footnotesize] at (44.5,-38.5) {compress horizontally};
\draw[ten arrow] (94,-44.5)--(117,-44.5);
\node[align=center,font=\footnotesize] at (105.5,-38.5) {compress vertically};
\node[anchor=west] at (-1,-74.5) {$P_t$ in $(p,q)$-coordinates};
\node[anchor=east] at (150,-74.5) {$\Delta^{(1)}=\Delta(1/\sqrt{10},\sqrt{10})$};
\end{scope}
\end{tikzpicture}
\caption{Ten points in $\mathbf P^2$, with $b=\sqrt{10}-3$, $a=3-b$, and $t=8+3\sqrt{10}$.
The bottom row starts with $P_t$ redrawn in the coordinates $(p,q)=(y,x+9y)$.}
\label{fig:intro-plane-ten}
\end{figure}

\smallskip
\noindent\textbf{Example.}
Take $(X,L)=(\PP^2,\calo_{\PP^2}(1))$ and $r=10$.
Then $w=1/\sqrt{10}$ and $\Delta^{(0)}=\Delta(1,1)$.
Figure~\ref{fig:intro-plane-ten} shows how the nodal valuation and the subsequent compressions lead from $\Delta^{(0)}$ to
\begin{align*}
\Delta^{(1)}=\Delta(1/\sqrt{10},\sqrt{10})
=\frac{1}{\sqrt{10}}\,\Delta(1,10).
\end{align*}
In this case, \ref{eq:intro-chain} reads
\begin{align*}
\ep(\PP^2,\calo_{\PP^2}(1);10)
\geq \ep(\Delta(1,1);10)
\geq \ep\bigl(\tfrac{1}{\sqrt{10}}\Delta(1,10);10\bigr)
=\frac{1}{\sqrt{10}}.
\end{align*}

\subsubsection*{The surface case}
Suppose that $X$ is a surface, that is, a variety of dimension two.
Assume that $|dL|$ contains an integral curve with an ordinary node at a smooth point of $X$.
For each $t\geq d^2L^2-1$, the two branches at the node define a valuation for which the Newton--Okounkov polygon of $L$ is $Q_t$ (Proposition~\ref{prop:surface-node-body}).
For $r\geq d^2L^2$, put $w=\sqrt{L^2/r}$.
Arguing as in the proof of Proposition~\ref{prop:reshape}, we can choose $t$ so that
\begin{align*}
\ep(X,L;r)\geq\ep(Q_t;r)\geq\ep(\Delta(w,rw);r)=w.
\end{align*}
The volume bound then gives $\ep(X,L;r)=w$, proving Theorem~\ref{thm:surface-node}.
This recovers Bruce's bound in characteristic zero \cite[Theorem~A]{Bruce} and extends it to arbitrary characteristic.

Whenever $|2m_0L|$ contains such a curve, taking $d=2m_0$ recovers the threshold $4m_0^2L^2$ (cf.\ \cite[Lemma~6.3]{Bruce}).
For $X\not\simeq\PP^2$, the threshold $d^2L^2$ is smaller than that of Theorem~\ref{thm:main} whenever such a curve exists for some $d<2m_0$.

\subsubsection*{Organization of the paper}
In \S\ref{sec:foundations}, we define Seshadri constants for graded linear series and convex bodies.
In \S\ref{sec:comparison}, we prove the lower bound \ref{eq:intro-ito}, and in \S\ref{sec:compression} we realize compressed bodies as Newton--Okounkov bodies up to lattice translation.
We construct the polygon $Q_t$ in \S\ref{sec:node}, compress it in \S\ref{sec:planar-compression}, and apply the construction to surfaces in \S\ref{sec:surface-consequences}, where we prove Theorem~\ref{thm:nagata}.
In \S\ref{sec:higher}, we prove Theorem~\ref{thm:main} by iterating the construction in higher dimensions.
Appendix~\ref{sec:formal-jets} proves the finite-degree jet comparison for formal coordinates in arbitrary characteristic.
In Appendix~\ref{app:square-nagata}, we use the nodal valuation and successive compressions from the main text to give an alternative proof of the strict Nagata inequality for a square number of points.
We also compare the resulting sets of lattice points with those in Tevelev's exposition \cite{Tevelev}.
Appendix~\ref{app:weighted} uses the same degenerations to give sufficient conditions for the weighted Seshadri constant at one point to attain its volume bound.

Throughout this note, $K$ is algebraically closed, we write line bundles additively, and $\N=\Z_{\geq0}$.

\subsubsection*{Acknowledgments}
The author thanks Professor Kento Fujita for carefully reading an earlier version of this note and for helpful comments on the exposition.
This work was supported by JSPS KAKENHI Grant Numbers JP21K03201 and JP26K06719.

\subsubsection*{Use of generative AI}
The author used ChatGPT Astra to prepare reading notes on OpenAI's papers and to explore how their proofs could be presented in terms of Newton--Okounkov bodies.
The author also used it throughout the drafting and revision of this note.
The author has checked the mathematical arguments and takes responsibility for the final manuscript.

\section{Jet separation and Seshadri constants}
\label{sec:foundations}
We use jet separation at general points to define Seshadri constants for birational graded linear series.
Applying this definition to monomial series on a torus gives a Seshadri constant for each convex body.

\subsection{Jet separation and graded linear series}\label{subsec:jet-separation}
Let $\mathcal L$ be a line bundle on a variety $U$ of positive dimension, and let $W\subset H^0(U,\mathcal L)$ be a finite-dimensional $K$-linear subspace.
For an ordered tuple $\mathbf p=(p_1,\ldots,p_r)\in\operatorname{Conf}_r(U)(K)$ and an integer $m\geq0$, consider the evaluation map
\begin{align*}
\operatorname{ev}^{m}_{\mathbf p}\colon W\longrightarrow
\bigoplus_{i=1}^r\mathcal L_{p_i}/\mathfrak m_{p_i}^{m+1}\mathcal L_{p_i},
\qquad f\longmapsto
\bigl(f_{p_i}\bmod\mathfrak m_{p_i}^{m+1}\mathcal L_{p_i}\bigr)_{i=1}^r.
\end{align*}
We say that $W$ \emph{separates $m$-jets at $\mathbf p$} if this map is surjective, and put
\begin{align*}
s(W;\mathbf p)&:=\max\bigl(\{-1\}\cup\{m\in\N:\operatorname{ev}^{m}_{\mathbf p}\text{ is surjective}\}\bigr),\\[3pt]
s_r(W)&:=\max_{\mathbf p\in\operatorname{Conf}_r(U)(K)}s(W;\mathbf p).
\end{align*}
For fixed $m$, surjectivity is an open condition on $\operatorname{Conf}_r(U)$.
Thus $W$ separates $m$-jets at a general tuple if and only if it does so at the geometric generic tuple, or equivalently at some tuple of $K$-points, since every nonempty open subset of $\operatorname{Conf}_r(U)$ contains a $K$-point.

A graded linear series associated to $\mathcal L$ is a graded $K$-subalgebra
\begin{align*}
W_\bullet=\bigoplus_{k\geq0}W_k
\subset\bigoplus_{k\geq0}H^0(U,\mathcal L^{\otimes k}),
\qquad W_0=K,\quad \dim_K W_k<\infty.
\end{align*}
We call $W_\bullet$ birational if, for every sufficiently large $k$, the ratios $f/g$ with $f,g\in W_k$ and $g\ne0$ generate $K(U)$ over $K$.
Equivalently, the rational map defined by $W_k$ is birational onto its image for $k\gg0$.
For such a series, we define its \emph{Seshadri constant} by
\begin{align}\label{eq:eps-series}
\ep(W_\bullet;r):=\sup_{k\geq1}\frac{s_r(W_k)}{k}
=\lim_{k\to\infty}\frac{s_r(W_k)}{k}.
\end{align}
The value in \ref{eq:eps-series} may be infinite.
For the equality with the limit, first note that $s_r(W_k)\geq0$ for $k\gg0$.
Indeed, choose a nonconstant ratio $f/g$ in some degree $d$.
At $r$ general points where $g$ is nonzero, the values of $f/g$ are distinct, so the sections $f^ig^{r-1-i}$ for $0\leq i<r$ separate $0$-jets by the Vandermonde determinant.
Multiplication by a nonzero section of $W_{k-(r-1)d}$ gives the same property in degree $k$ for $k\gg0$.
Moreover, multiplication of sections gives $s_r(W_{k+l})\geq s_r(W_k)+s_r(W_l)$ whenever both terms on the right are nonnegative.
The proof of \cite[Lemma~3.7]{Ito} gives this inequality in arbitrary characteristic.
Together with eventual separation of $0$-jets, it gives the equality with the limit in \ref{eq:eps-series}.

For an ample line bundle $L$ on a projective variety $X$ and its complete linear series $W_\bullet=\bigoplus_{k\geq0}H^0(X,kL)$, we have
\begin{align}\label{eq:complete-series-equality}
\ep(W_\bullet;r)=\ep(X,L;r).
\end{align}
Over $\C$, the corresponding formula for very general points is proved in \cite[Lemma~3.9]{Ito}.
To prove \ref{eq:complete-series-equality} over an arbitrary algebraically closed field, we first work with a fixed tuple of points.

For $\mathbf p\in\operatorname{Conf}_r(X)(K)$, write $s(kL;\mathbf p):=s(H^0(X,kL);\mathbf p)$.
We claim that
\begin{align}\label{eq:fixed-tuple-jets}
\ep(X,L;\mathbf p)=\sup_{k\geq1}\frac{s(kL;\mathbf p)}{k}.
\end{align}
For a single point on a smooth complex projective variety, this is Demailly's jet-separation formula \cite[Theorem~6.4]{Demailly}.

Suppose that $kL$ separates $m$-jets at $\mathbf p$, and let $C\subset X$ be an integral curve through one of the points, say $p_j$.
By jet separation, we can choose a section of $kL$ vanishing to order at least $m$ at every $p_i$ whose degree-$m$ term at $p_j$ does not vanish identically on the tangent cone of $C$ there.
Its divisor does not contain $C$, so
\begin{align*}
k(L\cdot C)\geq m\sum_{i=1}^r\operatorname{mult}_{p_i}C.
\end{align*}
Taking the infimum over $C$ gives $\ep(X,L;\mathbf p)\geq m/k$.

Conversely, let $0<a<\ep(X,L;\mathbf p)$ be rational, and let $\pi\colon Y\to X$ be the blow-up at $\mathbf p$, with exceptional divisors $E_1,\ldots,E_r$.
The divisor $\pi^*L-a\sum_i E_i$ is ample.
For sufficiently large and divisible $k$, Serre vanishing gives $H^1(Y,k(\pi^*L-a\sum_i E_i))=0$.
Since $\pi_*\calo_Y(-ka\sum_iE_i)=\bigcap_i\mathfrak m_{p_i}^{ka}$, this gives surjectivity of the evaluation map for $(ka-1)$-jets at $\mathbf p$.
It follows that $\sup_{k\geq1}s(kL;\mathbf p)/k\geq a$, proving \ref{eq:fixed-tuple-jets}.

By the definition of $s_r(W_k)$ and \ref{eq:fixed-tuple-jets}, interchanging the suprema gives
\begin{align*}
\sup_{k\geq1}\frac{s_r(W_k)}{k}
=\sup_{\mathbf p\in\operatorname{Conf}_r(X)(K)}\sup_{k\geq1}\frac{s(kL;\mathbf p)}{k}
=\ep(X,L;r).
\end{align*}
This proves \ref{eq:complete-series-equality}.
Let $\boldsymbol\eta$ be the geometric generic tuple over $\Omega=\overline{K(\operatorname{Conf}_r(X))}$.
In every degree $k$, the complete series commutes with extension of the base field and satisfies $s(kL_\Omega;\boldsymbol\eta)=s_r(W_k)$.
Applying \ref{eq:fixed-tuple-jets} to $(X_\Omega,L_\Omega)$ at $\boldsymbol\eta$, we obtain
\begin{align*}
\ep(X_\Omega,L_\Omega;\boldsymbol\eta)
=\sup_{k\geq1}\frac{s_r(W_k)}{k}
=\ep(X,L;r),
\end{align*}
where the last equality follows from \ref{eq:eps-series} and \ref{eq:complete-series-equality}.
When $K$ is uncountable, a very general tuple of $K$-points lies in the open sets where the maximum is attained for every $k$, and hence has the same Seshadri constant.

\subsection{Seshadri constants of convex bodies}\label{subsec:convex-bodies}
Let $M$ be a free abelian group of rank $n$, and let $\T_M=\Spec K[M]$ be its algebraic torus.
Write $\chi^u\in K[M]$ for the character corresponding to $u\in M$.
To a finite set $S\subset M$, we associate the \emph{monomial space}
\begin{align*}
\calm(S)=\bigoplus_{u\in S}K\chi^u\subset K[M]=H^0(\T_M,\calo_{\T_M}).
\end{align*}
Put $M_\R=M\otimes_\Z\R$.
A convex body is a compact convex set with nonempty interior.
For a convex body $P\subset M_\R$, its \emph{monomial graded linear series} is
\begin{align*}
W_{P,\bullet}=\bigoplus_{k\geq0}W_{P,k},
\qquad W_{P,0}=K,\qquad
W_{P,k}=\calm(kP\cap M)\quad(k\geq1).
\end{align*}
Convexity gives $W_{P,k}W_{P,l}\subset W_{P,k+l}$.
If $e_1,\ldots,e_n$ form a basis of $M$, then $kP\cap M$ contains a lattice translate of $\{0,e_1,\ldots,e_n\}$ for $k\gg0$.
Taking ratios of the corresponding characters, we obtain $\chi^{e_1},\ldots,\chi^{e_n}$, which generate the function field $K(\T_M)$ over $K$, so $W_{P,\bullet}$ is birational.
Applying \ref{eq:eps-series} to $W_{P,\bullet}$ with $(U,\mathcal L)=(\T_M,\calo_{\T_M})$, we define the \emph{Seshadri constant of $P$} by
\begin{align}\label{eq:eps-body-definition}
\ep(P;r):=\ep(W_{P,\bullet};r)
=\sup_{k\geq1}\frac{s_r(\calm(kP\cap M))}{k}.
\end{align}

\subsubsection*{Volume and approximation}
We normalize Lebesgue measure on $M_{\R}$ so that a fundamental parallelepiped of $M$ has measure one.
Since $\#(kP\cap M)=\vol(P)k^n+o(k^n)$ and separating $m$-jets at $r$ points requires at least $r\binom{n+m}{n}$ sections, the limit in \ref{eq:eps-series} gives
\begin{align*}
\ep(P;r)\leq\left(\frac{n!\vol(P)}{r}\right)^{1/n}.
\end{align*}
Inclusion of convex bodies gives inclusion of their monomial spaces in each degree, and hence
\begin{align}\label{eq:body-monotonicity}
P\subset Q\quad\Longrightarrow\quad \ep(P;r)\leq\ep(Q;r).
\end{align}

For every convex body $P$, we have
\begin{align}\label{eq:inner-approximation}
\ep(P;r)=\sup_{P'}\ep(P';r),
\end{align}
where $P'$ runs over the full-dimensional rational polytopes contained in $P$.
Indeed, fix a full-dimensional rational simplex $T$ in the interior of $P$.
For each $k\geq1$, the rational polytope
\begin{align*}
P'_k=\conv\bigl(T\cup k^{-1}(kP\cap M)\bigr)
\end{align*}
lies in $P$ and satisfies $kP'_k\cap M=kP\cap M$.
Thus $s_r(W_{P,k})/k=s_r(W_{P'_k,k})/k\leq\ep(P'_k;r)$.
Taking the supremum over $k$ and using \ref{eq:body-monotonicity} gives \ref{eq:inner-approximation}.

\subsubsection*{Translations, dilations, and lattice isomorphisms}
For $v\in M_\R$ and $c>0$, we have
\begin{align}\label{eq:body-invariances}
\ep(P+v;r)=\ep(P;r),
\qquad
\ep(cP;r)=c\,\ep(P;r).
\end{align}
For rational $v$ and $c$, both equalities follow directly from the definition by taking the limit along sufficiently divisible degrees.
For general $v$ and $c$, we can choose $v_\pm\in M_\Q$ and rational numbers $c_-<c<c_+$ arbitrarily close to $c$ such that
\begin{align*}
c_-P+v_- \subseteq cP+v \subseteq c_+P+v_+.
\end{align*}
The result then follows from \ref{eq:body-monotonicity} by letting $c_\pm$ tend to $c$.
For details, see the proof of \cite[Lemma~4.6]{Ito}, which works in arbitrary characteristic.

Let $\varphi\colon M\to M'$ be a lattice isomorphism and set $P'=\varphi_\R(P)$, where $\varphi_\R$ is the $\R$-linear extension of $\varphi$.
The induced isomorphism of tori identifies the monomial series of $P$ and $P'$, so $\ep(P;r)=\ep(P';r)$.

\subsubsection*{Rational polytopes}
Let $P\subset M_\R$ be a full-dimensional rational polytope and choose an integer $q>0$ such that $qP$ is a lattice polytope.
In this case, $W_{qP,\bullet}$ is finitely generated as a graded ring over $K$.
The \emph{polarized toric variety} associated to the lattice polytope $qP$ is the pair
\begin{align*}
X_{qP}:=\Proj W_{qP,\bullet},
\qquad L_{qP}:=\calo_{X_{qP}}(1).
\end{align*}
The torus $\T_M$ is a dense open subset of $X_{qP}$.
We have the standard identification
\begin{align*}
H^0(X_{qP},kL_{qP})\simeq W_{qP,k}=\calm(kqP\cap M)
\qquad(k\geq0),
\end{align*}
obtained by restricting sections to $\T_M$ and trivializing $L_{qP}$ there.
Since a general $r$-tuple lies in $\T_M$, \ref{eq:body-invariances} and \ref{eq:complete-series-equality} give
\begin{align}\label{eq:toric-constant}
\ep(P;r)=\frac1q\,\ep(qP;r)
=\frac1q\,\ep(X_{qP},L_{qP};r).
\end{align}

\section{A lower bound via Newton--Okounkov bodies}\label{sec:comparison}
To compare the Seshadri constant of a birational graded linear series with that of its Newton--Okounkov body, we degenerate each graded piece to a monomial space.

\subsection{Valuations and Newton--Okounkov bodies}
For background on Newton--Okounkov bodies, see \cite{LM,KK} and Boucksom's survey \cite[\S3.1--3.2]{Boucksom}.

Let $U$ be a variety of dimension $n$, and fix a smooth $K$-point $p\in U(K)$.
Choose formal parameters $z_1,\ldots,z_n$ at $p$, so that $\widehat{\calo}_{U,p}=K[[z_1,\ldots,z_n]]$.
A \emph{monomial order} on $\N^n$ is a total well-order preserved by addition.
Fix such an order $\prec$.
Throughout, $a\prec b$ denotes strict inequality, and $a\preceq b$ means that $a\prec b$ or $a=b$.
We set
\begin{align}\label{eq:local-valuation}
\nu(f)=\min_{\prec}\{\alpha:c_\alpha\ne0\}
\quad\text{for }0\ne f=\sum_{\alpha\in\N^n}c_\alpha z^\alpha.
\end{align}
The least term of a product is the product of the least terms, so $\nu(fg)=\nu(f)+\nu(g)$.
Moreover, $\nu(f+g)\succeq\min_{\prec}\{\nu(f),\nu(g)\}$ if $f+g\ne0$.
For $f,g\in\calo_{U,p}\setminus\{0\}$, the rule $\nu(f/g)=\nu(f)-\nu(g)$ defines a valuation on $K(U)^*$.
To compute the value of a nonzero section of a line bundle, we choose a local trivialization near $p$ and apply $\nu$ to the resulting function.
The value is independent of this choice since every unit has value zero.

For a finite-dimensional space $W \subset \widehat{\calo}_{U,p}$, we have
\begin{align}\label{eq:one-dimensional-leaves}
\#\nu(W\setminus\{0\})=\dim_K W.
\end{align}
Indeed, for $W\ne0$, let $u=\min_{\prec}\nu(W\setminus\{0\})$.
Taking the coefficient of $z^u$ defines a nonzero linear functional on $W$.
Passing to its kernel and repeating, we obtain a basis $f_1,\ldots,f_N$ of $W$ with distinct least exponents.
For any $(a_1,\ldots,a_N)\in K^N\setminus\{0\}$, we therefore have
\begin{align*}
\nu\left(\sum_{j=1}^N a_jf_j\right)=\min_{\prec}\{\nu(f_j):a_j\ne0\}.
\end{align*}
This proves \ref{eq:one-dimensional-leaves}.

For a graded linear series $W_\bullet=\bigoplus_{k\geq0}W_k$, set
\begin{align*}
\Gamma_k=\nu(W_k\setminus\{0\}),
\qquad
\Gamma=\bigcup_{k\geq0}(\{k\}\times\Gamma_k).
\end{align*}
Since $\Gamma_k+\Gamma_l\subset\Gamma_{k+l}$, the set $\Gamma$ is a semigroup in $\N\times\N^n$.
We call $\Gamma$ the \emph{value semigroup} of the series and define its Newton--Okounkov body by
\begin{align}\label{eq:okounkov-body-definition}
\Delta_\nu(W_\bullet)=
\overline{\conv}\left(\bigcup_{k\geq1}\frac{1}{k}\Gamma_k\right),
\end{align}
where $\overline{\conv}$ denotes the closed convex hull.
For the complete series of a big line bundle $L$ on a projective variety, we write $\Delta_\nu(L)$.

\begin{ex}[A complete-intersection flag]\label{ex:flag-simplex}
Let $X$ be a projective variety of dimension $n\geq2$ and let $L$ be an ample line bundle on $X$.
Suppose that, for some integer $m_0\geq1$, there is a flag
\begin{align*}
X=X_0\supset X_1\supset\cdots\supset X_{n-1}=C_0\supset X_n=\{p\},
\qquad
X_i\in\bigl|(m_0L)|_{X_{i-1}}\bigr|\quad(1\leq i<n),
\end{align*}
where each $X_i$ is integral and smooth at $p$.
For example, if $m_0L$ is very ample, successive general hyperplane sections and a general point of the resulting curve give such a flag by Bertini's theorem.
In characteristic zero, the same conclusion holds when $m_0L$ is basepoint free.

For $1\leq i<n$, let $\sigma_i$ be a section of $(m_0L)|_{X_{i-1}}$ defining $X_i$.
Trivialize $L$ near $p$ and choose regular parameters $z_1,\ldots,z_n\in\calo_{X,p}$ such that $z_i|_{X_{i-1}}$ is the local expression of $\sigma_i$ for $i<n$ and $z_n|_{C_0}$ is a parameter at $p$.
The \emph{flag valuation} records the successive orders of vanishing along this flag \cite[\S1.1]{LM}.
Given $0\ne f\in\mathcal O_{X,p}$, set $f_0=f$ and define recursively
\begin{align*}
\alpha_i=\ord_{X_i}(f_{i-1}),\qquad
f_i=\left.(z_i^{-\alpha_i} f_{i-1})\right|_{X_i}
\quad(1\leq i\leq n).
\end{align*}
The first restriction retains the terms with least $z_1$-exponent, and the second retains those among them with least $z_2$-exponent.
The resulting valuation is the valuation in \ref{eq:local-valuation} for lexicographic order, given by
\begin{align}\label{eq:initial-valuation}
\nu(f)=(\alpha_1,\ldots,\alpha_n)
=\min_{\mathrm{lex}}\{\beta:c_\beta\ne0\}
\quad\text{for }f=\sum_\beta c_\beta z^\beta.
\end{align}
Since $\nu(z_i)=e_i$ for every $i$, this flag satisfies the value group hypothesis $\nu(K(X)^*)=\Z^n$ of Theorem~\ref{thm:ito-comparison} below.

Applying the slice formula \cite[Theorem~4.26]{LM} successively along this flag, as in the proof of \cite[Proposition~4]{AKL}, we obtain
\begin{align}\label{eq:initial-simplex}
\Delta_\nu(L)=\Delta^{(0)}:=\Delta(A_0,\ldots,A_0,B_0),
\qquad A_0=\frac{1}{m_0},\quad B_0=m_0^{n-1}L^n.
\end{align}
For completeness, we give a direct proof that also illustrates how we compute Newton--Okounkov bodies later in this note.
To prove the inclusion $\Delta_\nu(L)\subset\Delta^{(0)}$, let $0\ne s\in H^0(X,kL)$ have value $(\alpha_1,\ldots,\alpha_n)$.
Let $f_0$ be the local expression of $s$ at $p$.
Starting with $s_0=s$, we define sections $s_i$ on $X_i$ with local expressions $f_i$ as follows.
For $1\leq i<n$, the section $s_{i-1}$ vanishes to order $\alpha_i$ along the integral Cartier divisor $X_i$, so the quotient $\sigma_i^{-\alpha_i}s_{i-1}$ is regular on $X_{i-1}$.
We therefore set $s_i=\left.(\sigma_i^{-\alpha_i}s_{i-1})\right|_{X_i}$.
The resulting section $s_{n-1}$ is a nonzero section of $\bigl(k-m_0\sum_{i<n}\alpha_i\bigr)L|_{C_0}$ whose order of vanishing at $p$ is $\alpha_n$.
Since $\deg(L|_{C_0})=B_0$, we have
\begin{align*}
\alpha_n\leq \Bigl(k-m_0\sum_{i<n}\alpha_i\Bigr)B_0,
\quad\text{and hence}\quad
\sum_{i<n}\frac{\alpha_i}{A_0}+\frac{\alpha_n}{B_0}\leq k.
\end{align*}
Thus $\Delta_\nu(L)\subset \Delta^{(0)}$.
The volume formula \cite[Theorem~2.3]{LM} gives
\begin{align*}
\vol(\Delta_\nu(L))=\frac{L^n}{n!}
=\frac{A_0^{n-1}B_0}{n!}=\vol(\Delta^{(0)}).
\end{align*}
The inclusion is therefore an equality.
\end{ex}

\subsection{The comparison theorem}
\label{sec:technical-proofs}
\begin{thm}\label{thm:ito-comparison}
Let $W_\bullet$ be a birational graded linear series on a variety $U$ of dimension $n$.
Let $\nu$ be the valuation defined by formal parameters and a monomial order at a smooth $K$-point of $U$.
Assume that $\Delta_\nu(W_\bullet)$ is bounded and that
\begin{align}\label{eq:full-value-group}
\nu(K(U)^*)=\Z^n.
\end{align}
Then $\Delta_\nu(W_\bullet)$ is a convex body, and for every $r\geq1$, we have
\begin{align}\label{eq:ito}
\ep(W_\bullet;r)\geq\ep(\Delta_\nu(W_\bullet);r).
\end{align}
\end{thm}
\par\vspace{.4\baselineskip}

Over $\C$ with algebraic local parameters, this is \cite[Theorem~5.8]{Ito}.
In that case, \ref{eq:full-value-group} holds because $\nu(z_i)=e_i$.

\begin{rem}\label{rem:toric-normalization}
Let $L$ be an ample line bundle on a projective variety $X$, and let $W_\bullet=\bigoplus_{k\geq 0}H^0(X,kL)$ be its complete graded linear series.
Writing $\Delta=\Delta_\nu(L)$, the inequality \ref{eq:ito} reads
\begin{align*}
\ep(X,L;r)\geq\ep(\Delta;r).
\end{align*}
If $\nu$ comes from a complete flag and its value semigroup $\Gamma$ is finitely generated, this inequality also follows from Anderson's toric degeneration.
Indeed, for a sufficiently divisible positive integer $q$, applying \cite[Theorem~1.1(a)]{Anderson} to the $q$th Veronese subring gives a flat degeneration of $(X,qL)$ to $(X_0,\calo_{X_0}(q))$, where $X_0=\Proj K[\Gamma]$.
The normalization of $X_0$, polarized by the pullback of $\calo_{X_0}(q)$, is the toric variety associated to $q\Delta$.
Thus
\begin{align*}
q\,\ep(X,L;r)
=\ep(X,qL;r)
\geq\ep(X_0,\calo_{X_0}(q);r)
=\ep(q\Delta;r)
=q\,\ep(\Delta;r).
\end{align*}
The inequality follows from openness of ampleness in the family of blow-ups at $r$ distinct smooth points.
Since the chosen points lie in the dense torus, blowing up their preimages in the normalization of $X_0$ gives the normalization of the blow-up of $X_0$.
The equality $\ep(X_0,\calo_{X_0}(q);r)=\ep(q\Delta;r)$ then follows because a line bundle is nef if and only if its pullback to the normalization is nef.
\end{rem}

To prove Theorem~\ref{thm:ito-comparison}, we first compare jet separation in a fixed degree.

\begin{prop}\label{prop:finite-jet-comparison}
Let $W\subset H^0(U,\mathcal L)$ be a finite-dimensional space of sections and put $S=\nu(W\setminus\{0\})$, with $\nu$ as in \ref{eq:local-valuation}.
Then, for every $r\geq1$,
\begin{align}\label{eq:finite-jet-comparison}
s_r(W)\geq s_r(\calm(S)).
\end{align}
\end{prop}
\par\vspace{.4\baselineskip}

Appendix~\ref{sec:formal-jets} gives a proof for formal parameters in arbitrary characteristic.

\begin{proof}[Proof over $\C$ in analytic local coordinates]
The analytic coordinates $z_1,\ldots,z_n$ identify a neighborhood $V$ of $p$ in $U$ with a neighborhood of the origin in $\C^n$.
Trivialize $\mathcal L$ on $V$ and choose a basis $f_1,\ldots,f_N$ of $W$ with distinct least exponents $u_1,\ldots,u_N$.
Then $S=\{u_1,\ldots,u_N\}$ by \ref{eq:one-dimensional-leaves}.
After normalizing the leading coefficients, we have
\begin{align*}
f_j(z)=z^{u_j}+\sum_{u\succ u_j}c_{j,u}z^u.
\end{align*}
By \cite[Lemma~5.4]{Ito}, there exists $\lambda\in\Z_{>0}^n$ such that $\lambda\cdot u>\lambda\cdot u_j$ for every $j$ and every $u\succ u_j$.

In the coordinates $(s,z)$ on $\C\times\C^n$, write $s^\lambda z=(s^{\lambda_1}z_1,\ldots,s^{\lambda_n}z_n)$.
For $s\ne0$ and $s^\lambda z\in V$, set
\begin{align*}
F_j(s,z)
=s^{-\lambda\cdot u_j}f_j(s^\lambda z)=z^{u_j}+\sum_{u\succ u_j}c_{j,u}s^{\lambda\cdot(u-u_j)}z^u.
\end{align*}
For each $Q\in(\C^*)^n$, this expansion extends holomorphically to a neighborhood of $(0,Q)$ and gives $F_j(0,z)=z^{u_j}$.

Put $W_s=\langle F_1(s,-),\ldots,F_N(s,-)\rangle$.
For $s\ne0$, this is $W$ after the change of coordinates $z\mapsto s^\lambda z$, while at $s=0$ we obtain
\begin{align*}
W_0=\langle z^{u_1},\ldots,z^{u_N}\rangle=\calm(S).
\end{align*}

Suppose that $\calm(S)$ separates $m$-jets at distinct points $Q_1,\ldots,Q_r\in(\C^*)^n$.
Since $s^\lambda Q_i\to 0$ as $s\to 0$, for all sufficiently small $s\ne 0$ the map $z\mapsto s^\lambda z$ sends a neighborhood of each $Q_i$ into $V$, so $F_j(s,-)$ is holomorphic there.
Using the extension $F_j(0,z)=z^{u_j}$ at $s=0$, we may therefore consider the jet evaluation map
\begin{align*}
\operatorname{ev}_s\colon W_s\longrightarrow
\bigoplus_{i=1}^r \calo^{\mathrm{an}}_{\C^n,Q_i}/\mathfrak m_{Q_i}^{m+1},
\qquad
g\longmapsto \bigl(g\bmod\mathfrak m_{Q_i}^{m+1}\bigr)_{i=1}^r.
\end{align*}
At $s=0$, this map is surjective by assumption, since $W_0=\calm(S)$.
The images of the basis elements $F_j(s,-)$ depend holomorphically on $s$, so $\operatorname{ev}_s$ remains surjective for all sufficiently small $s$.
For such $s\ne0$, the change of coordinates $z\mapsto s^\lambda z$ shows that $W$ separates $m$-jets at $s^\lambda Q_1,\ldots,s^\lambda Q_r\in V$.
Since jet separation is Zariski open on $\operatorname{Conf}_r(U)$, the assertion follows.
\end{proof}

The next lemma relates the Seshadri constant of a graded monomial series to that of its convex body.
For finitely generated $\Gamma$, this reflects invariance under normalization as in Remark~\ref{rem:toric-normalization}.

\begin{lem}\label{lem:semigroup-constant}
Let $\Gamma\subset \N\times\Z^n$ be an additive subsemigroup that generates $\Z\times\Z^n$ as a group.
For each $k\geq0$, set $\Gamma_k=\{u\in\Z^n:(k,u)\in\Gamma\}$, and assume that $\Gamma_0=\{0\}$.
Suppose that
\begin{align*}
\Delta:=\overline{\conv}\left(\bigcup_{k\geq1}\frac{1}{k}\Gamma_k\right)
\end{align*}
is bounded.
Then $\Delta$ is a convex body, the graded monomial series
\begin{align*}
W(\Gamma)_\bullet:=\bigoplus_{k\geq0}\calm(\Gamma_k)
\end{align*}
is birational, and for every $r\geq1$, we have
\begin{align}\label{eq:semigroup-constant}
\ep(W(\Gamma)_\bullet;r)=\ep(\Delta;r).
\end{align}
\end{lem}

\begin{proof}
The positive-degree elements of $\Gamma$ span $\R^{n+1}$ because $\Gamma$ generates $\Z\times\Z^n$.
It follows that their normalized exponents $u/k$ span $\R^n$ affinely.
Thus $\Delta$ has nonempty interior and is a convex body.

The positive degrees occurring in $\Gamma$ have greatest common divisor one, so $\Gamma_k\ne\varnothing$ for all sufficiently large $k$.
For each standard basis vector $e_i$, we can write $(0,e_i)$ as the difference of two elements of $\Gamma$ of the same degree.
The ratio of the corresponding monomials is $\chi^{e_i}$.
Multiplying both monomials by a common monomial realizes this ratio in every sufficiently large degree.
Since the characters $\chi^{e_1},\ldots,\chi^{e_n}$ generate the function field of the torus, $W(\Gamma)_\bullet$ is birational.

The inclusion $\Gamma_k\subset k\Delta\cap\Z^n$ gives $\ep(W(\Gamma)_\bullet;r)\leq\ep(\Delta;r)$.
For the reverse inequality, first suppose that $\Gamma$ is finitely generated.
Since $\Gamma$ generates $\Z^{n+1}$ as a group, \cite[\S3, Proposition~3]{Khovanskii} gives an element $(h,v)\in\Gamma$ such that
\begin{align*}
(h,v)+\bigl(\Cone(\Gamma)\cap\Z^{n+1}\bigr)\subset\Gamma,
\end{align*}
where $\Cone(\Gamma)$ is the real cone generated by $\Gamma$.
Since $\Cone(\Gamma)$ is closed, its slice at height $k$ is $\{k\}\times k\Delta$ for every $k\geq1$.
Hence $v+(k\Delta\cap\Z^n)\subset\Gamma_{k+h}$.
Multiplication by the unit $\chi^v$ on the torus preserves jet separation, so
\begin{align*}
s_r\bigl(\calm(k\Delta\cap\Z^n)\bigr)
\leq s_r\bigl(\calm(\Gamma_{k+h})\bigr).
\end{align*}
After division by $k$, the two sides tend to $\ep(\Delta;r)$ and $\ep(W(\Gamma)_\bullet;r)$, respectively, by \ref{eq:eps-series} and $(k+h)/k\to1$.

In general, write $\Gamma$ as an increasing union of finitely generated subsemigroups $\Gamma^{(j)}$, choosing $\Gamma^{(1)}$ to contain $(0,0)$ and to generate $\Z\times\Z^n$ as a group.
Let $\Delta_j$ be the polytope associated to $\Gamma^{(j)}$.
The increasing union $\bigcup_j\Delta_j$ is convex and dense in $\Delta$, so the interiors of the $\Delta_j$ cover the interior of $\Delta$.
Fix an interior point $a\in\Delta$.
For $0<t<1$, the set $t\Delta+(1-t)a$ is a compact subset of the interior, so it is contained in some $\Delta_j$.
By \ref{eq:body-invariances}, \ref{eq:body-monotonicity}, and the finitely generated case, we obtain
\begin{align*}
t\ep(\Delta;r) =\ep(t\Delta+(1-t)a;r) \leq\ep(\Delta_j;r)
=\ep(W(\Gamma^{(j)})_\bullet;r)
\leq\ep(W(\Gamma)_\bullet;r).
\end{align*}
Letting $t\to1$ proves \ref{eq:semigroup-constant}.
\end{proof}

\begin{proof}[Proof of Theorem~\ref{thm:ito-comparison}]
Let $\Gamma$ be the value semigroup of $W_\bullet$, so that $\Gamma_k=\nu(W_k\setminus\{0\})$.
We first show that $\langle\Gamma\rangle_\Z=\Z\times\Z^n$, where $\langle\Gamma\rangle_\Z$ is the subgroup generated by $\Gamma$.

By birationality, every $F\in K(U)^*$ is a rational expression in ratios of sections of a fixed sufficiently large degree.
Clearing denominators, we can write $F=s_1/s_2$ for nonzero sections $s_1,s_2\in W_j$ of a common degree $j$.
It follows that
\begin{align*}
(0,\nu(F))=(j,\nu(s_1))-(j,\nu(s_2))\in\langle\Gamma\rangle_\Z.
\end{align*}
By \ref{eq:full-value-group}, $\langle\Gamma\rangle_\Z$ therefore contains $\{0\}\times\Z^n$.
Since $W_k\ne0$ for all sufficiently large $k$, taking nonzero sections in two consecutive degrees also gives an element of degree one in $\langle\Gamma\rangle_\Z$.
This proves $\langle\Gamma\rangle_\Z=\Z\times\Z^n$.

Since $\Delta_\nu(W_\bullet)$ is bounded, Lemma~\ref{lem:semigroup-constant} shows that it is a convex body and that $W(\Gamma)_\bullet$ is birational.
For each $k\geq1$, Proposition~\ref{prop:finite-jet-comparison} gives $s_r(W_k)\geq s_r(\calm(\Gamma_k))$.
Dividing by $k$ and taking the supremum over $k\geq1$, we obtain
\begin{align*}
\ep(W_\bullet;r)\geq\ep(W(\Gamma)_\bullet;r)=\ep(\Delta_\nu(W_\bullet);r),
\end{align*}
where the equality follows from Lemma~\ref{lem:semigroup-constant}.
\end{proof}

\subsection{A criterion for equality of convex bodies}

We will use the following lemma to compute Newton--Okounkov bodies in later sections.

\begin{lem}\label{lem:body-comparison}
Let $W_\bullet$ be a birational graded linear series on a variety $U$ of dimension $n$, and let $\nu$ be a valuation as in \ref{eq:local-valuation}.
Let $Q\subset\R^n$ be a convex body.
Assume that
\begin{align}\label{eq:body-hypothesis}
\nu(W_k\setminus\{0\})\subset kQ,\qquad
\dim_K W_k=\vol(Q)k^n+o(k^n).
\end{align}
Then $\Delta_\nu(W_\bullet)=Q$, and hence $\ep(W_\bullet;r)\geq\ep(Q;r)$.
\end{lem}
\begin{proof}
Put $S_k=\nu(W_k\setminus\{0\})$ and $H=\nu(K(U)^*)\subset\Z^n$.
For $k\gg0$, choose $0\ne s_k\in W_k$ and put $u_k=\nu(s_k)$.
Since the ratio of any two nonzero sections of $W_k$ lies in $K(U)^*$, we have $S_k\subset kQ\cap(u_k+H)$.
By \ref{eq:one-dimensional-leaves} and \ref{eq:body-hypothesis},
\begin{align*}
\# S_k=\dim_K W_k=\vol(Q)k^n+o(k^n).
\end{align*}
If $H$ had rank $h<n$, each coset of $H$ would meet $kQ$ in at most $O(k^h)$ points, uniformly in the coset, since $Q$ is bounded.
As $\vol(Q)>0$, $H$ has finite index $I=[\Z^n:H]$.
Each of its finitely many cosets has lattice-point count $\vol(Q)k^n/I+o(k^n)$ in $kQ$.
Dividing $\#S_k\leq\#(kQ\cap(u_k+H))$ by $k^n$ and letting $k\to\infty$ gives $\vol(Q)\leq\vol(Q)/I$.
Since $\vol(Q)>0$, we have $I=1$ and hence $H=\nu(K(U)^*)=\Z^n$, as required in \ref{eq:full-value-group}.

Now $\Delta=\Delta_\nu(W_\bullet)$ lies in $Q$, so it is bounded and Theorem~\ref{thm:ito-comparison} applies.
The lattice-point estimate for $\Delta$ gives
\begin{align*}
\dim_K W_k=\#S_k\leq\#(k\Delta\cap\Z^n)
=\vol(\Delta)k^n+o(k^n).
\end{align*}
Comparing with \ref{eq:body-hypothesis} yields $\vol(Q)\leq\vol(\Delta)$.
Since $\Delta\subset Q$ and both are convex bodies, equality of their volumes implies $\Delta=Q$.
The inequality $\ep(W_\bullet;r)\geq\ep(Q;r)$ then follows from \ref{eq:ito}.
\end{proof}

\section{Compression of convex bodies}\label{sec:compression}

To compress a convex body $Q$ in a coordinate direction, we translate each slice parallel to that axis until its lower endpoint lies on the corresponding coordinate hyperplane.
Blaschke introduced this operation in 1917 \cite{Blaschke}.
For a modern formulation of \emph{Blaschke shaking}, see \cite[\S3]{FreyerLucas}.
In his work on fat points, Evain compresses a finite set of lattice points by moving the points on each parallel lattice line to consecutive positions \cite[Definition~12]{Evain}.
Gundlach \cite[Theorems~12 and~13]{Gundlach} uses successive slices to describe lexicographic standard monomials and their limiting convex body.
OpenAI uses such compressions in \cite[Proposition~3.4]{Surface} and \cite[proof of Proposition~4.1]{Higher}.
After a lattice translation of $Q$, we realize its compression as the Newton--Okounkov body of the associated monomial series.

\subsection{Compression in a coordinate direction}\label{sec:coordinate-compression}
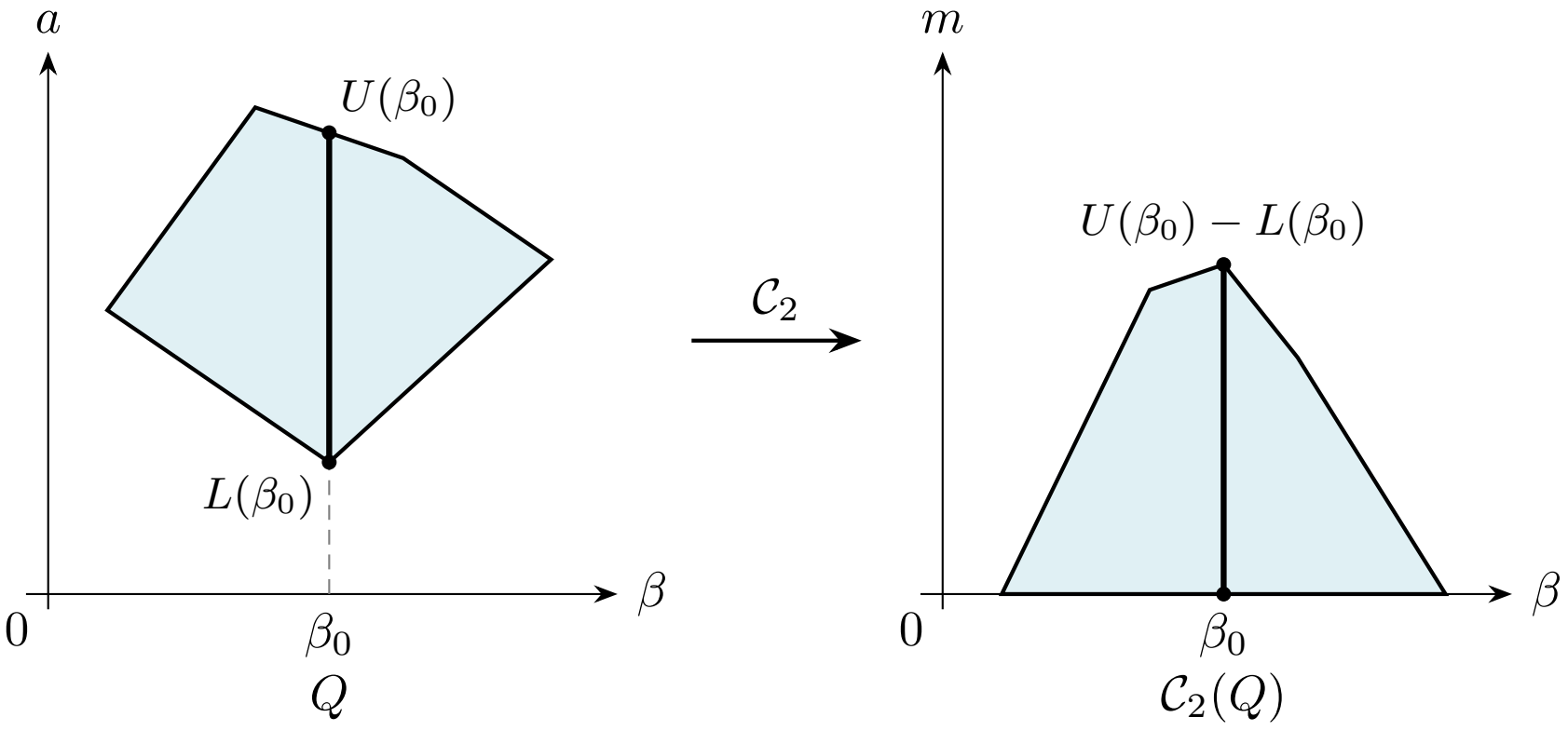
\begin{figure}[htbp]
\centering
\begin{tikzpicture}[x=1.05cm,y=.72cm,font=\small,>=Stealth]
\begin{scope}
  \fill[polytopeFill] (.4,2.8)--(1.4,4.8)--(2.4,4.3)--(3.4,3.3)--(1.9,1.3)--cycle;
  \draw[->] (-.15,0)--(3.85,0) node[right] {$\beta$};
  \draw[->] (0,-.15)--(0,5.35) node[above] {$a$};
  \draw[thick] (.4,2.8)--(1.4,4.8)--(2.4,4.3)--(3.4,3.3)--(1.9,1.3)--cycle;
  \draw[gray,densely dashed] (1.9,0)--(1.9,1.3);
  \draw[very thick] (1.9,1.3)--(1.9,4.55);
  \fill (1.9,1.3) circle (1.5pt) (1.9,4.55) circle (1.5pt);
  \node[below left,font=\footnotesize,inner sep=2pt] at (1.88,1.28) {$L(\beta_0)$};
  \node[above right,font=\footnotesize,inner sep=2pt] at (1.9,4.55) {$U(\beta_0)$};
  \node[below left] at (0,0) {$0$};
  \node[below] at (1.9,0) {$\beta_0$};
  \node at (1.9,-1.02) {$Q$};
\end{scope}
\draw[->,thick] (4.35,2.5)--(5.5,2.5) node[midway,above] {$\mathcal C_2$};
\begin{scope}[xshift=6.35cm]
  \fill[polytopeFill] (.4,0)--(1.4,3)--(1.9,3.25)--(2.4,{7/3})--(3.4,0)--cycle;
  \draw[->] (-.15,0)--(3.85,0) node[right] {$\beta$};
  \draw[->] (0,-.15)--(0,5.35) node[above] {$m$};
  \draw[thick] (.4,0)--(1.4,3)--(1.9,3.25)--(2.4,{7/3})--(3.4,0)--cycle;
  \draw[very thick] (1.9,0)--(1.9,3.25);
  \fill (1.9,0) circle (1.5pt) (1.9,3.25) circle (1.5pt);
  \node[above,font=\footnotesize] at (1.9,3.25) {$U(\beta_0)-L(\beta_0)$};
  \node[below left] at (0,0) {$0$};
  \node[below] at (1.9,0) {$\beta_0$};
  \node at (1.9,-1.02) {$\mathcal C_2(Q)$};
\end{scope}
\end{tikzpicture}
\caption{Compression in the second coordinate.
}
\label{fig:body-compression}
\end{figure}

Fix a basis of the character lattice $M$ and use it to identify $M_\R$ with $\R^n$.
Let $Q\subset\R^{n-1}\times\R$ be a convex body, and let $B$ be its projection onto $\R^{n-1}$.
For $\beta\in B$, write
\begin{align*}
\{a\in\R:(\beta,a)\in Q\}=[L(\beta),U(\beta)].
\end{align*}
The \emph{compression of $Q$ in the last coordinate} is
\begin{align*}
\mathcal C_n(Q)=\{(\beta,m):\beta\in B,\quad
              0\leq m\leq U(\beta)-L(\beta)\}.
\end{align*}
As Figure~\ref{fig:body-compression} illustrates, the fiber over $\beta$ keeps its length and starts at $m=0$.
We write $\mathcal C_i(Q)$ for the same construction in the $i$-th coordinate.

We now compare the Seshadri constant of a convex body with that of its compression.

\begin{prop}\label{prop:compression}
For a convex body $Q\subset M_\R$ and any coordinate $i$ of the chosen basis, $\mathcal C_i(Q)$ is a convex body of the same volume as $Q$.
Moreover,
\begin{align}\label{eq:operations-comparison}
\ep(Q;r)\geq\ep(\mathcal C_i(Q);r)\qquad(r\geq1).
\end{align}
\end{prop}
\par\vspace{.4\baselineskip}

\subsection{Compression as a Newton--Okounkov body}
The main step in the proof of Proposition~\ref{prop:compression} is to realize the compressed body as a Newton--Okounkov body.
For a related description of Newton--Okounkov bodies on complexity-one $T$-varieties over $\C$, see Petersen \cite[Theorem~3.9]{Petersen}.
Pabiniak \cite{Pabiniak} describes joint work with Tolman in which the values of a lowest-term valuation are computed by sliding lattice points along parallel lines.

After permuting the coordinates, we may assume that $i=n$.
For any $v=(u,a)\in\Z^{n-1}\times\Z$, we have
$\mathcal C_n(Q+v)=\mathcal C_n(Q)+(u,0)$.
Thus, by \ref{eq:body-invariances}, it suffices to prove Proposition~\ref{prop:compression} after replacing $Q$ by a lattice translate contained in $\R_{\geq0}^n$.
The spaces $W_{Q,k}$ then consist of polynomials on $\mathbb A^n$.
Since the torus is dense in $\mathbb A^n$, viewing these spaces on $\mathbb A^n$ does not change $s_r(W_{Q,k})$.

Let $x_1,\ldots,x_n$ be the standard coordinates on $\mathbb A^n$, and write $x'=(x_1,\ldots,x_{n-1})$.
Consider the flag
\begin{align*}
\mathbb A^n\supset V(x_1)\supset\cdots\supset V(x_1,\ldots,x_{n-1})\supset\{p\},
\qquad p=(0,\ldots,0,1).
\end{align*}
The associated flag valuation $\nu$ is given by the lexicographic order in the local coordinates $x_1,\ldots,x_{n-1},x_n-1$ at $p$.
For a nonzero Laurent polynomial $f=\sum_\beta (x')^\beta f_\beta(x_n)$, let $\beta_0$ be the lexicographically least $\beta$ for which $f_\beta\ne0$.
Then
\begin{align*}
\nu(f)=\bigl(\beta_0,\ord_{x_n=1}f_{\beta_0}\bigr).
\end{align*}

\begin{prop}\label{prop:compression-body}
Let $Q\subset\R_{\geq0}^n$ be a convex body, and regard $W_{Q,\bullet}$ as a graded linear series of the trivial line bundle on $\mathbb A^n$.
For the flag valuation $\nu$ defined above, we have
\begin{align*}
\Delta_\nu(W_{Q,\bullet})=\mathcal C_n(Q).
\end{align*}
\end{prop}
\par\vspace{.4\baselineskip}

To prove Proposition~\ref{prop:compression-body}, we first describe compression for the finite sets of exponents that occur in each degree.
For a finite set $S\subset \Z^n$, put $W_\beta=\Span_K\{x_n^a:(\beta,a)\in S\}\subset K[x_n^{\pm1}]$.
We define the \emph{compression of $S$ in the last coordinate} by
\begin{align*}
\mathcal C_n(S):=
\bigcup_{\beta:\, W_\beta\ne0}\{(\beta,\ord_{x_n=1}g):0\ne g\in W_\beta\}.
\end{align*}
We define $\mathcal C_i(S)$ for the other coordinates by permuting the coordinates of $S$.
Using the extension of $\nu$ to the function field, we obtain
\begin{align}\label{eq:compression}
\nu(\calm(S)\setminus\{0\})=\mathcal C_n(S).
\end{align}
Indeed, any pair on the right is the value of the term $(x')^\beta g\in\calm(S)$.

If $a_-$ and $a_+$ are the least and greatest exponents in the nonempty fiber over $\beta$, then $x_n^{-a_-}W_\beta\subset K[x_n]_{\leq a_+-a_-}$.
Since multiplication by $x_n^{-a_-}$ does not change the order at $1$,
\begin{align}\label{eq:fiber-order-bound}
0\leq\ord_{x_n=1}g\leq a_+-a_-
\qquad\text{for every }0\ne g\in W_\beta.
\end{align}

If the exponents in the fiber over $\beta$ are consecutive, that is, if
$W_\beta=\operatorname{span}_K\{x_n^j \mid a_-\leq j\leq a_+\}$,
then in every characteristic we have
\begin{align}\label{eq:consecutive-fiber}
\{\ord_{x_n=1}g:0\ne g\in W_\beta\}=\{0,\ldots,a_+-a_-\}.
\end{align}
Indeed, the Laurent polynomials $x_n^{a_-}(x_n-1)^j$ for $0\leq j\leq a_+-a_-$ form a basis of $W_\beta$ and have orders $j$ at $1$.

In characteristic zero, if the fiber consists of $N_\beta$ exponents $a_1<\cdots<a_{N_\beta}$, then
\begin{align}\label{eq:char-zero-fiber}
\{\ord_{x_n=1}g:0\ne g\in W_\beta\}=\{0,\ldots,N_\beta-1\}.
\end{align}
Indeed, the coefficient of $(x_n-1)^j$ in the expansion of $x_n^{a_i}$ at $1$ is $\binom{a_i}{j}$.
By the Vandermonde determinant formula, the coefficient matrix $\bigl(\binom{a_i}{j}\bigr)_{1\leq i\leq N_\beta,\,0\leq j<N_\beta}$ has determinant
$\prod_{i<l}(a_l-a_i)/\prod_{j=0}^{N_\beta-1}j!$, which is nonzero in characteristic zero.
Thus the first $N_\beta$ Taylor coefficients can be prescribed arbitrarily and determine a unique element of $W_\beta$.

\begin{rem}\label{rem:row-order}
For $v=(u,a)\in\Z^{n-1}\times\Z$, we have $\nu(x^v)=(u,0)$ since $x_n$ is a unit at $p$.
Thus $\mathcal C_n(S+v)=\mathcal C_n(S)+(u,0)$ for every finite $S\subset\Z^n$.
\end{rem}

\begin{proof}[Proof of Proposition~\ref{prop:compression-body}]
Write $Q'=\mathcal C_n(Q)$.
The function $U-L$ is concave on $B$, so $Q'$ is convex.
It is compact as the image of the compact set of triples $(\beta,a,b)$ satisfying $(\beta,a),(\beta,b)\in Q$ and $a\leq b$ under the map $(\beta,a,b)\mapsto(\beta,b-a)$.
Integration of the fiber lengths gives $\vol(Q')=\vol(Q)>0$, so $Q'$ has nonempty interior.

In degree $k$, the last-coordinate exponents of $W_{Q,k}$ over $\beta\in kB\cap\Z^{n-1}$ lie in $[kL(\beta/k),kU(\beta/k)]$.
By \ref{eq:compression} and \ref{eq:fiber-order-bound}, a value with first $n-1$ coordinates $\beta$ has last coordinate between $0$ and $k(U(\beta/k)-L(\beta/k))$.
Together with the lattice-point count, this gives
\begin{align*}
\nu(W_{Q,k}\setminus\{0\})\subset kQ',
\qquad
\dim W_{Q,k}=\#(kQ\cap\Z^n)=\vol(Q')k^n+o(k^n).
\end{align*}
Since $W_{Q,\bullet}$ is birational, Lemma~\ref{lem:body-comparison} gives $\Delta_\nu(W_{Q,\bullet})=Q'$.
\end{proof}

\begin{proof}[Proof of Proposition~\ref{prop:compression}]
By the reduction at the beginning of this subsection, we may assume that $i=n$ and $Q\subset\R_{\geq0}^n$.
We have seen that $\mathcal C_n(Q)$ is a convex body of the same volume as $Q$.
Applying \ref{eq:ito} to $W_{Q,\bullet}$ and using Proposition~\ref{prop:compression-body}, we obtain
\[
\ep(Q;r)=\ep(W_{Q,\bullet};r)
\geq\ep(\Delta_\nu(W_{Q,\bullet});r)
=\ep(\mathcal C_n(Q);r).\qedhere
\]
\end{proof}

\section{Nodal valuations on polarized surfaces}\label{sec:nodal-construction}\label{sec:node}
To obtain a continuously varying family of Newton--Okounkov bodies for a fixed polarized surface $(X,L)$, we use a valuation at a node.

Let $L$ be an ample line bundle on a projective surface $X$.
Suppose that, for some integer $d\geq1$, $|dL|$ contains an integral curve $C$ with an ordinary node at a smooth point $p$ of $X$.
Following \cite[Section~3]{Surface}, we use the two branches at $p$ to define a family of \emph{nodal valuations} $\nu_t$.
A bound on the sum of the orders on the two branches lets us compute $\Delta_{\nu_t}(L)$ explicitly.

\subsection{Monomial orders at a node}\label{sec:node-orders}
Let $g$ be a local equation of $C$ at $p$.
Since $p$ is an ordinary node, there are formal parameters $\xi,\eta$ such that $g=\xi\eta$.

For $t\geq0$, order the monomials by
\begin{align*}
\xi^\alpha\eta^\beta\prec_t\xi^{\alpha'}\eta^{\beta'}
\quad\Longleftrightarrow\quad
(\alpha+t\beta,\beta)<_{\mathrm{lex}}
(\alpha'+t\beta',\beta').
\end{align*}
For fixed $t>0$ and any $B\in\R$, only finitely many monomials $\xi^\alpha\eta^\beta$ have weight $\alpha+t\beta\leq B$.
For $t=0$, this is the usual lexicographic order on $(\alpha,\beta)$.
Thus $\prec_t$ is a monomial order in both cases.
The resulting valuation is
\begin{align}\label{eq:nodal-valuation}
\nu_t(f)=\min_{\prec_t}\{(\alpha,\beta):\lambda_{\alpha\beta}\ne0\}
\quad\text{for}\quad
0\ne f=\sum_{\alpha,\beta\geq0}\lambda_{\alpha\beta}\xi^\alpha\eta^\beta.
\end{align}

For weighted monomial valuations in the plane and their relation to Nagata's conjecture, see \cite[Definition~2.2 and \S4]{DHKRS}.
For a nodal plane cubic, Liu--Xu--Zhuang study the real-valued monomial valuation with weights $(1,t)$ in the two branch coordinates \cite[Section~6]{LXZ}.
Our valuation $\nu_t$ also records the least exponent among terms of minimal weight.

Write $\nu_t(f)=(\alpha_0,\beta_0)$ and let $\mu=\alpha_0+t\beta_0$ be the \emph{weight} of the least exponent.
If both restrictions $f(\xi,0)$ and $f(0,\eta)$ are nonzero, write $A=\ord_\xi f(\xi,0)$ and $B=\ord_\eta f(0,\eta)$.
The terms with exponents $(A,0)$ and $(0,B)$ occur in $f$, so
\begin{align}\label{eq:nodal-branch-orders}
\mu\leq A,\qquad \mu\leq tB.
\end{align}
At $t=0$, the least exponent is $(0,B)$.

To check the full value group condition \ref{eq:full-value-group}, choose $v\in\mathfrak m_{X,p}$ congruent to $\xi+\eta$ modulo $\widehat{\mathfrak m}_p^2$.
Then $\nu_t(v)=(0,1)$ for $0\leq t<1$ and $\nu_t(v)=(1,0)$ for $t\geq1$.
In either case, $\nu_t(v)$ and $\nu_t(g)=(1,1)$ generate $\Z^2$.

\subsection{The polygon \texorpdfstring{$Q_t$}{Q(t)}}\label{sec:nodal-polygons}

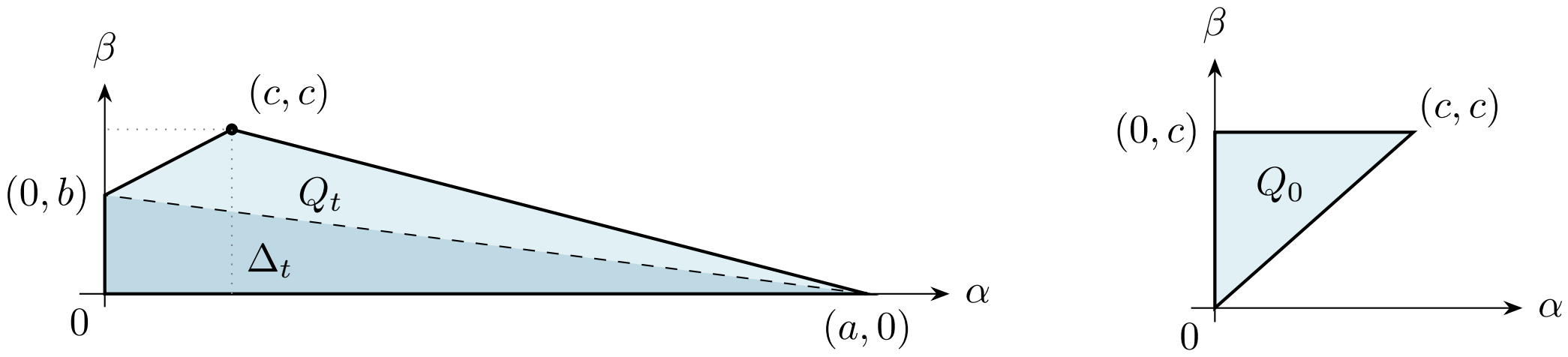
\begin{figure}[htbp]
\centering
\begin{tikzpicture}[x=1.12cm,y=1.45cm,font=\small,>=Stealth]
\fill[polytopeFill] (0,0)--(6,0)--(1,1)--(0,.6)--cycle;
\fill[polytopeInner] (0,0)--(6,0)--(0,.6)--cycle;
\draw[->] (-.2,0)--(6.65,0) node[right] {$\alpha$};
\draw[->] (0,-.08)--(0,1.28) node[above] {$\beta$};
\draw[thick] (0,0)--(6,0)--(1,1)--(0,.6)--cycle;
\draw[dashed] (6,0)--(0,.6);
\fill (1,1) circle (1.5pt);
\draw[gray,dotted] (1,0)--(1,1)--(0,1);
\node[below left] at (0,0) {$0$};
\node[below] at (6,0) {$(a,0)$};
\node[left] at (0,.6) {$(0,b)$};
\node[above right] at (1,1) {$(c,c)$};
\node at (1.3,.2) {$\Delta_t$};
\node at (1.7,.60) {$Q_t$};
\end{tikzpicture}\hspace{7mm}
\begin{tikzpicture}[x=1.75cm,y=1.55cm,font=\small,>=Stealth]
\fill[polytopeFill] (0,0)--(1,1)--(0,1)--cycle;
\draw[->] (-.12,0)--(1.55,0) node[right] {$\alpha$};
\draw[->] (0,-.08)--(0,1.42) node[above] {$\beta$};
\draw[thick] (0,0)--(1,1)--(0,1)--cycle;
\node[below left] at (0,0) {$0$};
\node[left] at (0,1) {$(0,c)$};
\node[above right,inner sep=1pt] at (1,1) {$(c,c)$};
\node at (.33,.7) {$Q_0$};
\end{tikzpicture}
\caption{$Q_t$ for $t>0$ (left) and $Q_0$ for $T=1$ (right).}
\label{fig:nodal-regions}
\end{figure}

Let $H,c>0$ be real numbers, and put $T=H/c^2$.
For $t\geq0$, define
\begin{align}\label{eq:abc}
a=\frac{cTt}{1+t},\qquad b=\frac{cT}{1+t},
\end{align}
so that $a=tb$ and $a+b=cT$.
Set
\begin{align*}
\Delta_t=\conv\{(0,0),(a,0),(0,b)\},\qquad
Q_t=\conv\bigl(\Delta_t\cup\{(c,c)\}\bigr).
\end{align*}
For $t>0$, the triangle $\Delta_t$ is cut out in the first quadrant by $\alpha+t\beta\leq a$.
For $t=0$, it is the segment from $(0,0)$ to $(0,cT)$.
In particular, $Q_0=\conv\{(0,0),(0,cT),(c,c)\}$ (see Figure~\ref{fig:nodal-regions}).
Assume that
\begin{align}\label{eq:nodal-convexity}
(1+t)^2\geq Tt.
\end{align}
This is equivalent to $c(a+b)\geq ab$.
For $t>0$, it places $(c,c)$ on or beyond the side joining $(a,0)$ to $(0,b)$, with equality precisely when $Q_t=\Delta_t$.
Splitting $Q_t$ along the segment from $(0,0)$ to $(c,c)$ gives
\begin{align}\label{eq:quad-area}
\vol(Q_t)=\frac{ca}{2}+\frac{cb}{2}=\frac H2.
\end{align}
The same area formula holds at $t=0$, when $a=0$.
OpenAI \cite[\S3]{Surface} traces the idea of varying the weight to obtain quadrilaterals to \cite[\S5.1 and Corollary~5.8]{CFKLRS}.

\subsection{A nodal curve on a polarized surface}\label{sec:surface-node}
Returning to the surface $(X,L)$ and the nodal curve $C\in|dL|$ fixed above, set
\begin{align*}
H=L^2,\qquad c=\frac1d,\qquad T=d^2H,
\end{align*}
so that $cT=L\cdot C$ and $T=C^2$.
Choose a local trivialization of $L$ near $p$ and branch parameters such that a defining section of $C$ is represented by $g=\xi\eta$.
We apply the valuation $\nu_t$ in \ref{eq:nodal-valuation} to the complete graded linear series of $L$.

\begin{prop}\label{prop:surface-node-body}
If $t\geq0$ satisfies \ref{eq:nodal-convexity}, then
\begin{align*}
\Delta_{\nu_t}(L)=
\conv\left\{(0,0),
\left(\frac{dHt}{1+t},0\right),
\left(\frac1d,\frac1d\right),
\left(0,\frac{dH}{1+t}\right)\right\}=Q_t.
\end{align*}
In particular,
\begin{align*}
\ep(X,L;r)\geq\ep(Q_t;r)\qquad(r\geq1).
\end{align*}
\end{prop}
\begin{proof}
Let $\sigma_C\in H^0(X,dL)$ define $C$.
For $0\ne s\in H^0(X,kL)$, write $s=\sigma_C^m s_0$ with $m$ maximal.
In particular, $s_0\in H^0(X,\rho L)$ for $\rho=k-md\geq0$.
The maximality of $m$ gives $s_0|_C\ne0$.
Put $D_0=\operatorname{div}(s_0)$.

Let $f_0$ be the local expression of $s_0$, so that $s$ is represented by $g^m f_0$.
On the normalization of $C$, the pullback of $s_0|_C$ is a nonzero section of a line bundle of degree $\rho(L\cdot C)=\rho cT$.
Its orders of vanishing at the two points over $p$ are $A=\ord_\xi f_0(\xi,0)$ and $B=\ord_\eta f_0(0,\eta)$, so
\begin{align*}
A+B=I_p(D_0,C)\leq D_0\cdot C=\rho cT.
\end{align*}
For $t>0$, write $\nu_t(f_0)=(\alpha_0,\beta_0)$ and put $\mu=\alpha_0+t\beta_0$.
By \ref{eq:nodal-branch-orders}, $A\geq\mu$ and $B\geq\mu/t$, so
\begin{align*}
\mu(1+1/t)\leq A+B\leq\rho cT.
\end{align*}
By \ref{eq:abc}, this gives
\begin{align}\label{eq:residual-weight}
\alpha_0+t\beta_0=\mu\leq\rho a.
\end{align}
Thus $\nu_t(f_0)\in\rho\Delta_t$.
For $t=0$, we have $\nu_0(f_0)=(0,B)$ by definition.
Since $B\leq A+B\leq\rho cT$, we obtain $\nu_0(f_0)\in\rho\Delta_0$.

Since $\nu_t(g)=(1,1)=d(c,c)$ and $md+\rho=k$, we obtain
\begin{align*}
\nu_t(s)=(m,m)+\nu_t(f_0)
\in md(c,c)+\rho\Delta_t\subset kQ_t.
\end{align*}
Finally, $h^0(X,kL)=(H/2)k^2+o(k^2)$ by the Hilbert polynomial of $L$, and $\vol(Q_t)=H/2$ by \ref{eq:quad-area}.
Lemma~\ref{lem:body-comparison} therefore gives the claimed equality of bodies and the inequality of Seshadri constants.
\end{proof}

\section{Planar compression with a prescribed axis length}
\label{sec:planar-compression}

We now use the compressions of \S\ref{sec:compression} to transform the polygon $Q_t$ defined in \S\ref{sec:nodal-polygons} into a triangle with a prescribed axis length.
The construction works for all real $H,c>0$ with $T=H/c^2\geq1$.
Recall that
\begin{align*}
Q_t=\conv\{(0,0),(a,0),(c,c),(0,b)\},
\qquad a=\frac{cTt}{1+t},\qquad b=\frac{cT}{1+t}.
\end{align*}
Throughout this section, we take $t\geq T-1$, so $b\leq c$ and $(1+t)^2\geq T(1+t)>Tt$.
Thus $\vol(Q_t)=H/2$ by \ref{eq:quad-area}.
Here $t=0$ is possible precisely when $T=1$.

\begin{prop}\label{prop:compress-nodal}
Let $H,c>0$ satisfy $T=H/c^2\geq1$.
For every $0<w\leq c$, there is a real number $t\geq T-1$ such that we can transform $Q_t$ into $\Delta(w,H/w)$ using three coordinate compressions and integral changes of basis.
Consequently, for every integer $r\geq1$,
\begin{align}\label{eq:nodal-compression}
\ep(Q_t;r)\geq\ep(\Delta(w,H/w);r).
\end{align}
\end{prop}
\par\vspace{.4\baselineskip}

\subsection{Diagonal compression}\label{sec:diagonal compression}
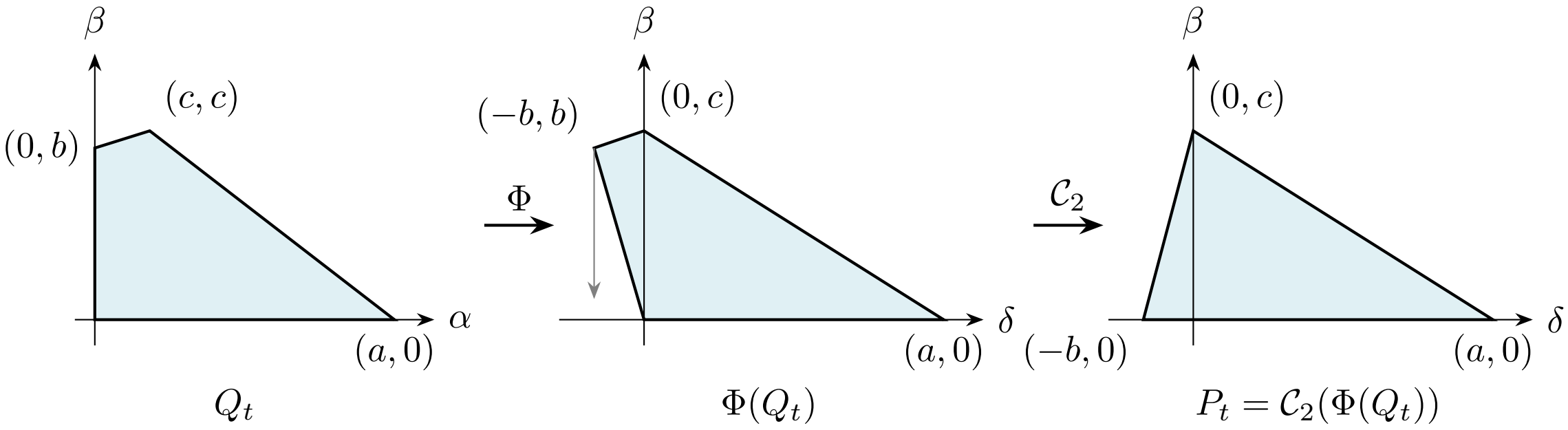
\begin{figure}[htbp]
\centering
\begin{tikzpicture}[x=.48cm,y=1.65cm,font=\small,>=Stealth]
\begin{scope}
\fill[polytopeFill] (0,0)--(6,0)--(1.1,1.1)--(0,1)--cycle;
\draw[->] (-.4,0)--(6.8,0) node[right] {$\alpha$};
\draw[->] (0,-.15)--(0,1.55) node[above] {$\beta$};
\draw[thick] (0,0)--(6,0)--(1.1,1.1)--(0,1)--cycle;
\node[below] at (6,0) {$(a,0)$};
\node[above right] at (1.1,1.1) {$(c,c)$};
\node[left] at (0,1) {$(0,b)$};
\node at (2.8,-.50) {$Q_t$};
\end{scope}
\draw[->,thick] (7.8,.55)--(9.2,.55) node[midway,above] {$\Phi$};
\begin{scope}[shift={(11,0)}]
\fill[polytopeFill] (0,0)--(6,0)--(0,1.1)--(-1,1)--cycle;
\draw[->] (-1.7,0)--(6.8,0) node[right] {$\delta$};
\draw[->] (0,-.15)--(0,1.55) node[above] {$\beta$};
\draw[thick] (0,0)--(6,0)--(0,1.1)--(-1,1)--cycle;
\draw[->,gray] (-1,1)--(-1,.12);
\node[above left] at (-1,1) {$(-b,b)$};
\node[above right] at (0,1.1) {$(0,c)$};
\node[below] at (6,0) {$(a,0)$};
\node at (2.5,-.50) {$\Phi(Q_t)$};
\end{scope}
\draw[->,thick] (18.8,.55)--(20.2,.55) node[midway,above] {$\mathcal C_2$};
\begin{scope}[shift={(22,0)}]
\fill[polytopeFill] (-1,0)--(6,0)--(0,1.1)--cycle;
\draw[->] (-1.7,0)--(6.8,0) node[right] {$\delta$};
\draw[->] (0,-.15)--(0,1.55) node[above] {$\beta$};
\draw[thick] (-1,0)--(6,0)--(0,1.1)--cycle;
\node[below left] at (-1,0) {$(-b,0)$};
\node[above right] at (0,1.1) {$(0,c)$};
\node[below] at (6,0) {$(a,0)$};
\node at (2.5,-.50) {$P_t=\mathcal C_2(\Phi(Q_t))$};
\end{scope}
\end{tikzpicture}
\caption{Diagonal compression of $Q_t$ for $t>0$.}
\label{fig:diagonal-compression}
\end{figure}

Consider the change of coordinates $\Phi(\alpha,\beta)=(\delta,\beta)$, where $\delta=\alpha-\beta$.
It sends the four points defining $Q_t$ to $(0,0)$, $(a,0)$, $(0,c)$, and $(-b,b)$.
Moving the lower endpoint of each vertical slice to the $\delta$-axis, as in Figure~\ref{fig:diagonal-compression}, gives
\begin{align}\label{eq:triangle}
P_t:=\mathcal C_2(\Phi(Q_t))=\conv\{(-b,0),(a,0),(0,c)\},
\qquad \vol(P_t)=\frac H2.
\end{align}
For $t=0$, this gives the triangle with vertices $(-c,0),(0,0),(0,c)$.
By Proposition~\ref{prop:compression} and invariance under the lattice isomorphism $\Phi$,
\begin{align*}
\ep(Q_t;r)\geq\ep(P_t;r).
\end{align*}

\subsection{A lattice projection with prescribed image length}\label{sec:primitive-range}

OpenAI \cite[\S4.1]{Surface} credits Gundlach's work on varying triangles \cite[\S6]{Gundlach} for the idea of varying the triangle used for interpolation.
Set $R=H/w$, so $R\geq cT$.
We show that we can choose $t$ and a lattice projection $\ell$ so that $\ell(P_t)$ has length $R$.
Put
\begin{align*}
j=\left\lceil \frac Rc\right\rceil-1,
\qquad b=R-jc,
\qquad t=\frac{cT}{b}-1.
\end{align*}
Then $0<b\leq c$, so $t\geq T-1$, and \ref{eq:abc} gives $a=cT-b$.
Define $\ell(\delta,\beta)=\delta+j\beta$.
Since $\ell(1,0)=1$, this is a surjection $\Z^2\to\Z$.
Its values on the vertices $(-b,0),(a,0),(0,c)$ of $P_t$ are $-b,a,jc$, respectively.
Since $-b<a$ and $jc-a=R-cT\geq0$ by assumption, its real extension satisfies
\begin{align}\label{eq:prescribed-range}
\ell(P_t)=[-b,jc],\qquad \operatorname{length}\ell(P_t)=b+jc=R.
\end{align}
In particular, when $T=1$ and $R=kc$ for an integer $k\geq1$, the same choice gives $t=0$ and $\ell(\delta,\beta)=\delta+(k-1)\beta$, so $\ell(P_0)=[-c,(k-1)c]$.

\subsection{The last two compressions}\label{sec:last-compressions}

Take the lattice basis $u=(-j,1)$, $u'=(1,0)$.
Writing $(\delta,\beta)=pu+qu'$ gives the change of coordinates $\Psi(\delta,\beta)=(p,q)=(\beta,\delta+j\beta)$, with $q=\ell(\delta,\beta)$.
The vertices of $\Psi(P_t)$ are $(0,q_0),(0,q_1),(c,q_2)$, where
\begin{align*}
q_0=-b<q_1=a\leq q_2=jc,\qquad q_2-q_0=R.
\end{align*}
Thus the edge joining the first two vertices lies on the $q$-axis for every choice of $w$.

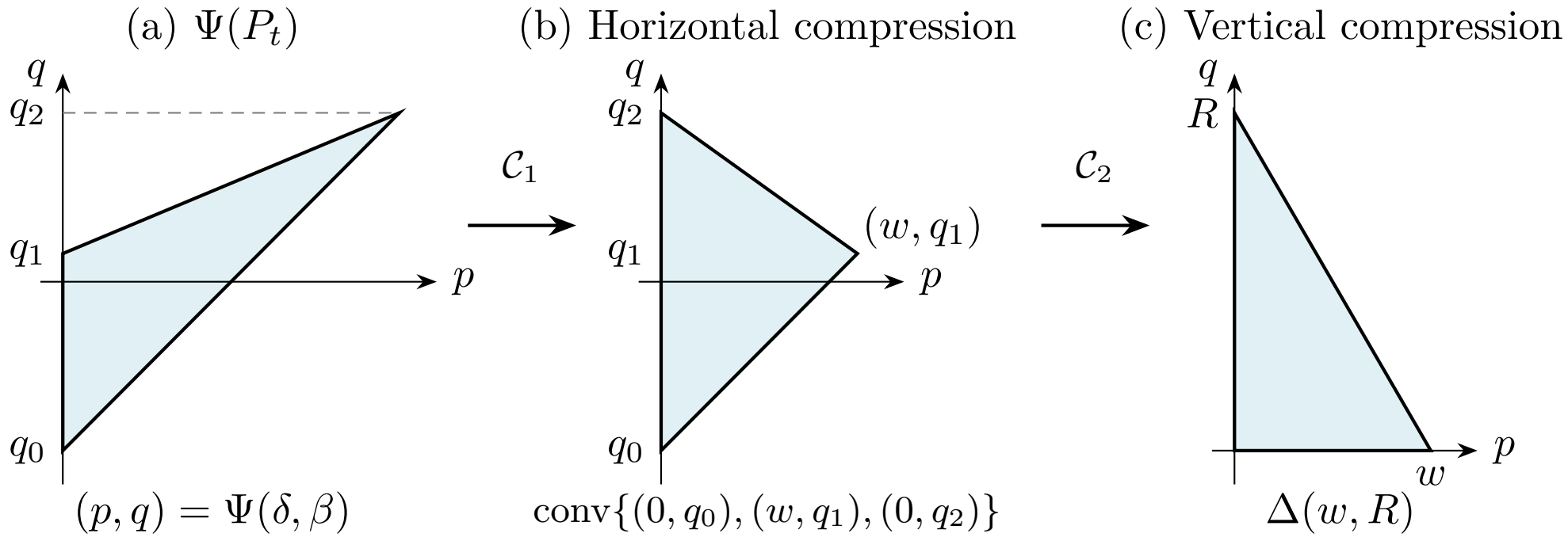
\begin{figure}[htbp]
\centering
\begin{tikzpicture}[x=1.04cm,y=.94cm,font=\small,>=Stealth]
\begin{scope}
\node[align=center] at (1.2,2.25) {(a) $\Psi(P_t)$};
\fill[polytopeFill] (0,-1.5)--(0,.25)--(2.7,1.5)--cycle;
\draw[->] (0,-1.8)--(0,1.85) node[left] {$q$};
\draw[->] (-.18,0)--(3,0) node[right] {$p$};
\draw[gray,densely dashed] (0,1.5)--(2.7,1.5);
\draw[thick] (0,-1.5)--(0,.25)--(2.7,1.5)--cycle;
\foreach \y/\lab in {-1.5/q_0,.25/q_1,1.5/q_2}{
  \node[left] at (0,\y) {$\lab$};
}
\node at (1.2,-2.05) {$(p,q)=\Psi(\delta,\beta)$};
\end{scope}

\draw[->,thick] (3.25,.5)--(4.12,.5);
\node[align=center,font=\footnotesize] at (3.68,1.02)
  {$\mathcal C_1$};

\begin{scope}[shift={(4.8,0)}]
\node[align=center] at (.85,2.25) {(b) Horizontal compression};
\fill[polytopeFill] (0,-1.5)--(1.575,.25)--(0,1.5)--cycle;
\draw[->] (0,-1.8)--(0,1.85) node[left] {$q$};
\draw[->] (-.18,0)--(1.95,0) node[right] {$p$};
\draw[thick] (0,-1.5)--(1.575,.25)--(0,1.5)--cycle;
\foreach \y/\lab in {-1.5/q_0,.25/q_1,1.5/q_2}{
  \node[left] at (0,\y) {$\lab$};
}
\node[above right,inner sep=1pt] at (1.575,.25) {$(w,q_1)$};
\node[align=center,font=\footnotesize] at (.85,-2.05)
  {$\conv\{(0,q_0),(w,q_1),(0,q_2)\}$};
\end{scope}

\draw[->,thick] (7.85,.5)--(8.72,.5);
\node[align=center,font=\footnotesize] at (8.28,1.02)
  {$\mathcal C_2$};

\begin{scope}[shift={(9.4,-1.5)}]
\node[align=center] at (.85,3.75) {(c) Vertical compression};
\fill[polytopeFill] (0,0)--(1.575,0)--(0,3)--cycle;
\draw[->] (0,-.3)--(0,3.35) node[left] {$q$};
\draw[->] (-.18,0)--(1.95,0) node[right] {$p$};
\draw[thick] (0,0)--(1.575,0)--(0,3)--cycle;
\node[left] at (0,3) {$R$};
\node[below] at (1.575,0) {$w$};
\node at (.85,-.55) {$\Delta(w,R)$};
\end{scope}
\end{tikzpicture}
\caption{The last two compressions, shown for $q_1<q_2$.}
\label{fig:last-compressions}
\end{figure}

The length of a horizontal slice of $\Psi(P_t)$ varies linearly between consecutive vertex heights and attains its maximum at $q_1$, even when $q_1=q_2$.
Horizontal compression gives the triangle $\mathcal C_1(\Psi(P_t))$ with base $\{0\}\times[q_0,q_2]$ and altitude $2\vol(P_t)/R=H/R=w$, since compression preserves area.
Its vertical slice lengths decrease linearly from $R$ at $p=0$ to zero at $p=w$.
Thus the two compressions in Figure~\ref{fig:last-compressions} give
\begin{align*}
\mathcal C_1(\Psi(P_t))=\conv\{(0,q_0),(0,q_2),(w,q_1)\},
\qquad \mathcal C_2\mathcal C_1(\Psi(P_t))=\Delta(w,R).
\end{align*}

Applying Proposition~\ref{prop:compression} to these two compressions gives
\begin{align*}
\ep(P_t;r)\geq\ep(\Delta(w,R);r).
\end{align*}
Together with \S\ref{sec:diagonal compression}, this proves Proposition~\ref{prop:compress-nodal}.

\section{Elongated simplices and the surface theorem}

\label{sec:surface-consequences}\label{sec:terminal-blowup}
\subsection{The constant of an elongated simplex}

The compressions described in the introduction reduce the proof to computing $\ep(w\Sigma_r;r)$, where $w>0$ and
\begin{align*}
\Sigma_r=\conv(0,e_1,\ldots,e_{n-1},re_n).
\end{align*}
For each $m\geq0$, OpenAI uses the Chinese remainder theorem in one variable to interpolate $m$-jets at $r$ points by polynomials supported in $(m+1)\Sigma_r$ \cite[Lemma~5.2]{Positive}.
Here we compute $\ep(\Sigma_r;r)$ by blowing up the associated toric variety at the $r$ points where $n$ general hyperplane sections meet.

\begin{prop}\label{prop:terminal}
For every integer $n\geq2$, every integer $r\geq1$, and every real $w>0$,
\begin{align*}
\ep(w\Sigma_r;r)=w.
\end{align*}
\end{prop}
\begin{proof}
By the homogeneity in \ref{eq:body-invariances}, it suffices to take $w=1$.
The polarized toric variety associated to $\Sigma_r$ is the weighted projective space
\begin{align*}
X_r=\PP(1,1,\underbrace{r,\ldots,r}_{n-1})
\qquad\text{with}\qquad A=\calo_{X_r}(r).
\end{align*}
To see this, let $S=K[x,y,z_1,\ldots,z_{n-1}]$, where $x,y$ have weight $1$ and each $z_i$ has weight $r$.
For each $k\geq0$, the lattice points $a=(a_1,\ldots,a_n)\in k\Sigma_r$ correspond bijectively to the monomials of weighted degree $kr$ by
\begin{align*}
a\longmapsto x^b y^{a_n}z_1^{a_1}\cdots z_{n-1}^{a_{n-1}},
\qquad b=kr-a_n-r\sum_{i=1}^{n-1}a_i.
\end{align*}
This correspondence respects multiplication and identifies $W_{\Sigma_r,\bullet}$ with the Veronese subring $\bigoplus_{k\geq0}S_{kr}$, with $S_{kr}$ in degree $k$.
Taking $\operatorname{Proj}$ gives the weighted projective space $X_r$ with polarization $A$.
Each $z_i$ has weight $r$, and the remaining factors of any monomial in $S_{kr}$ form a product of degree-$r$ monomials in $x$ and $y$.
Thus every monomial in $S_{kr}$ is a product of $k$ monomials of weighted degree $r$.
It follows that the Veronese subring is generated in degree one, so $A$ is very ample.
Its Hilbert polynomial has leading coefficient $\vol(\Sigma_r)=r/n!$, since $h^0(X_r,kA)=\#(k\Sigma_r\cap\Z^n)$.
Hence $A^n=r$.

By Bertini's theorem, $n$ general members of $|A|$ meet in $r$ distinct points $Z=\{q_1,\ldots,q_r\}$ in the dense torus.
Their defining sections generate $\mathcal I_Z\otimes A$.
On the blow-up $\pi\colon\widetilde X_r\to X_r$ at these points, with exceptional divisors $E_j$, the line bundle $\pi^*A-\sum_jE_j$ is therefore globally generated, hence nef.
Taking the supremum over all tuples gives
\begin{align*}
\ep(\Sigma_r;r)=\ep(X_r,A;r)\geq\ep(X_r,A;q_1,\ldots,q_r)\geq1,
\end{align*}
where the equality follows from \ref{eq:toric-constant}.
The volume bound \ref{eq:volume-upper} gives the reverse inequality, since $A^n=r$.
\end{proof}

\subsection{The Nagata--Biran--Szemberg conjecture for surfaces}
\begin{thm}[{cf.\ \cite[Theorem~A]{Bruce}}]\label{thm:surface-node}
Let $X$ be a projective surface over an algebraically closed field, and let $L$ be ample.
Suppose that, for some integer $d\geq1$, there is an integral curve $C\in|dL|$ with an ordinary node at a smooth point $p$ of $X$.
Then
\begin{align*}
\ep(X,L;r)=\sqrt{\frac{L^2}{r}}
\qquad\text{for every integer }r\geq d^2L^2.
\end{align*}
\end{thm}

\begin{proof}
Put $H=L^2$, $c=1/d$, and $T=d^2H$.
Since $d$ and $H$ are positive integers, $T\geq1$.
For $r\geq T$, the number $w=\sqrt{H/r}$ satisfies $w\leq c$.
Choose $t\geq T-1$ as in Proposition~\ref{prop:compress-nodal}.
By Propositions~\ref{prop:surface-node-body}, \ref{prop:compress-nodal}, and~\ref{prop:terminal},
\begin{align*}
\ep(X,L;r)\geq\ep(Q_t;r)
\geq\ep\bigl(\Delta(w,H/w);r\bigr)=w,
\end{align*}
where the last equality uses $H/w=rw$.
The volume bound \ref{eq:volume-upper} gives equality.
\end{proof}

Bruce proves the same bound in \cite[Theorem~A]{Bruce} over an uncountable algebraically closed field of characteristic zero, assuming that $X$ is smooth, that $p$ is the only singular point of $C$, and that $p$ is not a base point of $|dL|$.
The computation of $Q_t$ and the comparisons above give a Newton--Okounkov-body approach to the question in \cite[Remark~6.9]{Bruce}.

\subsection{The case of the projective plane}

For $(X,L)=(\PP^2,\calo(1))$, take an integral nodal cubic, so $d=3$.
For example, the cubic $X^2Z+XYZ-Y^3=0$ has an ordinary node at $[0:0:1]$ in every characteristic.
Theorem~\ref{thm:surface-node} therefore applies for every $r\geq9$.

\begin{proof}[Proof of Theorem~\ref{thm:nagata}]
Since $\ep(\PP^2,\calo(1);r)=1/\sqrt r$ for $r\geq9$, at the geometric generic tuple we have
\begin{align*}
\sum_{i=1}^r\operatorname{mult}_{p_i}D\leq\sqrt r\,\deg D
\end{align*}
for every nonzero effective plane curve $D$.
If $r$ is not a square, the right-hand side is irrational and the left-hand side is an integer, so the inequality is strict.
If $r=s^2$ with $s\geq4$, the strict inequality follows from \cite[Chapter~3, \S1, Proposition~1(1)]{Nagata}.
Appendix~\ref{app:square-nagata} gives another proof of the strict inequality in this case by tracking which lattice points occur in each degree of the nodal degeneration.

For each fixed degree and multiplicity vector, the locus of tuples admitting a curve with at least those multiplicities is closed, by the rank condition on the jet evaluation map.
The loci corresponding to violations of the strict inequality are proper and form a countable family.
Thus, when $K$ is uncountable, the strict inequality holds for very general $K$-points.
\end{proof}

For $r=9$, a cubic through the nine points gives equality.

\subsection{Surfaces with a nodal hyperplane section}

Suppose that $K$ has characteristic zero and that $L$ is very ample on the smooth projective surface $X$.
By Zak's classification \cite{Zak} (see also \cite[Theorem~3.1 and Proposition~3.2]{Lvovski}), a general tangent hyperplane for the embedding defined by $|L|$ cuts out an integral curve with exactly one ordinary node and no other singularities, unless $(X,L)$ is one of the following polarized surfaces.
\begin{itemize}
\item $(\PP^2,\calo(1))$,
\item $(\PP^2,\calo(2))$,
\item a scroll over a smooth curve, with the fibers embedded as lines.
\end{itemize}
Outside these three cases, we may take $d=1$ in Theorem~\ref{thm:surface-node}, which gives
\begin{align*}
\ep(X,L;r)=\sqrt{\frac{L^2}{r}}
\qquad\text{for every }r\geq L^2.
\end{align*}
For instance, on any smooth surface of degree $s\geq3$ in $\PP^3$ with its hyperplane bundle, this gives the bound $r\geq s$ of \cite[Corollary~C(3)]{Bruce}.

\section{Higher dimensions: flags, joins, and iteration}
\label{sec:higher}

\subsection{Joins and the planar comparison}
Fix $a_1,\ldots,a_{n-2}>0$.
For a planar convex body $P$, set
\begin{align*}
J(P)=\conv\bigl(a_1e_1,\ldots,a_{n-2}e_{n-2},\{0\}\times P\bigr)\subset\R^{n-2}\times\R^2.
\end{align*}
Thus $J(P)$ is the \emph{join} of $P$ and the simplex spanned by the remaining axis vertices.
For $n=2$, we set $J(P)=P$.
For each integer $k\geq1$ and each $\gamma=(\gamma_1,\ldots,\gamma_{n-2})\in\R_{\geq0}^{n-2}$, the planar slice of $kJ(P)$ at $\gamma$ is
\begin{align}\label{eq:kappa}
kJ(P)\cap(\{\gamma\}\times\R^2)=\{\gamma\}\times\kappa P,
\qquad \kappa=k-\sum_{i=1}^{n-2}\frac{\gamma_i}{a_i},
\end{align}
provided $\kappa\geq0$.
If $\kappa<0$, the slice is empty.
Compression in either planar coordinate commutes with the join, giving
\begin{align}\label{eq:join-compression}
\mathcal C_{n-2+i}(J(P))=J(\mathcal C_i(P))\qquad(i=1,2).
\end{align}
Indeed, compression commutes with dilation on each slice $\kappa P$.
A unimodular change of the two planar coordinates also commutes with $J$.

For a surface with a nodal curve in $|dL|$ as in \S\ref{sec:surface-node}, Propositions~\ref{prop:surface-node-body} and~\ref{prop:compress-nodal} give
\begin{align*}
\ep(X,L;r)\geq\ep(Q_t;r)\geq\ep(\Delta(w,H/w);r)
\end{align*}
for $H=L^2$, $0<w\leq 1/d$, and a suitable $t$.
To prove the following proposition, we use a nodal valuation on the planar slices of an $n$-dimensional simplex and apply the same compressions to the resulting join.

\begin{prop}\label{prop:reshape}
Let $a_1,\ldots,a_{n-2},A,B>0$ be real numbers, and put $H=AB$ and $c=\min\{A/2,B/3\}$.
For every $0<w\leq c$ and every integer $r\geq1$,
\begin{align}\label{eq:reshape}
\ep\bigl(\Delta(a_1,\ldots,a_{n-2},A,B);r\bigr)
\geq\ep\bigl(\Delta(a_1,\ldots,a_{n-2},w,H/w);r\bigr).
\end{align}
\end{prop}

\begin{proof}
Write $\Delta=\Delta(A,B)$, so the two simplices in \ref{eq:reshape} are $J(\Delta)$ and $J(\Delta(w,H/w))$.
Put $d=1/c$ and $T=H/c^2$.
Since $A\geq2c$ and $B\geq3c$, we have $T\geq6$.
For the given $w$, choose $t\geq T-1>0$ as in Proposition~\ref{prop:compress-nodal}.
Steps~1 and~2 use the branch-order estimate and volume comparison from the proof of Proposition~\ref{prop:surface-node-body} on the planar slices, and Step~3 uses Proposition~\ref{prop:compress-nodal}.

\smallskip
\noindent\textbf{Step 1.} Bound the values of $\nu_t$ on each planar slice.\par
For $\kappa\geq0$, put $F_\kappa=\calm(\kappa\Delta\cap\Z^2)\subset K[x,y]$.
We use the nodal curve $C\subset\mathbb A^2$ defined by $g=x^2+xy-y^3=0$.
Its normalization is parametrized by
\begin{align*}
\mathbb A^1\longrightarrow C,\qquad
v\longmapsto\bigl(v^2(v+1),v(v+1)\bigr).
\end{align*}
Indeed, the map is birational since $v=x/y$ in $K(C)$, and finite since $K[v]=K[C][v]$ and $v^2+v-y=0$.
The tangent cone $x(x+y)=0$ of $C$ at $(0,0)$ consists of two distinct lines in every characteristic.
Choose formal parameters $\xi,\eta$ with $g=\xi\eta$ as in \S\ref{sec:node-orders}, so that the branches $\eta=0$ and $\xi=0$ correspond to $v=0$ and $v=-1$, respectively.
We compute the nodal valuation $\nu_t$ in these parameters using \ref{eq:nodal-valuation}.
We show that $\nu_t(F_\kappa\setminus\{0\})\subset\kappa Q_t$, where $Q_t$ is the quadrilateral of \S\ref{sec:nodal-polygons} for the above $H$, $c$, and $t$.

To bound the value of $0\ne h\in F_\kappa$, write $h=g^mh_0$ with $g\nmid h_0$.
Let $\deg_{A,B}$ denote the \emph{weighted degree} with weights $1/A$ and $1/B$ on $x$ and $y$, respectively, so that $F_\kappa$ consists of the polynomials of weighted degree at most $\kappa$.
We have $\deg_{A,B}g=\max\{2/A,3/B\}=d$, since $\deg_{A,B}(xy)=1/A+1/B\leq d/2+d/3<d$.
Weighted degree is additive under multiplication, so $h_0\in F_\rho$ for $\rho=\kappa-md\geq0$.
Its pullback to the normalization is the nonzero polynomial
\begin{align*}
G(v)=h_0\bigl(v^2(v+1),v(v+1)\bigr).
\end{align*}
The pullback of each monomial $x^iy^j$ in $h_0$ to the normalization is $v^{2i+j}(v+1)^{i+j}$, a polynomial of degree $3i+2j$.
Since $cT=AB/c=\max\{3A,2B\}$, we have
\begin{align*}
3i+2j\leq cT(i/A+j/B)\leq\rho cT.
\end{align*}
Thus $\deg_v G\leq\rho cT$.
If $\mu=\alpha_0+t\beta_0$ is the weight of $\nu_t(h_0)=(\alpha_0,\beta_0)$, then \ref{eq:nodal-branch-orders} gives
\begin{align*}
\mu(1+1/t)\leq \ord_\xi h_0(\xi,0)+\ord_\eta h_0(0,\eta)
=\ord_{v=0}G+\ord_{v=-1}G\leq\deg_v G\leq\rho cT.
\end{align*}
By \ref{eq:abc}, we have $\mu\leq\rho a$, so $\nu_t(h_0)\in\rho\Delta_t$.
Since $\nu_t(g)=(1,1)=d(c,c)$ and $md+\rho=\kappa$, it follows that
\begin{align}\label{eq:quad-bound}
\nu_t(h)=(m,m)+\nu_t(h_0)\in md(c,c)+\rho\Delta_t\subset\kappa Q_t.
\end{align}

\smallskip
\noindent\textbf{Step 2.} Compute the Newton--Okounkov body of the join.\par
Since $J(\Delta)\subset\R_{\geq0}^n$, we may regard $W_{J(\Delta),\bullet}$ as a graded linear series on $\mathbb A^n$.
Write $x'=(x_1,\ldots,x_{n-2})$ for the first $n-2$ coordinates and $x,y$ for the last two.
At the origin, take formal coordinates $(x',\xi,\eta)$ and order the monomials $(x')^\gamma\xi^\alpha\eta^\beta$ by comparing the tuples
\begin{align}\label{eq:nodal-higher-order}
(\gamma_1,\ldots,\gamma_{n-2},\alpha+t\beta,\beta)
\end{align}
lexicographically.
This is a monomial order since we first compare $\gamma$ lexicographically and then use the planar monomial order $\prec_t$.
Let $\widehat\nu_t$ be the resulting valuation.

By \ref{eq:kappa}, every $0\ne f\in W_{J(\Delta),k}$ has a unique expansion
\begin{align*}
f=\sum_{\gamma}(x')^\gamma f_\gamma(x,y),\qquad
f_\gamma\in F_{\kappa_\gamma},\qquad
\kappa_\gamma=k-\sum_{i=1}^{n-2}\frac{\gamma_i}{a_i},
\end{align*}
where the sum is over $\gamma\in\N^{n-2}$ with $\kappa_\gamma\geq0$.
Let $\gamma_0$ be the lexicographically least $\gamma$ for which $f_\gamma\ne0$.
The order \ref{eq:nodal-higher-order} first selects $\gamma_0$ and then the least monomial of $f_{\gamma_0}$.
By \ref{eq:quad-bound} and \ref{eq:kappa}, we obtain
\begin{align*}
\widehat\nu_t(f)=\bigl(\gamma_0,\nu_t(f_{\gamma_0})\bigr)
\in\{\gamma_0\}\times\kappa_{\gamma_0}Q_t\subset kJ(Q_t).
\end{align*}
For $n=2$, there is just one summand, and this inclusion is \ref{eq:quad-bound} with $\kappa=k$.

By \ref{eq:quad-area}, $Q_t$ and $\Delta$ both have area $H/2$.
By \ref{eq:kappa} with $k=1$, the planar slices of $J(Q_t)$ and $J(\Delta)$ at each $\gamma$ therefore have the same area.
Fubini's theorem gives
\begin{align*}
\vol J(Q_t)=\vol J(\Delta).
\end{align*}
Since $\dim W_{J(\Delta),k}=\vol J(\Delta)k^n+o(k^n)$, Lemma~\ref{lem:body-comparison} gives
\begin{align*}
\Delta_{\widehat\nu_t}(W_{J(\Delta),\bullet})=J(Q_t),
\end{align*}
and hence
\begin{align}\label{eq:first-comparison}
\ep(J(\Delta);r)\geq\ep(J(Q_t);r).
\end{align}

\smallskip
\noindent\textbf{Step 3.} Apply the planar compressions.\par
By \ref{eq:join-compression}, the compressions and changes of basis in Proposition~\ref{prop:compress-nodal} take $J(Q_t)$ to $J(\Delta(w,H/w))$.
Applying Proposition~\ref{prop:compression} to each compression and using invariance under integral changes of basis gives
\begin{align*}
\ep(J(Q_t);r)\geq\ep(J(\Delta(w,H/w));r).
\end{align*}
Together with \ref{eq:first-comparison}, this proves \ref{eq:reshape}.
\end{proof}

\subsection{Proof of Theorem~\ref{thm:main}}\label{sec:iteration}
Let $X$ be a projective variety of dimension $n\geq2$ and let $L$ be an ample line bundle on $X$.
When $X\simeq\PP^n$, homogeneity allows us to take $L=\calo(1)$ and $m_0=1$.
Otherwise, choose $m_0$ as in Theorem~\ref{thm:main}, so that $m_0L$ is very ample, or basepoint free in characteristic zero.
Set
\begin{align*}
V=L^n,\qquad A_0=\frac{1}{m_0},\qquad B_0=m_0^{n-1}V.
\end{align*}
By Bertini's theorem, we can choose a complete-intersection flag as in Example~\ref{ex:flag-simplex}.
The Newton--Okounkov body of $L$ for this flag is $\Delta^{(0)}=\Delta(A_0,\ldots,A_0,B_0)$, so Theorem~\ref{thm:ito-comparison} gives
\begin{align}\label{eq:initial-comparison}
\ep(X,L;r)\geq\ep(\Delta^{(0)};r).
\end{align}

Let $r\geq r_0$ as in \ref{eq:main-threshold}, and put $w=(V/r)^{1/n}$.
If $X\not\simeq\PP^n$, then $m_0^nV\geq2$.
Indeed, if $(m_0L)^n=1$, the finite morphism defined by $|m_0L|$ would be birational onto a linear $\PP^n$, hence an isomorphism by normality of $\PP^n$.
For $X\not\simeq\PP^n$, the bound $r\geq r_0=2^n m_0^n V$ gives $A_0\geq2w$.
Since $B_0/A_0=m_0^nV\geq2$, we obtain
\begin{align}\label{eq:threshold}
B_0\geq2A_0\geq4w.
\end{align}
If $X\simeq\PP^n$, then $A_0=B_0=1$ and $r\geq r_0=3^n$ gives $w\leq1/3$.
Thus, in both cases,
\begin{align*}
A_0\geq 2w,\qquad B_0\geq3w.
\end{align*}

For $0\leq j\leq n-1$, put
\begin{align*}
B_j=B_0\left(\frac{A_0}{w}\right)^j,\qquad
\Delta^{(j)}=\Delta\left(
\underbrace{w,\ldots,w}_{j},
\underbrace{A_0,\ldots,A_0}_{n-j-1},B_j\right).
\end{align*}
For $0\leq j\leq n-2$, we pass from $\Delta^{(j)}$ to $\Delta^{(j+1)}$ by replacing the lengths $A_0,B_j$ of the $(j+1)$st and $n$th axes by $w,B_{j+1}$, respectively.
Since $A_0\geq2w$, we have $B_{j+1}=A_0B_j/w\geq2B_j$ and hence $B_j\geq B_0\geq3w$.
Since permuting the coordinates preserves the Seshadri constant, we can apply Proposition~\ref{prop:reshape} to these two axes with $(A,B)=(A_0,B_j)$ to obtain
\begin{align*}
\ep(\Delta^{(j)};r)\geq\ep(\Delta^{(j+1)};r).
\end{align*}
For $j=n-1$, we have
\begin{align*}
B_{n-1}=\frac{B_0A_0^{n-1}}{w^{n-1}}
=\frac{V}{w^{n-1}}=rw,\quad\text{and hence}\quad
\Delta^{(n-1)}=\Delta(w,\ldots,w,rw).
\end{align*}
Consequently,
\begin{align}\label{eq:final-chain}
w\geq\ep(X,L;r)\geq\ep(\Delta^{(0)};r)\geq\cdots
\geq\ep(\Delta^{(n-1)};r)=w.
\end{align}
The upper bound is \ref{eq:volume-upper}.
The first lower bound is \ref{eq:initial-comparison}, and the successive inequalities follow from Proposition~\ref{prop:reshape}.
The last equality follows from Proposition~\ref{prop:terminal}, since $\Delta^{(n-1)}=w\Sigma_r$.
This proves Theorem~\ref{thm:main}.

\begin{rem}[The threshold for projective space]\label{rem:projective-threshold}

Let $r_{\min}(n)$ be the least integer such that $\ep(\PP^n,\calo(1);r)=r^{-1/n}$ for every $r\geq r_{\min}(n)$.
For $r\geq2$, the line through two of the points gives $\ep(\PP^n,\calo(1);r)\leq1/2$.
When $2\leq r<2^n$, the volume bound $r^{-1/n}$ is strictly greater than $1/2$.
Thus
\begin{align*}
2^n\leq r_{\min}(n)\leq3^n,
\end{align*}
where the upper bound is Theorem~\ref{thm:main}.

Any nine distinct points of $\PP^3$ lie on a quadric $Q$, since $h^0(\PP^3,\calo(2))=10$.
On the blow-up of $\PP^3$ at these points, let $H$ be the pullback of the hyperplane class and let $E_i$ be the exceptional divisors.
Write $m_i\geq1$ for the multiplicity of $Q$ at the $i$th point, so its strict transform has class $2H-\sum_i m_iE_i$.
If $D_t=H-t\sum_iE_i$ is nef, then
\begin{align*}
0\leq D_t^2\cdot\Bigl(2H-\sum_i m_iE_i\Bigr)
=2-t^2\sum_i m_i\leq 2-9t^2.
\end{align*}
Hence $\ep(\PP^3,\calo(1);9)\leq\sqrt{2}/3<9^{-1/3}$, so $r_{\min}(3)\geq10$.
\end{rem}

\appendix
\section{The finite-jet comparison in formal coordinates}\label{sec:formal-jets}

We prove Proposition~\ref{prop:finite-jet-comparison} for formal parameters over any algebraically closed field $K$, following \cite[Lemma~2.4]{Positive}.
Let $p\in U$ be the smooth point at which the formal parameters $z=(z_1,\ldots,z_n)$ defining $\nu$ are chosen.
After shrinking $U$ to an affine neighborhood of $p$ and trivializing $\mathcal L$ there, we regard $W$ as a space of regular functions on $U$.
Put $S=\nu(W\setminus\{0\})$.
We will show that
\begin{align*}
s_r(W)\geq s_r(\calm(S)).
\end{align*}
Fix $m\geq0$ and distinct points $Q_1,\ldots,Q_r\in(K^*)^n$.

Choose a basis $f_1,\ldots,f_N$ of $W$ with distinct least exponents $u_1,\ldots,u_N$ and leading coefficients equal to one.
Thus $S=\{u_1,\ldots,u_N\}$ and
\begin{align*}
f_j(z)=z^{u_j}+\sum_{u\succ u_j}c_{j,u}z^u.
\end{align*}
By \cite[Lemma~5.4]{Ito}, we can choose $\lambda=(\lambda_1,\ldots,\lambda_n)\in\Z_{>0}^n$ such that, for each $j$,
\begin{align}\label{eq:formal-leading-weights}
\lambda\cdot u>\lambda\cdot u_j=:d_j
\qquad\text{for every }u\in\N^n\text{ with }u\succ u_j.
\end{align}

Put $R=K[[s]]$, $F=K((s))$, and $B=R[\delta]/(\delta)^{m+1}$, where $\delta=(\delta_1,\ldots,\delta_n)$ and $(\delta)=(\delta_1,\ldots,\delta_n)$.
As in the analytic proof, we degenerate the basis elements $f_j$ to their least monomials.
To compare jets over $R$, we first construct points $Q_1',\ldots,Q_r'\in U(F)$ and then show that the substitution in \ref{eq:substitution-at_Q_i} identifies the space of $m$-jets at each $Q_i'$ with $F[\delta]/(\delta)^{m+1}$.

For an $n$-tuple $v$, write $s^\lambda v=(s^{\lambda_1}v_1,\ldots,s^{\lambda_n}v_n)$.
For each $i$, the substitution $z=s^\lambda Q_i$ gives a map
\begin{align*}
\mathcal O(U)\longrightarrow\widehat{\mathcal O}_{U,p}
\simeq K[[z]]\longrightarrow R.
\end{align*}
At $s=0$, the corresponding $R$-point specializes to $p$.
Let $Q_i'\in U(F)$ be its restriction to $\operatorname{Spec} F$.
The points $Q_1',\ldots,Q_r'$ are distinct.
Indeed, if $Q_i'=Q_j'$, then the corresponding $R$-points agree since $U$ is separated.
Their induced maps $\widehat{\mathcal O}_{U,p}\to R$ therefore agree on $z_1,\ldots,z_n$, giving $s^\lambda Q_i=s^\lambda Q_j$ and hence $Q_i=Q_j$.

We claim that the substitution
\begin{align}\label{eq:substitution-at_Q_i}
z=s^\lambda(Q_i+\delta)\in B^n
\end{align}
identifies the $m$-jets at $Q_i'$ with $F[\delta]/(\delta)^{m+1}$.
We first substitute $z=s^\lambda Q_i+\delta$ and later replace $\delta$ by $s^\lambda\delta$ over $F$.
The coordinates of $s^\lambda Q_i+\delta$ lie in $(s,\delta)B$, and $(s,\delta)^{k+m}B\subset s^kB$ for every $k\geq 0$ because $(\delta)^{m+1}=0$.
Since $B$ is $s$-adically complete, the substitution therefore defines a $K$-algebra homomorphism $\psi_i\colon K[[z]]\to B$ given by $\psi_i(f)=f(s^\lambda Q_i+\delta)$.
The composite
\begin{align*}
\mathcal O(U)\longrightarrow\widehat{\mathcal O}_{U,p}\simeq K[[z]]
\xrightarrow{\ \psi_i\ } B
\end{align*}
extends uniquely to an $R$-algebra homomorphism $\theta_i\colon\mathcal O(U)\otimes_K R\to B$.
Modulo $s$, the substitution becomes $z_j=\delta_j$ for every $j$, so $\theta_i$ reduces to the jet evaluation map at $p$,
\begin{align*}
\mathcal O(U)\longrightarrow
\mathcal O_{U,p}/\mathfrak m_p^{m+1}
\simeq K[\delta]/(\delta)^{m+1}.
\end{align*}
This map is surjective since $U$ is affine.
Since $B$ is a finite $R$-module, so is the cokernel of $\theta_i$.
Nakayama's lemma now shows that $\theta_i\colon\mathcal O(U)\otimes_K R\to B$ is surjective.

Over $F$, the change of variables $\delta_j\mapsto s^{\lambda_j}\delta_j$ is invertible and recovers the substitution in \ref{eq:substitution-at_Q_i}.
Thus \ref{eq:substitution-at_Q_i} induces a surjection $\mathcal O(U)\otimes_K F\to F[\delta]/(\delta)^{m+1}=B\otimes_R F$.
Reduction modulo $(\delta)$ is evaluation at $Q_i'$, so every function nonzero at $Q_i'$ maps to a unit.
The map therefore extends to $\mathcal O_{U_F,Q_i'}$ and sends $\mathfrak m_{Q_i'}$ into $(\delta)$, inducing a surjection
\begin{align*}
\phi_i\colon\mathcal O_{U_F,Q_i'}/\mathfrak m_{Q_i'}^{m+1}
\longrightarrow F[\delta]/(\delta)^{m+1}.
\end{align*}
Since $U_F$ is smooth of dimension $n$ at the $F$-rational point $Q_i'$, both sides have dimension $\binom{n+m}{n}$ over $F$.
Hence $\phi_i$ is an isomorphism.

As in the proof of Proposition~\ref{prop:finite-jet-comparison}, put
\begin{align}\label{eq:substituted_f_j}
F_j(s,X):=s^{-d_j}f_j(s^\lambda X)
=X^{u_j}+\sum_{u\succ u_j}c_{j,u}s^{\lambda\cdot u-d_j}X^u,
\end{align}
where $X=(X_1,\ldots,X_n)$.
By \ref{eq:formal-leading-weights}, the exponents $\lambda\cdot u-d_j$ in the sum are positive and tend to infinity as $|u|\to\infty$.
Thus $F_j(s,X)$ belongs to $K[X_1,\ldots,X_n][[s]]$ and reduces to $X^{u_j}$ modulo $s$.
Let $\mathcal W$ be the $R$-span of $F_1,\ldots,F_N$.
Since the monomials $X^{u_j}$ are distinct, the $F_j$ form an $R$-basis of $\mathcal W$, and reduction modulo $s$ identifies $\mathcal W/s\mathcal W$ with $\calm(S)$.

Consider the jet evaluation map
\begin{align*}
\operatorname{ev}_R\colon \mathcal W\longrightarrow \bigoplus_{i=1}^r B,
\qquad G\longmapsto \bigl(G(s,Q_i+\delta)\bigr)_{i=1}^r.
\end{align*}
By \ref{eq:substituted_f_j}, we have
\begin{align}\label{eq:formal-jet-limit}
F_j(s,Q_i+\delta)
=s^{-d_j}f_j\bigl(s^\lambda(Q_i+\delta)\bigr)
\equiv (Q_i+\delta)^{u_j}\pmod{sB}.
\end{align}
Since $B/sB=K[\delta]/(\delta)^{m+1}$, this congruence identifies $\operatorname{ev}_R\bmod s$ with the $m$-jet evaluation map for $\calm(S)$ at $Q_1,\ldots,Q_r$.
Over $F$, the identification $F_j\mapsto s^{-d_j}f_j$ gives $\mathcal W\otimes_R F\simeq W\otimes_K F$.
Under this identification and the isomorphisms $\phi_i$, $\operatorname{ev}_R\otimes_R F$ is the $m$-jet evaluation map for $W\otimes_K F$ at $Q_1',\ldots,Q_r'$.

Since the source and target of $\operatorname{ev}_R$ are finite and free over $R$, its rank over $F$ is at least its rank modulo $s$.
In particular, injectivity or surjectivity modulo $s$ implies the same property over $F$.
Hence, if $\calm(S)$ separates $m$-jets at $Q_1,\ldots,Q_r$, then $W\otimes_K F$ separates $m$-jets at $Q_1',\ldots,Q_r'$.
The locus of such tuples in $\operatorname{Conf}_r(U)$ is open and contains the $F$-point $(Q_1',\ldots,Q_r')$, so $W$ separates $m$-jets at $r$ general points of $U$.
This proves \ref{eq:finite-jet-comparison}.

\section{The strict Nagata inequality for a square number of points}\label{app:square-nagata}

We give another proof of the square case of Theorem~\ref{thm:nagata} by tracking which lattice points occur in each degree of the nodal degeneration.
Let $r=s^2$ with $s\geq4$, and let $(p_1,\ldots,p_r)$ be the geometric generic tuple of $\operatorname{Conf}_r(\PP^2_K)$.
We must show that every nonzero effective plane curve $D$ over the field of this tuple satisfies
\begin{align*}
\sum_{i=1}^r\operatorname{mult}_{p_i}D<s\deg D.
\end{align*}
As in the proof of \cite[Chapter~3, \S1, Proposition~1]{Nagata}, it suffices to treat equal multiplicities.
Indeed, if there is a curve of degree $d$ with multiplicities $m_1,\ldots,m_r$ at the points of the geometric generic tuple, then the sum of its $r$ conjugates under cyclic permutations of the labels has degree $rd$ and multiplicity at least $\sum_i m_i$ at each marked point.
Fix an integer $m\geq1$.
Since Theorem~\ref{thm:surface-node} applied to a nodal cubic gives $\ep(\PP^2,\calo(1);r)=1/s$, a curve with multiplicity at least $m$ at every $p_i$ has degree at least $sm$.
To rule out degree $sm$, it suffices to show that the $(m-1)$-jet evaluation map on $H^0(\PP^2,\calo(sm))$ is injective at a general $s^2$-tuple.
For each $m$, the open locus of injectivity then contains the geometric generic tuple.
As in the proof of \cite[Theorem~A]{Tevelev}, we may assume that $3\mid sm$.
Indeed, if a nonzero $g\in H^0(\PP^2,\calo(sm))$ lies in the kernel of the $(m-1)$-jet evaluation map, then $g^3\in H^0(\PP^2,\calo(3sm))$ is a nonzero element of the kernel of the $(3m-1)$-jet evaluation map at the same points.
Write $sm=3N$.
For $r=s^2$, the choices in \S\ref{sec:primitive-range} give $j=3s-1$ and $t=8$.

For $d\geq1$, let
\begin{align*}
\Gamma_d:=\{\nu_8(f):0\ne f\in H^0(\PP^2,\calo(d))\}.
\end{align*}
For the nodal cubic, $H=1$ and $c=1/3$, so \ref{eq:abc} gives
\begin{align*}
Q_8=\conv\{(0,0),(8/3,0),(1/3,1/3),(0,1/3)\}.
\end{align*}
By Proposition~\ref{prop:surface-node-body}, $\Gamma_d\subset dQ_8\cap\Z^2$.

\begin{figure}[!htbp]
\centering
\begin{tikzpicture}[x=1.08mm,y=6.5mm,font=\scriptsize,
  axis/.style={->,draw=black!55,line width=.4pt},
  boundary/.style={draw=black!60,line width=.4pt},
  dot/.style={circle,fill=black,inner sep=0pt,minimum size=1.8pt},
  absent/.style={circle,draw=black,fill=white,line width=.4pt,inner sep=0pt,minimum size=2.6pt}]
\foreach \stage/\dx in {0/0,1/50,2/100}{
  \begin{scope}[xshift=\dx mm]
    \ifcase\stage
      \def\xname{\alpha}\def\yname{\beta}\def\setname{(a) $\Gamma^{(0)}=\Gamma_{12}$}
      \def\outline{(0,0)--(32,0)--(4,4)--(0,4)--cycle}
    \or
      \def\xname{\delta}\def\yname{\beta}\def\setname{(b) $\Phi(\Gamma^{(0)})$}
      \def\outline{(0,0)--(32,0)--(0,4)--(-4,4)--cycle}
    \or
      \def\xname{\delta}\def\yname{\beta}\def\setname{(c) $\Gamma^{(1)}$}
      \def\outline{(-4,0)--(32,0)--(0,4)--cycle}
    \fi
    \fill[polytopeFill] \outline;
    \node[font=\small] at (13,4.90) {\setname};
    \foreach \row in {1,2,3,4}{
      \node[anchor=east,inner sep=1pt] at (-5.3,\row) {$\row$};
    }
    \draw[axis] (-4.5,0)--(34.5,0) node[right,inner sep=1pt] {$\xname$};
    \draw[axis] (0,-.10)--(0,4.55) node[right,inner sep=1pt] {$\yname$};
    \foreach \tick in {0,8,16,24,32}
      \node[below=2pt,inner sep=0pt] at (\tick,0) {$\tick$};
    \ifnum\stage>0
      \node[below=2pt,inner sep=0pt] at (-4,0) {$-4$};
    \fi
    \draw[boundary] \outline;
    \ifnum\stage=2
      \draw[projection slice] (-1,3)--(32,0);
      \draw[sliceColor,line width=.4pt] (25,{7/11})--(27,1.55);
      \node[anchor=south,inner sep=1.2pt,text=sliceColor] at (27,1.55) {$\ell=32$};
    \fi
    \foreach \v in {0,1,2,3,4}{
      \pgfmathtruncatemacro{\lastu}{32-7*\v}
      \foreach \u in {0,...,\lastu}{
        \pgfmathtruncatemacro{\q}{\u-\v}
        \ifcase\stage
          \coordinate (value) at (\u,\v);
        \or
          \coordinate (value) at (\q,\v);
        \or
          \pgfmathtruncatemacro{\h}{min(\u,\v)}
          \coordinate (value) at (\q,\h);
        \fi
        \ifnum\v=4
          \ifnum\u<4 \node[absent] at (value) {};\else \node[dot] at (value) {};\fi
        \else
          \node[dot] at (value) {};
        \fi
      }
    }
    \ifnum\stage=2 \node[slice endpoint] at (-1,3) {};\fi
  \end{scope}
}
\end{tikzpicture}
\caption{Change of coordinates and vertical compression of $\Gamma_{12}$. Open circles mark missing points.}
\label{fig:plane-nodal-values}

\end{figure}
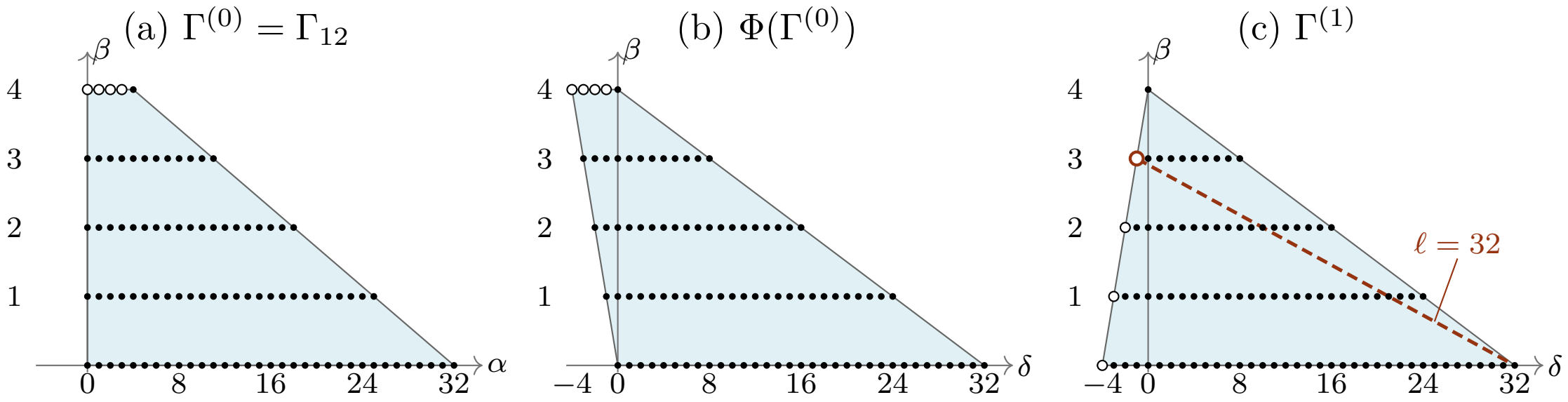

In degree $3N$, we first determine which lattice points of $3NQ_8$ are missing from $\Gamma^{(0)}:=\Gamma_{3N}$.
The successive compressions give exponent sets $\Gamma^{(1)},\Gamma^{(2)},\Gamma^{(3)}$, each contained in the corresponding compressed polygon.
By tracking the missing lattice points, we show that $\Gamma^{(3)}$ contains no point on the edge opposite the origin in the final triangle $3N\Delta(1/s,s)=\Delta(m,rm)$, namely the edge $rp+q=rm$.
Thus $rp+q<rm$ for every $(p,q)\in\Gamma^{(3)}$, which we use to prove injectivity of the $(m-1)$-jet evaluation map.
Figure~\ref{fig:plane-nodal-values}(a) illustrates the case $s=N=4$ and $m=3$.

\par\addvspace{\bigskipamount}
\noindent\textbf{Claim 1.} The missing lattice points in degree $3N$ all lie on the top edge.
More precisely,
\begin{align}\label{eq:plane-nodal-values}
\Gamma^{(0)}=(3NQ_8\cap\Z^2)\setminus\{(\alpha,N):\alpha=0,\ldots,N-1\}.
\end{align}

\begin{proof}[Proof of Claim~1]
Let $f$ be a section of degree $3N$ with $\nu_8(f)=(\alpha,N)$.
Let $\sigma_C$ define the nodal cubic $C$, and write $f=\sigma_C^{N-e}s_0$ with $s_0|_C\ne0$.
Then $s_0\in H^0(\PP^2,\calo(3e))$.
Since $\nu_8(\sigma_C)=(1,1)$, the residual bound \ref{eq:residual-weight} gives
\begin{align*}
\nu_8(s_0)=(\alpha-N+e,e)\in 3e\Delta_8=\conv\{(0,0),(8e,0),(0,e)\}.
\end{align*}
The only point of $3e\Delta_8$ at height $e$ is $(0,e)$, so $\alpha=N-e$ and the least monomial of the local expression $f_0$ of $s_0$ at the node is $\eta^e$.

Suppose that $e>0$.
Every $\xi^k$ with $0\leq k<8e$ has smaller weight than $\eta^e$, and at weight $8e$ we have $\xi^{8e}\prec_8\eta^e$.
Thus none of the monomials $1,\xi,\ldots,\xi^{8e}$ occurs in $f_0$, so the two branch orders satisfy
\begin{align*}
A=\ord_\xi f_0(\xi,0)\geq8e+1,
\qquad
B=\ord_\eta f_0(0,\eta)=e.
\end{align*}
Since $s_0|_C\ne0$, B\'ezout's theorem gives $A+B\leq 9e$, a contradiction.
Hence $e=0$ and $\alpha=N$, proving that $\Gamma^{(0)}$ is contained in the right-hand side of \ref{eq:plane-nodal-values}.

Finally, for each integer $0\leq\beta\leq N$, the row of $3NQ_8$ at height $\beta$ contains $8N-7\beta+1$ lattice points.
Summing over $\beta$ gives $\binom{3N+2}{2}+N$ lattice points in all.
After removing $(0,N),\ldots,(N-1,N)$, the number of remaining points is $\binom{3N+2}{2}=\#\Gamma^{(0)}$ by \ref{eq:one-dimensional-leaves}.
\end{proof}
\par\addvspace{\medskipamount}

Recall that $\Phi(\alpha,\beta)=(\alpha-\beta,\beta)$, and set $\Gamma^{(1)}=\mathcal C_2(\Phi(\Gamma^{(0)}))$.
Figure~\ref{fig:plane-nodal-values}(b) shows $\Phi(\Gamma^{(0)})$, and Figure~\ref{fig:plane-nodal-values}(c) shows its vertical compression $\Gamma^{(1)}$.
By \ref{eq:plane-nodal-values}, the exponents in each nonempty column of $\Phi(\Gamma^{(0)})$ are consecutive.
By \ref{eq:consecutive-fiber}, a column of $b$ points compresses to heights $0,\ldots,b-1$, so
\begin{align}\label{eq:plane-compressed-values}
\Gamma^{(1)}=(3NP_8\cap\Z^2)\setminus\{(\beta-N,\beta):\beta=0,\ldots,N-1\},
\end{align}
where $P_8=\conv\{(-1/3,0),(8/3,0),(0,1/3)\}$ is the triangle in \ref{eq:triangle}.

\begin{figure}[!htbp]
\centering
\begin{tikzpicture}[x=9mm,y=1.02mm,font=\scriptsize,
  axis/.style={->,draw=black!62,line width=.4pt},
  border/.style={draw=black!65,line width=.45pt},
  dot/.style={circle,fill=black,inner sep=0pt,minimum size=1.65pt},
  hole/.style={circle,fill=white,draw=black,line width=.45pt,inner sep=0pt,minimum size=2.65pt}]
\foreach \stage/\offset in {0/0,1/53,2/102}{
  \ifnum\stage<2 \def\ylift{4.08}\else \def\ylift{0}\fi
  \begin{scope}[xshift=\offset mm,yshift=\ylift mm]
    \ifcase\stage
      \def\outline{(0,-4)--(0,32)--(4,44)--cycle}
      \def\paneltitle{(a) $\Psi(\Gamma^{(1)})\subset P$}
      \def\rightx{4}\def\xname{p}\def\yname{q}
    \or
      \def\outline{(0,-4)--(3,32)--(0,44)--cycle}
      \def\paneltitle{(b) $\Gamma^{(2)}\subset\mathcal C_1(P)$}
      \def\rightx{3}\def\xname{p}\def\yname{q}
    \or
      \def\outline{(0,0)--(3,0)--(0,48)--cycle}
      \def\paneltitle{(c) $\Gamma^{(3)}\subset\mathcal C_2\mathcal C_1(P)=\Delta(m,rm)$}
      \def\rightx{3}\def\xname{p}\def\yname{q}
    \fi
    \ifnum\stage<2 \def\titley{50.5}\else \def\titley{54.5}\fi
    \node[font=\small] at ({\rightx/2},\titley) {\paneltitle};
    \fill[polytopeFill] \outline;
    \ifnum\stage<2
      \foreach \p/\q in {1/8,2/20}
        \draw[black!22,line width=.3pt] (0,\q)--(\p,\q);
      \foreach \val in {-4,8,20,44}{
        \node[left=2.2pt,inner sep=0pt] at (0,\val) {$\val$};
      }
      \node[left=3pt,inner sep=0pt,text=sliceColor] at (0,32) {$q=32$};
      \foreach \col in {1,...,\rightx}
        \node[below=2.5pt,inner sep=0pt] at (\col,0) {$\col$};
    \else
      \foreach \val in {16,32,48}{
        \node[left=2.2pt,inner sep=0pt] at (0,\val) {$\val$};
      }
      \foreach \col in {0,...,\rightx}
        \node[below=2.5pt,inner sep=0pt] at (\col,0) {$\col$};
    \fi
    \draw[axis] (-.12,0)--({\rightx+.32},0) node[right,inner sep=1pt] {$\xname$};
    \ifnum\stage<2
      \draw[axis] (0,-4.7)--(0,47) node[right,inner sep=1pt] {$\yname$};
    \else
      \draw[axis] (0,-.7)--(0,51) node[right,inner sep=1pt] {$\yname$};
    \fi
    \draw[border] \outline;
    \ifcase\stage
      \draw[projection slice] (0,32)--(3,32);
      \foreach \p in {0,1,2,3}{
        \pgfmathtruncatemacro{\lo}{12*\p-3}
        \pgfmathtruncatemacro{\hi}{3*\p+32}
        \foreach \q in {\lo,...,\hi} \node[dot] at (\p,\q) {};
        \node[hole] at (\p,{\lo-1}) {};
      }
      \node[dot] at (4,44) {};
    \or
      \draw[projection slice] (0,32)--(3,32);
      \node[dot] at (0,44) {};
      \foreach \col/\lo/\hi in {0/-3/41,1/9/38,2/21/35}
        \foreach \q in {\lo,...,\hi} \node[dot] at (\col,\q) {};
      \foreach \col/\q in {0/43,0/42,0/-4,1/40,1/39,1/8,2/36,2/20,3/32}
        \node[hole] at (\col,\q) {};
    \or
      \foreach \col/\count in {0/46,1/30,2/15,3/0}{
        \pgfmathtruncatemacro{\top}{48-16*\col}
        \foreach \b in {0,...,\top}{
          \ifnum\b<\count\relax \node[dot] at (\col,\b) {};\else \node[hole] at (\col,\b) {};\fi
        }
      }
    \fi
    \ifnum\stage<2 \node[slice endpoint] at (3,32) {};\fi
  \end{scope}
}
\end{tikzpicture}
\caption{The last two compressions, with $\Gamma^{(3)}$ shown in characteristic zero (cf.\ \cite[Example~1 and Figure~3]{Tevelev}).}
\label{fig:plane-projection-values}
\end{figure}
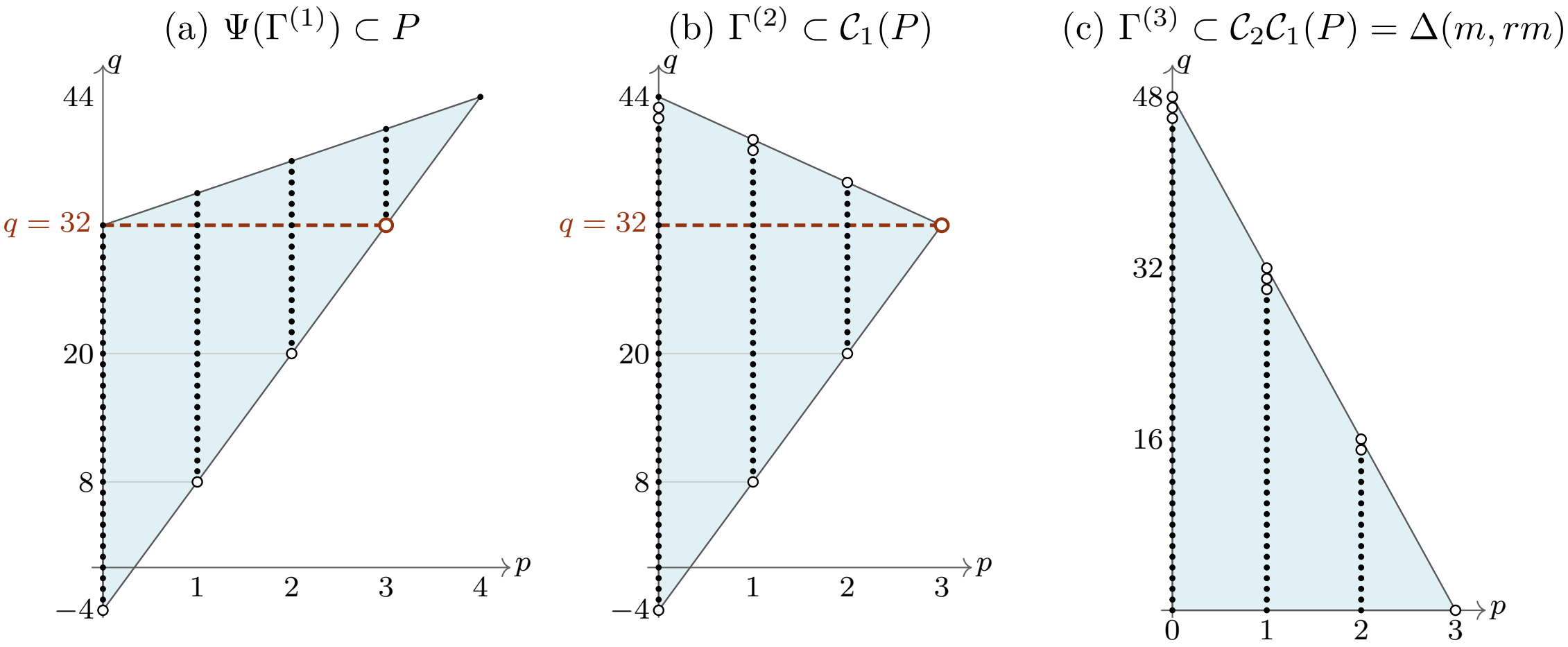

Recall that $j=3s-1>8$ since $s\geq4$.
For the remaining compressions, let $\Psi(\delta,\beta)=(p,q)=(\beta,\delta+j\beta)$ be the change of coordinates in \S\ref{sec:last-compressions}.
The vertices of $P=\Psi(3NP_8)$ are $(0,-N),(0,8N),(N,jN)$.
Put $q_i=(j+1)i-N$ for integers $0\leq i\leq N$.
By \ref{eq:plane-compressed-values}, $\Psi(\Gamma^{(1)})$ omits precisely the points $(i,q_i)$ with $0\leq i<N$ from $P\cap\Z^2$.
Set $\Gamma^{(2)}=\mathcal C_1(\Psi(\Gamma^{(1)}))$ and $\Gamma^{(3)}=\mathcal C_2(\Gamma^{(2)})$ (see Figure~\ref{fig:plane-projection-values}).

\par\addvspace{\bigskipamount}
\noindent\textbf{Claim 2.} We have
\begin{align}\label{eq:plane-strict-support}
\Gamma^{(3)}\subset\{(p,q)\in\N^2:rp+q<rm\}.
\end{align}

\begin{proof}[Proof of Claim~2]
By \S\ref{sec:last-compressions}, the lower edge of $\mathcal C_1(P)$ is given by $q=(j+1)p-N$ for $0\leq p\leq m$, and $\mathcal C_2(\mathcal C_1(P))=\Delta(m,rm)$.

For each integer $0\leq i\leq m$, we have $q_i\leq q_m=8N$, so the horizontal slice of $P$ at height $q_i$ has $p$-coordinates in $[0,i]$.
Since $i\leq m=3N/s<N$, we have
\begin{align*}
\{p\in\Z:(p,q_i)\in\Psi(\Gamma^{(1)})\}=[0,i)\cap\Z.
\end{align*}
Horizontal compression leaves this row unchanged by \ref{eq:consecutive-fiber}.
In the example, the row $q=q_m=32$ is highlighted in Figure~\ref{fig:plane-projection-values}(a) and~(b).
For each integer $0\leq p\leq m$, the vertical slice of $\mathcal C_1(P)$ at $p$ has length $r(m-p)$, and its lower endpoint $(p,q_p)$ is missing from $\Gamma^{(2)}$.
Since $\Gamma^{(2)}\subset\mathcal C_1(P)$, its column at $p=m$ is empty, and for each integer $0\leq p<m$ its column at $p$ is contained in
\begin{align*}
\{p\}\times[q_p+1,q_p+r(m-p)].
\end{align*}
By \ref{eq:fiber-order-bound}, every $(p,q)\in\Gamma^{(3)}$ therefore satisfies $q\leq r(m-p)-1$, which proves \ref{eq:plane-strict-support}.
\end{proof}
\par\addvspace{\medskipamount}

Applying \ref{eq:consecutive-fiber} to every row gives the set $\Gamma^{(2)}$ shown in Figure~\ref{fig:plane-projection-values}(b) in any characteristic.
In the column $p=0$, the $q$-coordinates jump from $41$ to $44$.
In characteristic zero, applying \ref{eq:char-zero-fiber} to each column gives $\Gamma^{(3)}$ in Figure~\ref{fig:plane-projection-values}(c).

Choose distinct $\lambda_1,\ldots,\lambda_r\in K^\times$ and set $Q_i=(1,\lambda_i)$.
Consider the $(m-1)$-jet evaluation map
\begin{align}\label{eq:plane-jet-evaluation}
\calm(\Gamma^{(3)})\longrightarrow
\bigoplus_{i=1}^r \calo_{\mathbb A^2,Q_i}/\mathfrak m_{Q_i}^{m}.
\end{align}
For $(a,q)\in\Gamma^{(3)}$, expanding $X^a=((X-1)+1)^a$ gives only powers $(X-1)^p$ with $p\leq a$, so $rp+q\leq ra+q<rm$ by \ref{eq:plane-strict-support}.
Thus each $F\in\calm(\Gamma^{(3)})$ has an expansion
\begin{align*}
F=\sum_{p=0}^{m-1}(X-1)^p F_p(Y),\qquad \deg F_p<r(m-p).
\end{align*}
If $F$ lies in the kernel of \ref{eq:plane-jet-evaluation}, then $F$ vanishes to order at least $m$ at each $Q_i=(1,\lambda_i)$.
Hence $\prod_{i=1}^r(Y-\lambda_i)^{m-p}$ divides $F_p$ for each $p$.
Since $\deg F_p<r(m-p)$, every $F_p$ is zero, so the evaluation map is injective.

By Appendix~\ref{sec:formal-jets}, injectivity of jet evaluation on a monomial space at a tuple of distinct torus points implies injectivity on the original space of sections at a general tuple.
The lattice changes of coordinates preserve jets, so we may apply this implication at each step, working back from $\calm(\Gamma^{(3)})$.
Thus the $(m-1)$-jet evaluation map on $H^0(\PP^2,\calo(sm))$ is injective at $s^2$ general points.
This proves the strict inequality for $r=s^2$.

\medskip
We conclude by comparing these lattice point sets with those used by Tevelev and Bruce.
The map $(p,q)\mapsto(p,jN-q)$ identifies $\Psi(\Gamma^{(1)})$ with Tevelev's set $S_N(3s-9)$ \cite[(2.8)]{Tevelev}.
The set on the right-hand side of \ref{eq:plane-strict-support} is Tevelev's $I_{rm}^{1,r}$ \cite[(2.5)]{Tevelev}.
In characteristic zero, \ref{eq:char-zero-fiber} shows that the final vertical compression gives the Young diagram $\Gamma^{(3)}$ obtained by arranging the row lengths of $S_N(3s-9)$ in decreasing order, as in the proof of \cite[Proposition~2.4]{Tevelev}.
With this identification in characteristic zero, \ref{eq:plane-strict-support} reads $L(S)\subset E(m^r)$ in Bruce's notation, with $S=S_N(3s-9)$ (see \cite[Definition~4.7 and Theorem~4.9]{Bruce}).

\section{Weighted jets at one point}\label{app:weighted}
We apply the degenerations in the main text to weighted jets at a single smooth point, assigning a positive real weight $a_j$ to each formal local parameter $y_j$ at the point.
For primitive integral weights, the resulting constant is the nef threshold on the weighted blow-up.
Throughout this appendix, $K$ is an algebraically closed field of arbitrary characteristic.

\subsection{Weighted jet separation}
Fix a smooth closed point $x$ of a variety $X$ of dimension $n\geq2$, formal parameters $y=(y_1,\ldots,y_n)$ at $x$, and weights $\mathbf a=(a_1,\ldots,a_n)\in\R_{>0}^n$.
Write $R=\calo_{X,x}$ and $\mathfrak m=\mathfrak m_x$.
For $v\in\R_{\geq0}^n$, put $|v|_{\mathbf a}=\sum_{j=1}^n a_jv_j$.
For $t\geq0$, the weight ideal is
\begin{align*}
\mathfrak a_t=\mathfrak a_t^{\mathbf a}(x,y)
:=R\cap (y^\gamma:\gamma\in\N^n,\ |\gamma|_{\mathbf a}\geq t)\widehat R .
\end{align*}
For a finite-dimensional space $W$ of sections of a line bundle $\mathcal L$, put
\begin{align}\label{eq:appB-jet}
s_{\mathbf a}(W;x,y)=\sup\{t\geq0:W\longrightarrow
\mathcal L_x/(\mathfrak m\mathfrak a_t)\mathcal L_x\text{ is surjective}\},
\end{align}
with value $-1$ if the set is empty.
When all $a_j=1$, we have $\mathfrak m\mathfrak a_t=\mathfrak m^{\lceil t\rceil+1}$, so \ref{eq:appB-jet} recovers the usual order of jet separation.

Let $W_\bullet$ be a birational graded linear series on $X$ and put $s_k=s_{\mathbf a}(W_k;x,y)$.
Assume that $W_k$ contains a section nonvanishing at $x$ for every sufficiently large $k$, or equivalently that $s_k\geq0$ for $k\gg0$.
We define the \emph{weighted Seshadri constant} by
\begin{align}\label{eq:appB-limit}
\ep_{\mathbf a}(W_\bullet;x,y):=\sup_{k\geq1}\frac{s_k}{k}
=\lim_{k\to\infty}\frac{s_k}{k}.
\end{align}
For an ample line bundle $L$ on a projective variety $X$, we write $\ep_{\mathbf a}(X,L;x,y)$ for the constant of its complete series.
The nonvanishing condition holds at every smooth point $x$, since $kL$ is globally generated for all sufficiently large $k$.

As in \ref{eq:eps-series}, the limit in \ref{eq:appB-limit} follows from superadditivity.
To prove superadditivity in this setting, let $I,J\subset R$ be ideals and suppose that spaces $U,V\subset R$ map onto $R/\mathfrak m I$ and $R/\mathfrak m J$, respectively.
We show that the product space $UV=\Span_K\{uv:u\in U,\ v\in V\}\subset R$ maps onto $R/\mathfrak m IJ$.
Dividing $V$ by one of its units, we may assume $1\in V$.
Choose $g_i\in U\cap I$ lifting a basis of $I/\mathfrak m I$.
They generate $I$ by Nakayama's lemma.
Given $f\in R$, lift $f\bmod I$ to $u\in U$ and write $f-u=\sum_i g_i h_i$.
Choosing $v_i\in V$ with $v_i\equiv h_i\pmod{\mathfrak m J}$ gives
\begin{align*}
f\equiv u\cdot1+\sum_i g_i v_i\pmod{\mathfrak m IJ}.
\end{align*}
The right-hand side belongs to $UV$, so $UV\to R/\mathfrak m IJ$ is surjective.
Taking $I=\mathfrak a_s$ and $J=\mathfrak a_t$, the inclusion $\mathfrak a_s\mathfrak a_t\subset\mathfrak a_{s+t}$ gives $s_{k+l}\geq s_k+s_l$ whenever $s_k,s_l\geq0$, proving \ref{eq:appB-limit}.

Fix the weight vector $\mathbf a$ and choose $N\geq1$ such that $(N+1)\min_j a_j>\max_j a_j$.
If $y'_j\equiv y_j\pmod{\widehat{\mathfrak m}^{N+1}}$ for every $j$, then every term of $y'_j-y_j$ has weight greater than $a_j$.
The change of parameters therefore preserves the lowest-weight part of every series, so $\mathfrak a_t^{\mathbf a}(x,y')=\mathfrak a_t^{\mathbf a}(x,y)$ for every $t\geq0$.
Thus, to vary $(x,y)$, we can use the variety of $N$-jets of parameter systems over the smooth locus of $X$.
It is the nonempty open subset of the vector bundle with fiber $(\mathfrak m_x/\mathfrak m_x^{N+1})^n$ where the linear parts are independent, and hence is irreducible.
We omit $(x,y)$ when evaluating at its geometric generic point.
There $s_k\geq0$ whenever $W_k\ne0$, hence for all $k\gg0$ for a birational series.
In particular, $\ep_{(1,\ldots,1)}(W_\bullet)=\ep(W_\bullet;1)$.

For a primitive integral weight vector $\mathbf a$, put $e=\operatorname{lcm}(a_1,\ldots,a_n)$ and choose algebraic local parameters $u_j\equiv y_j\pmod{\widehat{\mathfrak m}^{N+1}}$ for every $j$.
On a smooth neighborhood of $x$, we take the normalized blow-up of $(u_1^{e/a_1},\ldots,u_n^{e/a_n})$ and glue it to the identity on $X\setminus\{x\}$.
This gives the \emph{weighted blow-up} $\pi:Y\to X$ at $(x,y)$ with weights $\mathbf a$.
Let $E$ be its reduced exceptional divisor.
In the \'etale coordinates $u_1,\ldots,u_n$, the toric description identifies $E$ with $\PP(a_1,\ldots,a_n)$ and shows that $-eE$ is relatively ample and Cartier.
Extending the weight ideals by the unit ideal off $x$, we have
\begin{align*}
\pi_*\calo_Y(-bE)=\mathfrak a_b,\qquad
\mathfrak a_b\calo_Y=\calo_Y(-bE)\qquad(b\geq0,\ e\mid b).
\end{align*}
By relative ampleness, $Y\simeq\Proj_X\bigl(\bigoplus_{k\geq0}\mathfrak a_{ke}\bigr)$ over $X$.
The weight ideals depend only on the $N$-jets of $y$, so $\pi$ is independent of the choice of the lifts $u_j$.

\begin{lem}\label{lem:appB-nef}
For an ample line bundle $L$ on a projective variety $X$, we have
\begin{align}\label{eq:appB-variety-volume}
\ep_{\mathbf a}(X,L;x,y)\leq\bigl(L^n\textstyle\prod_j a_j\bigr)^{1/n}.
\end{align}
For primitive integral weights $\mathbf a$, the weighted blow-up $\pi:Y\to X$ defined above satisfies
\begin{align*}
\ep_{\mathbf a}(X,L;x,y)=\sup\{t\geq0:\pi^*L-tE\text{ is nef}\}.
\end{align*}
\end{lem}
\begin{proof}
Trivialize $kL$ at $x$ and suppose the evaluation map $H^0(X,kL)\to R/(\mathfrak m\mathfrak a_t)$ is surjective.
Composing with $R/(\mathfrak m\mathfrak a_t)\twoheadrightarrow R/\mathfrak a_t$ gives
\begin{align*}
h^0(X,kL)\geq\dim_K R/\mathfrak a_t
=\#\{\gamma\in\N^n:|\gamma|_{\mathbf a}<t\}
=\frac{t^n}{n!\prod_j a_j}+O(t^{n-1}).
\end{align*}
The asymptotic formula for $h^0(X,kL)$ and \ref{eq:appB-limit} give the volume bound \ref{eq:appB-variety-volume}.

Since $\mathfrak a_e\calo_Y=\calo_Y(-eE)$, the nef threshold in the lemma equals $e/s_L(\mathfrak a_e)$ in the notation of Cutkosky--Ein--Lazarsfeld \cite[Definition~1.1 and Remark~1.2]{CEL}.

Write $\ep_{\mathrm{nef}}$ for this nef threshold.
Take positive integers $b,h$ with $e\mid b$ and $b/h<\ep_{\mathrm{nef}}$.
Then $h\pi^*L-bE$ is ample.
Using $\pi_*\calo_Y(-kbE)=\mathfrak a_{kb}$ and the projection formula, the low-degree exact sequence for Leray gives an injection
\begin{align*}
H^1(X,khL\otimes\mathfrak a_{kb})\hookrightarrow
H^1\bigl(Y,\calo_Y(k(h\pi^*L-bE))\bigr).
\end{align*}
For $k\gg0$, the group on the right vanishes by Serre vanishing.
Thus the sections of $khL$ map onto $R/\mathfrak a_{kb}$ after a local trivialization.
For any $C\geq\max_j a_j$, removing one variable from a monomial gives
\begin{align}\label{eq:appB-ideal-inclusions}
\mathfrak a_{t+C}\subset\mathfrak m\mathfrak a_t\subset\mathfrak a_t\qquad(t\geq0).
\end{align}
Taking $C=e$ shows that $s_{kh}\geq kb-e$, and hence $\ep_{\mathbf a}(X,L;x,y)\geq\ep_{\mathrm{nef}}$.

Conversely, for $k\gg0$ take the multiple $b_k$ of $e$ in $[s_k-e,s_k)$.
Surjectivity in \ref{eq:appB-jet} lifts a basis of $\mathfrak a_{b_k}/\mathfrak m\mathfrak a_{b_k}$ to sections of $kL\otimes\mathfrak a_{b_k}$.
Their germs generate this ideal by Nakayama's lemma, so their lifts to $Y$ generate $k\pi^*L-b_kE$ along $E$.
This divisor has nonnegative degree on every integral curve meeting $E$ and positive degree on every integral curve disjoint from $E$.
Thus $b_k/k\leq\ep_{\mathrm{nef}}$, and \ref{eq:appB-limit} gives $\ep_{\mathbf a}(X,L;x,y)\leq\ep_{\mathrm{nef}}$.
\end{proof}

We note that normalization preserves $\ep_{\mathbf a}(X,L;x,y)$ for every real weight vector $\mathbf a\in\R_{>0}^n$.
Indeed, let $\iota:\widetilde X\to X$ be the normalization, identify $x$ with its unique preimage, and put
\begin{align*}
\mathfrak c=\operatorname{Ann}_{\calo_X}(\iota_*\calo_{\widetilde X}/\calo_X).
\end{align*}
Then $\mathfrak c\,\iota_*\calo_{\widetilde X}\subset\calo_X$, and $\mathfrak c_x=\calo_{X,x}$ since $x$ is smooth.
For $d\gg0$, choose $g\in H^0(X,\mathfrak c\otimes dL)$ with $g(x)\ne0$.
By the projection formula,
\begin{align*}
gH^0(\widetilde X,k\iota^*L)\subset H^0(X,(k+d)L),\qquad
H^0(X,kL)\subset H^0(\widetilde X,k\iota^*L).
\end{align*}
Multiplication by $g$ preserves jet separation at $x$, and the fixed shift $d$ disappears in the limit.

\subsection{Comparison with the Newton--Okounkov body}
For a convex body $P$, put $\ep_{\mathbf a}(P):=\ep_{\mathbf a}(W_{P,\bullet})$.
The dimension count used to prove \ref{eq:appB-variety-volume} gives
\begin{align}\label{eq:appB-volume}
\ep_{\mathbf a}(P)\leq\bigl(n!\vol(P)\textstyle\prod_j a_j\bigr)^{1/n}.
\end{align}

In the following proposition, the point $p$ and formal parameters $z$ used to define the valuation $\nu$ are fixed independently of the geometric generic pair $(x,y)$ at which we evaluate weighted jets.
\begin{prop}\label{prop:appB-comparison}
Under the hypotheses of Theorem~\ref{thm:ito-comparison}, we have
\begin{align*}
\ep_{\mathbf a}(W_\bullet)\geq\ep_{\mathbf a}(\Delta_\nu(W_\bullet)).
\end{align*}
In particular, $\ep_{\mathbf a}(P)\geq\ep_{\mathbf a}(\mathcal C_i(P))$ for every coordinate compression.
Integral changes of lattice basis preserve $\ep_{\mathbf a}(P)$.
\end{prop}
\begin{proof}
Fix $k$ and write $S=\nu(W_k\setminus\{0\})$.
Let $I\subset K[[u_1,\ldots,u_n]]$ be a proper monomial ideal of finite colength.
Choose $M\geq1$ with $(u)^{M+1}\subset I$.
The quotient map to $K[[u]]/I$ factors through $K[[u]]/(u)^{M+1}$, so replacing the local parameters $y$ by others with the same $M$-jets gives the same evaluation modulo $I$.
For a space of sections $V$, write $r_I(V;x,y)$ for the rank of evaluation modulo $I$ in formal parameters $y$ at $x$, and $r_I(V)$ for its geometric generic value on the variety of $M$-jets of parameter systems.
We first show that $r_I(W_k)\geq r_I(\calm(S))$.
For $\calm(S)$ on the torus $\T=(\mathbb G_m)^n$, the locus where the rank equals $r_I(\calm(S))$ is nonempty and open in the variety of $M$-jets of parameter systems.
Since $K$ is algebraically closed, we can choose $Q\in\T(K)$ and formal parameters $u$ at $Q$ whose $M$-jets give a $K$-point of this open locus.
Expressing the torus coordinates $X=(X_1,\ldots,X_n)$ in these parameters gives $X-Q=h(u)\in K[[u]]^n$, where $h(0)=0$ and the linear part of $h$ is invertible.
Let $I_Q$ be the inverse image of $I$ under $\calo_{\T,Q}\to K[[u]]$.
The evaluation map for $\calm(S)$ at $(Q,u)$ is
\begin{align}\label{eq:monomial-evaluation-at-Q}
\calm(S)\longrightarrow\calo_{\T,Q}/I_Q\simeq K[[u]]/I,
\qquad \chi^v=X^v\longmapsto (Q+h(u))^v\bmod I.
\end{align}

Trivialize the line bundle on an affine neighborhood $U$ of $p$, and apply the construction of Appendix~\ref{sec:formal-jets} to $W_k$.
Choose a normalized basis $f_1,\ldots,f_N$ of $W_k$ with distinct initial exponents $v_1,\ldots,v_N$ and weights $\lambda$ as in \ref{eq:formal-leading-weights}.
With $R=K[[s]]$, $F=K((s))$, and $d_j=\lambda\cdot v_j$, let $\mathcal W$ be the free $R$-module with basis $F_j(s,X)=s^{-d_j}f_j(s^\lambda X)$ from \ref{eq:substituted_f_j}.
Put $B_I=R\otimes_K(K[[u]]/I)$ and consider the $R$-linear evaluation map
\begin{align*}
\operatorname{ev}_{R,I}\colon\mathcal W\longrightarrow B_I,
\qquad G\longmapsto G(s,Q+h(u))\bmod I.
\end{align*}
By \ref{eq:formal-jet-limit} with $\delta=h(u)$, the reduction of $\operatorname{ev}_{R,I}$ modulo $s$ sends each $\chi^{v_j}$ to $(Q+h(u))^{v_j}\bmod I$.
Thus $\operatorname{ev}_{R,I}\bmod s$ agrees with the evaluation map \ref{eq:monomial-evaluation-at-Q} for $\calm(S)$ at $(Q,u)$.

Over $F$, the source identifies with $W_k\otimes_K F$ by $F_j\mapsto s^{-d_j}f_j$.
Let $Q'\in U(F)$ be the point defined by $z=s^\lambda Q$ as in Appendix~\ref{sec:formal-jets}.
To identify the evaluation parameters at $Q'$, compose the isomorphism $\phi_1$ of Appendix~\ref{sec:formal-jets} for the single point $Q$ and jet order $M$ with the substitution $\delta=h(u)$ to obtain
\begin{align*}
\calo_{U_F,Q'}/\mathfrak m_{Q'}^{M+1}
\xrightarrow{\ \phi_1\ } F[\delta]/(\delta)^{M+1}
\xrightarrow{\ \sim\ } F[u]/(u)^{M+1}.
\end{align*}
Choose $\widetilde u_j\in\mathfrak m_{Q'}$ mapping to $u_j$ for each $j$.
Since $M\geq1$, their classes form a basis of $\mathfrak m_{Q'}/\mathfrak m_{Q'}^2$, so $\widetilde u=(\widetilde u_1,\ldots,\widetilde u_n)$ is a system of local parameters.
As $(u)^{M+1}\subset I$, the composite followed by reduction modulo $I$ identifies $\operatorname{ev}_{R,I}\otimes_R F$ with evaluation modulo $I$ for $W_k\otimes_K F$ at $(Q',\widetilde u)$.

The source and target of $\operatorname{ev}_{R,I}$ are finite and free over $R$, so its rank over $F$ is at least its rank modulo $s$.
Together with openness of the rank condition on the parameter space, this gives
\begin{align}\label{eq:appB-rank}
r_I(W_k)\geq r_I(W_k\otimes_K F;Q',\widetilde u)
\geq r_I(\calm(S);Q,u)=r_I(\calm(S)).
\end{align}

Now let $\Gamma$ be the value semigroup of $W_\bullet$.
Taking $I=(u_1,\ldots,u_n)(u^\gamma:|\gamma|_{\mathbf a}\geq t)$ gives $s_{\mathbf a}(W_k)\geq s_{\mathbf a}(\calm(\Gamma_k))$ for every $k$.
Multiplication by a character preserves weighted jet separation on the torus, and the limit in \ref{eq:appB-limit} can be taken along divisible degrees.
Thus the proof of \ref{eq:body-invariances} gives $\ep_{\mathbf a}(P+v)=\ep_{\mathbf a}(P)$ for every vector $v$ and $\ep_{\mathbf a}(cP)=c\,\ep_{\mathbf a}(P)$ for every $c>0$.
The inclusions of exponent sets in the proof of Lemma~\ref{lem:semigroup-constant} then give
\begin{align*}
\ep_{\mathbf a}(W(\Gamma)_\bullet)=\ep_{\mathbf a}(\Delta_\nu(W_\bullet)).
\end{align*}
Dividing $s_{\mathbf a}(W_k)\geq s_{\mathbf a}(\calm(\Gamma_k))$ by $k$ and taking the supremum over $k\geq1$, we obtain $\ep_{\mathbf a}(W_\bullet)\geq\ep_{\mathbf a}(\Delta_\nu(W_\bullet))$.

For the compression assertion, apply this inequality to the monomial series of $P$.
Proposition~\ref{prop:compression-body} realizes $\mathcal C_i(P)$ as its Newton--Okounkov body up to lattice translation and a change of lattice basis.
The latter induces an isomorphism of tori identifying points and their formal parameters, so it also preserves $\ep_{\mathbf a}$.
\end{proof}

\begin{lem}\label{lem:appB-terminal}
For every $\tau>0$, the simplex
\begin{align*}
P=\Delta(\tau/a_1,\ldots,\tau/a_n)=\{v\in\R_{\geq0}^n:|v|_{\mathbf a}\leq\tau\}
\end{align*}
satisfies $\ep_{\mathbf a}(P)=\tau$.
\end{lem}
\begin{proof}
At $x=(1,\ldots,1)$ on the torus, take $u_j=X_j-1$.
For $|\gamma|_{\mathbf a}<k\tau$, the expansion
\begin{align*}
u^\gamma=\prod_j(X_j-1)^{\gamma_j}
\in\Span_K\{X^\beta:0\leq\beta_j\leq\gamma_j\}\subset\calm(kP\cap\Z^n)
\end{align*}
lifts the corresponding basis element of $R/\mathfrak a_{k\tau}$.
By \ref{eq:appB-ideal-inclusions}, this gives $s_k\geq k\tau-\max_j a_j$ for $k\gg0$ and hence $\ep_{\mathbf a}(P)\geq\tau$.
The reverse inequality follows from \ref{eq:appB-volume}, since $n!\vol(P)=\tau^n/\prod_j a_j$.
\end{proof}

For primitive integral weights and $\tau=e=\operatorname{lcm}(a_1,\ldots,a_n)$, the polarized variety of $P$ is $(\PP(1,a_1,\ldots,a_n),\calo(e))$.
The monomials $Z^{ke-|\gamma|_{\mathbf a}}X^\gamma$ with $|\gamma|_{\mathbf a}\leq ke$ form a basis in degree $k$.

\subsection{Weights attaining the volume bound}
\begin{thm}\label{thm:appB-surface}
Let $L$ be an ample line bundle on a projective surface $X$.
If, for some integer $d\geq1$, $|dL|$ contains an integral curve with an ordinary node at a smooth point of $X$, then
\begin{align*}
\ep_{(p,q)}(X,L)=\sqrt{pqL^2}
\qquad\text{for all real }p\geq q>0\text{ with }p/q\geq d^2L^2.
\end{align*}
\end{thm}
\begin{proof}
Put $H=L^2$, $\tau=\sqrt{pqH}$, and $w=\tau/p$.
The hypothesis is exactly $w\leq1/d$.
Propositions~\ref{prop:surface-node-body} and~\ref{prop:compress-nodal} give a Newton--Okounkov polygon $Q_t$ and three compressions taking it, up to integral changes of coordinates, to $\Delta(w,H/w)=\Delta(\tau/p,\tau/q)$.
By Proposition~\ref{prop:appB-comparison} and Lemma~\ref{lem:appB-terminal},
\begin{align*}
\ep_{(p,q)}(X,L)\geq\ep_{(p,q)}(Q_t)
\geq\ep_{(p,q)}\bigl(\Delta(\tau/p,\tau/q)\bigr)=\tau.
\end{align*}
The volume bound \ref{eq:appB-variety-volume} gives equality.
\end{proof}

The following corollary is an algebraic analogue of Buse and Hind's theorem on ellipsoid embeddings \cite[Theorem~1.2]{BuseHind}.
They showed that if a sufficiently thin ellipsoid has the same volume as a closed rational symplectic manifold $M$, then every smaller dilate of the ellipsoid embeds symplectically into $M$.
For the relation of ellipsoid embeddings to weighted blow-ups, weighted Seshadri constants, and Newton--Okounkov bodies, see \cite[\S3.4]{EntovVerbitsky}, \cite[Theorems~A and~3.2]{LuefWang}, and \cite{WittNystrom}, respectively.

\begin{cor}\label{cor:appB-higher}
Let $L$ be an ample line bundle on a projective variety $X$ of dimension $n\geq2$.
There exists a constant $C(X,L)>0$ such that, for all positive real weights $\mathbf a=(a_1,\ldots,a_n)$,
\begin{align*}
\frac{\prod_{i=1}^n a_i}{(\min_i a_i)^n}\geq C(X,L)
\quad\Longrightarrow\quad
\ep_{\mathbf a}(X,L)=\Bigl(L^n\prod_{i=1}^n a_i\Bigr)^{1/n}.
\end{align*}
\end{cor}
\begin{proof}
We start with the flag simplex $\Delta(A_0,\ldots,A_0,B_0)$ of \S\ref{sec:iteration}.
If $X\simeq\PP^n$, we may take $L=\calo(1)$ by homogeneity, and a flag of linear subspaces gives $A_0=B_0=1$.
Order the weights so that $a_1\geq\cdots\geq a_n$, and put $V=L^n$, $\tau=(V\prod_i a_i)^{1/n}$, and $w_i=\tau/a_i$.
Our aim is to transform this simplex into the target simplex $\Delta(w_1,\ldots,w_n)=\Delta(\tau/a_1,\ldots,\tau/a_n)$ by repeatedly replacing two axis lengths $(A,B)$ by $(w,AB/w)$.
Whenever $A\geq2w$ and $B\geq3w$, such a replacement does not increase $\ep_{\mathbf a}$, by Proposition~\ref{prop:appB-comparison} applied to the degenerations in the proof of Proposition~\ref{prop:reshape}.

Put $h=(V/r_0)^{1/n}$, with $r_0$ as in \ref{eq:main-threshold}.
In all cases $A_0\geq2h$ and $B_0\geq3h$, as in \S\ref{sec:iteration}.
From the flag simplex we can therefore reach any simplex of the same volume whose first $n-1$ axis lengths are at most $h$.
To see this, start with $B=B_0$ and, for each prescribed length $b\leq h$, replace $(A_0,B)$ by $(b,A_0B/b)$ using an unused axis of length $A_0$.
The last axis grows at each step and ends at the prescribed length because the product of all axis lengths is $V$.

If $w_1,\ldots,w_{n-1}$ are all at most $h$, this construction reaches the target simplex directly.
Otherwise, we work backwards from the target simplex, keeping its longest axis $w_n$ fixed until the first $n-1$ lengths are at most $h$.
Writing $D=\prod_i a_i/a_n^n$, we have $w_n=(VD)^{1/n}$ and hence $\prod_{i=1}^{n-1}w_i=V/w_n=V^{(n-1)/n}D^{-1/n}$.
Assume that
\begin{align}\label{eq:appB-product-bound}
\prod_{i=1}^{n-1}w_i\leq\frac{h^{n-1}}{6^{n-2}}.
\end{align}
For $n=2$, this gives $w_1\leq h$.
If one of the first $n-1$ lengths is $v>h$, \ref{eq:appB-product-bound} forces another length $u<h/6$.
Replace $(u,v)$ by $(2u,v/2)$.
This preserves the product, and the reverse step $(2u,v/2)\mapsto(u,v)$ is allowed since $v/2\geq3u$.
At each step we divide a length greater than $h$ by two, while the other length remains below $h$.
After finitely many steps the first $n-1$ lengths are all at most $h$.
We reach this simplex from the flag simplex by the preceding construction, then reverse the steps to reach the target.
Proposition~\ref{prop:appB-comparison} and Lemma~\ref{lem:appB-terminal} now give
\begin{align*}
\ep_{\mathbf a}(X,L)\geq\ep_{\mathbf a}\bigl(\Delta(w_1,\ldots,w_n)\bigr)=\tau.
\end{align*}
The reverse inequality follows from \ref{eq:appB-variety-volume}.
Substituting $h=(V/r_0)^{1/n}$ in \ref{eq:appB-product-bound} shows that we may take $C(X,L)=6^{n(n-2)}r_0^{n-1}$.
\end{proof}

\begin{rem}\label{rem:appB-rollenske}
Let $(X,L)$ be a polarized complex surface, let $m\geq1$ be an integer, and put $\lambda=\sqrt{mL^2}$.
Let $Z$ be a very general curvilinear subscheme of length $m$ supported at a single smooth point $x$.
Choose formal parameters $y_1,y_2$ at $x$ in which $Z$ has completed ideal $(y_1,y_2^m)$.
For $F\in|kL|$ with local equation $f=\sum c_{ij}y_1^iy_2^j$ at $x$, put
\begin{align*}
\nu_Z(F):=\min\{mi+j:c_{ij}\ne0\}.
\end{align*}
The valuation with weights $(m,1)$ in these parameters depends only on $Z$ \cite[\S2.A and Lemma~2.5(1)]{Rollenske}.
Writing $\widehat\mu_L(\nu_Z)=\sup\{\nu_Z(F)/k:k\geq1,\ F\in|kL|\}$, we have
\begin{align*}
\ep_{(m,1)}(X,L)=\lambda
\quad\Longrightarrow\quad
\widehat\mu_L(\nu_Z)=\lambda.
\end{align*}
When $X$ is normal, the equality on the right says that $(X,L)$ is $m$-DHKRS in the sense of \cite[Definition~1.3]{Rollenske}.

To prove the implication, take $(x,y)$ very general, so that the corresponding $Z$ is very general and the weighted Seshadri constant equals the geometric generic value.
Suppose that this value is $\lambda$.
By Lemma~\ref{lem:appB-nef}, $\pi^*L-\lambda E$ is nef on the weighted blow-up $\pi:Y\to X$ at $(x,y)$ with weights $(m,1)$ and reduced exceptional curve $E$.
For $F\in|kL|$, let $\widetilde F$ be its strict transform on $Y$.
By \cite[Theorem~4.3(1), (3)]{ArtalMartinOrtigas}, the coefficient of $E$ in $\pi^*F$ is the $(m,1)$-weighted multiplicity $\nu_Z(F)$, and $E^2=-1/m$.
Hence
\begin{align*}
0\leq(\pi^*L-\lambda E)\cdot\widetilde F=kL^2-\frac{\lambda}{m}\nu_Z(F).
\end{align*}
Thus $\widehat\mu_L(\nu_Z)\leq\lambda$.
The dimension count in the proof of \cite[Lemma~2.5(2)]{Rollenske} also applies when $X$ is nonnormal and gives the reverse inequality.

Theorem~\ref{thm:appB-surface} gives $\ep_{(m,1)}(X,L)=\lambda$ for every $m\geq d^2L^2$ if $|dL|$ contains an integral curve with an ordinary node at a smooth point of $X$.
For any polarized complex surface, Corollary~\ref{cor:appB-higher} with $n=2$ gives the same equality for every $m\geq r_0$, with $r_0$ as in \ref{eq:main-threshold}.
In particular, every normal polarized complex surface is $m$-DHKRS for all sufficiently large $m$, as suggested in \cite[Remark~6.5]{Rollenske}.
\end{rem}

\subsection{Strict nefness on a weighted blow-up of the plane}
Let $x$ be a smooth point of a projective surface $X$, and let $L$ be an ample line bundle on $X$.
Let $\pi:Y\to X$ be the weighted blow-up at $x$ in parameters $y$ with coprime positive weights $(p,q)$, and let $E$ be its reduced exceptional curve.
For an integral curve $F$ through $x$, write $\ord_E(F)$ for the vanishing order along $E$ of the pullback of a local equation of $F$.
Near $E$, the divisor of this pullback is $\widetilde F+\ord_E(F)E$, where $\widetilde F$ is the strict transform of $F$.
Intersecting with $E$ and using $E^2=-1/(pq)$ gives $E\cdot\widetilde F=\ord_E(F)/(pq)$.
Thus Lemma~\ref{lem:appB-nef} gives the curve formula
\begin{align*}
\ep_{(p,q)}(X,L;x,y)=pq\inf_{F\ni x}\frac{L\cdot F}{\ord_E(F)}.
\end{align*}
For a smooth complex projective surface, dividing this formula by $pq$ gives the valuative Seshadri constant of $L$ for $\operatorname{ord}_E$ \cite[Definition~3.1 and Lemma~3.6]{Galindo}.

For $X=\PP^2$, $L=\calo(1)$, and $p\geq9q$, Theorem~\ref{thm:appB-surface} applied to a nodal cubic gives nefness of $D=\pi^*L-\sqrt{pq}\,E$ for a geometric generic pair $(x,y)$.
By transitivity of $\operatorname{Aut}(\PP^2)$, this holds for geometric generic parameters at any fixed point $x$.
The following gives the strict nefness in \cite[Theorem~C and Corollary~5.1]{Tevelev} in arbitrary characteristic.

\begin{cor}\label{cor:appB-strict}
Let $p,q$ be coprime positive integers with $p>9q$.
Then $\pi^*\calo_{\PP^2}(1)-\sqrt{pq}\,E$ is strictly nef for geometric generic parameters at $x$, and hence for very general parameters if $K$ is uncountable.
\end{cor}
\begin{proof}
We have $D\cdot E=1/\sqrt{pq}>0$ and $D\cdot\widetilde F=k-\ord_E(F)/\sqrt{pq}$ for every integral curve $F$ of degree $k$, with $\ord_E(F)=0$ if $x\notin F$.
If $pq$ is nonsquare, then $k\sqrt{pq}\notin\Z$, so nefness and $\ord_E(F)\in\Z$ give $D\cdot\widetilde F>0$.

Now suppose $pq$ is a square.
Set $R=\sqrt{p/q}>3$ and $c=1/3$, so that $w:=1/R<c$.
Choose $j,b,a,t$ as in \S\ref{sec:primitive-range}.
In degree $k\geq1$, put $\Gamma_k=\nu_t\bigl(H^0(\PP^2,\calo(k))\setminus\{0\}\bigr)\subset kQ_t$.
We follow the three compressions of Appendix~\ref{app:square-nagata}.

Suppose $\nu_t(s)\in\Gamma_k$ lies on the upper edge of $kQ_t$ joining $(0,kb)$ to $(kc,kc)$ and differs from $(kc,kc)$.
Write $s=\sigma_C^m s_0$ with $s_0|_C\ne0$ and put $\rho=k-3m$.
Then $\nu_t(s)=m(1,1)+\nu_t(s_0)$, with $\nu_t(s_0)\in\rho\Delta_t$ by \ref{eq:residual-weight}.
If $\rho=0$, then $\nu_t(s)=(kc,kc)$.
Thus $\rho>0$, and the line through $(0,b)$ and $(c,c)$ meets $\Delta_t$ only at $(0,b)$, forcing $\nu_t(s_0)=(0,\rho b)$.
The least monomial is $\eta^{\rho b}$, and any pure $\xi$-power of the same weight precedes it.
The branch orders therefore satisfy
\begin{align*}
A>t\rho b=\rho a,\qquad B=\rho b,\qquad A+B\leq3\rho=\rho(a+b),
\end{align*}
a contradiction.

Put $S_1=\mathcal C_2(\Phi(\Gamma_k))\subset kP_t=\mathcal C_2(\Phi(kQ_t))$.
For $-kb\leq\delta<0$, the upper endpoint of the vertical slice of $\Phi(kQ_t)$ comes from the upper edge of $kQ_t$ just considered.
Its lower endpoint has height $-\delta$.
Thus \ref{eq:fiber-order-bound} shows that $S_1$ misses the edge of $kP_t$ from $(-kb,0)$ to $(0,kc)$ except possibly $(0,kc)$.

For each integer $0\leq i\leq kw$, the horizontal slice of $\Psi(kP_t)$ at height $h_i=-kb+(j+b/c)i$ has first coordinates in $[0,i]$.
The preimage of its right endpoint is $\Psi^{-1}(i,h_i)=(-kb+(b/c)i,i)$, on the edge of $kP_t$ from $(-kb,0)$ to $(0,kc)$.
Since $i\leq kw<kc$, this point is missing from $S_1$, so $(i,h_i)\notin\Psi(S_1)$.
Consequently the horizontally compressed set $S_2=\mathcal C_1(\Psi(S_1))$ misses $(i,h_i)$, by \ref{eq:fiber-order-bound} when $h_i$ is integral and because there is no lattice row at this height otherwise.

By \S\ref{sec:last-compressions}, the final exponents satisfy
\begin{align*}
S_3:=\mathcal C_2(S_2)=\mathcal C_2\mathcal C_1(\Psi(S_1))\subset\mathcal C_2\mathcal C_1(\Psi(kP_t))=k\Delta(w,R).
\end{align*}
We show that none lies on the edge opposite the origin.
The vertical slice of $\mathcal C_1(\Psi(kP_t))$ at $i$ has lower endpoint $(i,h_i)$ and length $kR-R^2i$.
Since $S_2$ misses the lower endpoint, the difference between the greatest and least heights in each nonempty column of $S_2$ is strictly less than this length.
By \ref{eq:fiber-order-bound}, every $(i,h)\in S_3$ therefore satisfies $h<kR-R^2i$, or equivalently $pi+qh<k\sqrt{pq}$.

Let $T_k=\{(i,h)\in\N^2:pi+qh<k\sqrt{pq}\}$ be the lattice points of $k\Delta(w,R)$ off the edge opposite the origin.
In the parameters $y_1=X_1-1$, $y_2=X_2-1$ at $(1,1)$, evaluation induces an isomorphism
\begin{align*}
\calm(T_k)\xrightarrow{\sim}\calo_{\mathbb A^2,(1,1)}/\mathfrak a^{(p,q)}_{k\sqrt{pq}},
\end{align*}
where the inverse sends each basis element $[y_1^iy_2^h]$ to $(X_1-1)^i(X_2-1)^h$.
We note that this polynomial lies in $\calm(T_k)$ since its exponents $(i',h')$ satisfy $i'\leq i$ and $h'\leq h$.
Since $S_3\subset T_k$, the restriction to $\calm(S_3)$ is injective.
Apply \ref{eq:appB-rank} with $I=(u_1^iu_2^h:pi+qh\geq k\sqrt{pq})$.
As in Appendix~\ref{app:square-nagata}, each degeneration preserves the dimension of the source, so injectivity on $\calm(S_3)$ gives injectivity on $H^0(\PP^2,\calo(k))$ at the geometric generic pair.
Thus every nonzero degree-$k$ form has weighted order less than $k\sqrt{pq}$ for geometric generic parameters at $x$, as required.
\end{proof}

At $(p,q)=(9,1)$, the quotient by $\mathfrak a_9^{(9,1)}$ has dimension nine, whereas $h^0(\PP^2,\calo(3))=10$.
Some cubic therefore has weighted order at least nine, and nefness forces equality.
Its strict transform has intersection zero with $\pi^*L-3E$.

\end{document}